\documentclass[twoside,11pt]{article}

\usepackage[T1]{fontenc}
\usepackage[utf8]{inputenc}
\usepackage{times}
\usepackage[english]{babel}
\usepackage{amsmath,amssymb,amsfonts,amsthm,mathtools,mathrsfs}
\usepackage{graphicx}
\usepackage{xcolor}
\usepackage{float}
\usepackage{caption}
\usepackage{subcaption}
\usepackage{booktabs}
\usepackage{microtype}
\usepackage{enumitem}
\usepackage{natbib}
\usepackage[colorlinks=false,allbordercolors={1 1 1}]{hyperref}
\usepackage[nameinlink]{cleveref}
\usepackage[preprint,nohyperref]{jmlr2e}
\numberwithin{theorem}{section}
\allowdisplaybreaks
\firstpageno{1}

\newcommand{\R}{\mathbb R}

\newcommand{\bd}{\partial}
\newcommand{\eps}{\varepsilon}
\newcommand{\norm}[1]{\left\|#1\right\|}
\newcommand{\abs}[1]{\left|#1\right|}
\newcommand{\ip}[2]{\left\langle #1,#2\right\rangle}

\newcommand{\divop}{\operatorname{div}}
\newcommand{\tr}{\operatorname{tr}}

\newcommand{\HP}{\mathfrak H_P}
\newcommand{\HH}{\mathfrak H_H}
\newcommand{\HW}{\mathfrak H_W}
\newcommand{\HS}{\mathfrak H_S}
\newcommand{\HHlm}{\mathfrak H_{\mathrm{Helm}}}

\newcommand{\SP}{S_P}
\newcommand{\SH}{S_H}
\newcommand{\SW}{S_W}
\newcommand{\SSop}{S_S}
\newcommand{\SHlm}{S_{\mathrm{Helm}}}

\newcommand{\DT}{D_T}
\newcommand{\DPT}{D'_T}

\newcommand{\bu}{\boldsymbol u}
\newcommand{\bv}{\boldsymbol v}
\newcommand{\bg}{\boldsymbol g}

\newcommand{\ff}{\boldsymbol f}

\newcommand{\safeincludegraphics}[2][]{%
  \IfFileExists{#2}{\includegraphics[#1]{#2}}{%
    \fbox{\begin{minipage}[c][0.16\textheight][c]{0.92\linewidth}
    \centering Missing image file:\\ \texttt{#2}
    \end{minipage}}%
  }%
}

\title{Operator Learning for Data Assimilation\\and Unique Continuation in PDEs}

\author{\name Aras Bacho \email bacho@caltech.edu \addr Caltech}
\hypersetup{pdftitle={Operator Learning for Data Assimilation and Unique Continuation in PDEs},
            pdfauthor={Aras Bacho}}

\begin{document}
\maketitle

\begin{abstract}%
We study operator-learning approximations of unique continuation, or data assimilation, operators for five linear partial differential equations: Poisson, heat, wave, Stokes, and Helmholtz. The input consists of interior observations, the forcing, and any prescribed auxiliary data. We formulate the compatible data space for each problem. Since elliptic unique continuation is unbounded in the inherited data norm, we distinguish two settings. A graph norm gives bounded linear continuation operators and standard approximation estimates. In the inherited data norm, conditional stability on a priori bounded classes gives logarithmic estimates globally in $H^q(D)$, $0\leq q<1$, and H\"older estimates in interior $H^1$ norms. We derive deterministic approximation bounds for DeepONet, Fourier and convolutional neural operators, kernel regression, and PCA-Net, together with uniform and population residual-based error estimates. These include finite-sample, residual-quadrature, optimization, and input-compression terms in the norms justified by each equation, including local velocity for the Stokes conditional estimate. Numerical experiments compare DeepONet and Mat\'ern kernel regression across observation geometries and under observation noise.
\end{abstract}


% =============================================================================
\section{Introduction}

Unique continuation is a central qualitative and quantitative property of many partial differential equations. In its most basic form, it asserts that a solution of a PDE that is known on a suitable subdomain, together with the forcing and auxiliary data, is uniquely determined in a larger domain. In inverse problems, this question is often interpreted as a data assimilation problem: one observes a partial state and seeks to reconstruct the full state.

The unique continuation problem is typically ill-posed; small perturbations of the data on the observation set can lead to large deviations of the reconstructed solution outside the observation set. For elliptic equations, this instability is often logarithmic at the global level, although Hölder-type conditional stability can hold on interior subdomains, see Section \ref{sec:poisson}. For hyperbolic and parabolic problems, observability inequalities and Carleman estimates provide the main quantitative tools, see Sections \ref{sec:heat} and \ref{sec:wave}.

The goal of this paper is to study whether the unique continuation operator can be learned by neural-operator and kernel-based operator-learning architectures and to derive explicit error bounds for the different neural-operator architectures. To do so, we need to establish continuity and stability properties of the corresponding unique continuation operator which extends the partial observation to the whole domain. We focus on linear PDEs for which the continuation map is linear on the compatible data set, but possibly unstable in natural norms. This requires a careful formulation of the operator domain and of the topology in which approximation is measured.

This paper is the operator-learning counterpart of the analysis of physics-informed neural networks for the same class of inverse problems in \citet{Mishra1}. The five model problems, the conditional stability estimates which the analysis is based on (unique continuation for elliptic equations \citep{ALE1}, Carleman estimates for the heat equation \citep{Im1,BO1}, observability for the wave equation \citep{BLR,BO3,TRE}, three-ball inequalities for the Stokes system \citep{Uhl}, and the Helmholtz continuation estimates of \citet{MR3998787}), and the residual-based viewpoint are shared with \citep{Mishra1}; the approximation-theoretic and learning-theoretic layers for operator learning are the contribution here.

\subsection{The unique continuation operator}

Given a PDE posed on a domain \(D\), an observation subdomain \(D'\subset D\), and appropriate forcing and boundary data, the unique continuation operator maps the observed and forcing data to the corresponding compatible state, or to a selected reconstruction of that state, whenever it exists. For example, for the Poisson equation
\[
    -\Delta u=f \quad \text{in }D,
    \qquad
    u|_{D'}=g,
\]
the continuation operator is defined on compatible data by
\[
    \SP(f,g)=u.
\]
For $M>0$ and $\gamma>0$, write
\begin{equation}\label{eq:log-factor}
    \Lambda_{\gamma,M}(t):=
    \begin{cases}
       [\log(e+M/t)]^{-\gamma},&t>0,\\
       0,&t=0.
    \end{cases}
\end{equation}  

On a uniformly $H^1(D)$-bounded class, \Cref{thm:poisson-stability}
gives logarithmic continuity of $\SP$ in the inherited data norm with
global output in $L^2(D)$, and H\"older continuity with interior output
in $H^1(E)$ for $D'\Subset E\Subset D$. Strong global $H^1(D)$
continuity requires an additional prior and can fail on a compact set
with uniformly bounded $H^1(D)$ solutions, as shown in
\Cref{prop:poisson-instability}.

\subsection{Methodology}

We use two complementary frameworks.

\paragraph{Graph-norm framework.}
The compatible data space is equipped with a norm that includes the norm of the continued solution. In this topology, the continuation operator is bounded by construction. This setting is well suited for linear approximation, PCA-Net, DeepONet, and average-case error estimates.

\paragraph{Conditional-stability framework.}
The continuation operator is considered in the natural data norm, but only on a priori bounded solution classes. The resulting error estimates contain the modulus of continuity from the corresponding unique continuation theorem. For elliptic equations under an $H^1(D)$ prior, this gives logarithmic global estimates in $H^q(D)$, $0\leq q<1$, and H\"older-type interior $H^1$ estimates. For heat and wave equations, the bounds are based on Carleman or observability inequalities.

\subsection{Contributions}

The main contributions of this paper are:
\begin{itemize}[leftmargin=2em]
    \item We formulate continuation operators for the Poisson, heat, wave, Stokes, and Helmholtz equations and characterize their stability in appropriate data and solution spaces.

    \item We derive operator-learning approximation bounds that incorporate the underlying Lipschitz, H\"older, or logarithmic stability modulus.

    \item We establish deterministic and average-case error estimates for DeepONets, FNOs, CNOs, kernel operator regression, and PCA-Net.

    \item We derive residual-based uniform and population error estimates, including finite-sample and input-compression effects.

    \item We provide numerical results that underpin our theoretical findings. 
\end{itemize}

% =============================================================================
\section{Literature review}
\label{sec:literature-review}

\paragraph{Numerical approximation of unique continuation problems.}
Unique continuation and data-assimilation problems are classically severely
ill-posed, and their numerical approximation has therefore been closely tied
to regularization and conditional stability. Early approaches include
quasi-reversibility methods, for instance the mixed formulation of
\citet{Bourgeois2005}, while stabilized finite element methods provide an
alternative in which regularization is introduced at the discrete level
\citep{Burman2013}. More recently, least-squares and residual-minimization
methods have been designed so that the norms appearing in the discrete
functional reflect the conditional stability of the continuous problem
\citep{DahmenMonsuurStevenson2023}. In this direction,
\citet{BurmanNechitaOksanen2025} formalize a notion of optimal approximation
for conditionally stable unique-continuation problems: the attainable
convergence rate is determined jointly by the approximation properties of the
discrete space and by the stability modulus of the continuous inverse
problem. This perspective is closely related to the stability-based error
analysis used throughout the present work. 

An important related line of research exploits additional low-dimensional
structure in the unknown boundary trace. Burman and Oksanen
\citeyearpar{BurmanOksanen2024} consider elliptic unique continuation under the
assumption that the Dirichlet trace belongs to a finite-dimensional space.
This additional structural assumption changes the stability of the problem:
they obtain Lipschitz stability and construct a finite element method with
optimal a priori and a posteriori error estimates. Population or ``collective''
data can be used to identify such low-dimensional structure. For the Stokes
system, Boulakia, James, and Lombardi \citeyearpar{BoulakiaJamesLombardi2025}
regularize the unique-continuation problem by requiring the solution to remain
close to a finite-dimensional subspace extracted from a database of population
measurements, obtaining improved global approximation results for velocity and
pressure.

\paragraph{Learning-based approaches.}
Physics-informed neural networks provide another route to unique
continuation by minimizing the PDE and observation residuals directly.
Mishra and Molinaro \citeyearpar{Mishra1} derive conditional-stability-based
generalization estimates for PINNs applied to the Poisson, heat, wave, and
Stokes data-assimilation problems. The Helmholtz counterpart is considered by
Nechita \citeyearpar{Nechita2023HelmholtzPINN}, where the effect of the wave number
and observation geometry on the stability and performance of PINNs is also
studied. These works approximate one realization of the inverse problem at a
time. The present paper instead focuses on learning the continuation
\emph{operator}, so that one learned map can be evaluated for a family of
forcing and observation data.

A related operator-learning methodology is developed by Larson, Lundholm, and
Persson \citeyearpar{LarsonLundholmPersson2024}, who learn parameter-to-finite-element
solution maps using multilayer perceptrons and energy minimization. Their
parameter variables may represent boundary values, right-hand sides, or other
PDE data. This finite-element/operator-learning viewpoint forms an important
ingredient in the recent work of Burman, Larson, Larsson, and Lundholm
\citeyearpar{BurmanLarsonLarssonLundholm2025}, which addresses unique continuation
with a large database of boundary observations.
A related approach is developed by
\citet{LarsonLundholmPersson2024,BurmanLarsonLarssonLundholm2025}, where
low-dimensional boundary representations are learned from population data and
used to stabilize unique continuation. Their analysis relies on finite-dimensional boundary traces, which can yield
Lipschitz stability and global $H^1$ error estimates. Our framework instead
retains the original conditional stability of the continuation problem and
propagates its modulus through operator-learning error bounds. Thus, under an
$H^1$ prior, elliptic continuation remains logarithmically stable globally in
$H^q(D)$, $q<1$, and H\"older stable in interior $H^1$ norms.

%=============================================================================
\section{Mathematical preliminaries}

\subsection{Abstract PDE and unique-continuation setup}
\label{subsec:abstract-pde-setup}

We first record the abstract data-assimilation framework that underlies all of
our examples. The formulation follows the setup of \citet[Section~2.1]{Mishra1},
with two adaptations for operator learning: we keep the reconstruction norm
abstract, since the justified target topology depends on the PDE, and we allow
known auxiliary boundary or initial data to be appended to the input when they
are part of a particular example.

\paragraph{Domain and function spaces.}
Let $\mathcal Q\subset\R^{\bar d}$, $\bar d\geq1$, be a bounded domain with
sufficiently regular boundary, and let $\mathcal Q'\subset\mathcal Q$ be the
observation domain. Stationary problems correspond to $\mathcal Q=D$, while
for evolutionary problems we use a space--time cylinder such as
$\mathcal Q=(0,T)\times D$. Let
\[
 \mathcal X=L^{p_x}(\mathcal Q;\R^{m_x}),\qquad
 \mathcal Y=L^{p_y}(\mathcal Q;\R^{m_y}),\qquad
 \mathcal Z=L^{p_z}(\mathcal Q';\R^{m_z}),
\]
with $1\leq p_x,p_y,p_z<\infty$, and let
\[
 \mathcal X_*\hookrightarrow\mathcal X,\qquad
 \mathcal Y_*\hookrightarrow\mathcal Y,\qquad
 \mathcal Z_*\hookrightarrow\mathcal Z
\]
be Banach spaces that encode the regularity required by the differential and
observation operators. When boundary or initial traces are needed, let
$\overline{\mathcal X}$ and $\overline{\mathcal Y}$ be corresponding Banach
trace and boundary-data spaces.

\paragraph{The forward problem.}
Let
\[
 \mathscr D:\mathcal X_*\to\mathcal Y_*
\]
be the differential operator and let $f\in\mathcal Y_*$. The abstract PDE is
\begin{equation}\label{eq:abstract-forward-pde}
 \mathscr D(u)=f\qquad\text{in }\mathcal Q.
\end{equation}
If the fully specified forward problem contains boundary or initial data, we
write them in the generic form
\begin{equation}\label{eq:abstract-forward-boundary}
 \mathscr B(\operatorname{Tr}u)=f_b,
\end{equation}
where $\operatorname{Tr}:\mathcal X_*\to\overline{\mathcal X}$ is the
appropriate trace operator and
$\mathscr B:\overline{\mathcal X}\to\overline{\mathcal Y}$ is bounded on the
chosen spaces. Initial conditions are included in \eqref{eq:abstract-forward-boundary}
when $\mathcal Q$ is a space--time domain. As in the standard forward setting,
we assume that the fully prescribed problem
\eqref{eq:abstract-forward-pde}--\eqref{eq:abstract-forward-boundary} is
well posed whenever it is invoked.

The basic regularity assumptions corresponding to $(\mathrm H1)$--$(\mathrm
H4)$ in \citet{Mishra1} are simply that
\begin{equation}\label{eq:abstract-H1-H4}
 \mathscr D(u)\in\mathcal Y_*,\quad f\in\mathcal Y_*,\qquad
 \mathscr L(u)\in\mathcal Z_*,\quad g\in\mathcal Z_*,
\end{equation}
for the states and data under consideration, where the observation operator
$\mathscr L$ is introduced next.

\paragraph{The unique-continuation or data-assimilation problem.}
In the canonical unique-continuation problem, the boundary data $f_b$ are not
available. Instead, one observes
\begin{equation}\label{eq:abstract-observation}
 \mathscr L(u)=g\qquad\text{on }\mathcal Q',
\end{equation}
where $\mathscr L:\mathcal X_*\to\mathcal Z_*$ is the restriction or more
general observation operator and $g\in\mathcal Z_*$. The inverse problem is to
recover the state $u$ from the forcing and observation data. Once $u$ is
recovered, the missing boundary or initial trace can also be recovered through
$\operatorname{Tr}u$. In examples in which some boundary or initial datum is
known and prescribed, that datum is simply appended to the data vector and its
mismatch is included among the residual components.

Let $X_{\rm data}$ denote the resulting natural data space; in the canonical
case $X_{\rm data}=\mathcal Y_*\times\mathcal Z_*$. Define the compatible data
set by
\begin{equation}\label{eq:abstract-compatible-data}
 \mathcal D(S):=
 \left\{\begin{aligned}
 v\in X_{\rm data}:\;&\ \exists!\,u\in\mathcal X_*\text{ satisfying the PDE and observations,}\\
 &\ \text{together with all prescribed auxiliary data represented by }v
 \end{aligned}\right\}.
\end{equation}
For $v\in\mathcal D(S)$, define the full-state solution or continuation
operator by
\begin{equation}\label{eq:abstract-continuation-operator}
 S(v)=u.
\end{equation}
Thus $S$ returns the compatible state solving the PDE and observation
constraints. The approximation error need not be measured on the entire state
in the same norm: below $Y$ denotes the PDE-specific reconstruction norm, and
$\norm{S(v)}_Y$ is understood as the corresponding norm of the relevant
restriction or component when appropriate. The operator-learning problem
studied in this paper is the approximation of $S$ on a prescribed subset
$K\subset\mathcal D(S)$.

\paragraph{Conditional stability.}
The analysis relies on conditional stability of the underlying continuation
problem. On an admissible class with uniform a priori bounds, we assume that
\begin{equation}\label{eq:abstract-modulus-stability}
 \norm{u_1-u_2}_{Y}
 \leq
 C_{\rm st}\,
 \omega\!\left(
   \norm{\mathscr D(u_1)-\mathscr D(u_2)}_{\mathcal Y}
   +\norm{\mathscr L(u_1)-\mathscr L(u_2)}_{\mathcal Z}
 \right),
\end{equation}
with the discrepancies of any prescribed boundary or initial data added when
appropriate. Here $\omega$ is a nondecreasing modulus with $\omega(0)=0$ and
$Y$ is the PDE-specific reconstruction space. Consequently, on a compatible
data class $K$,
\begin{equation}\label{eq:abstract-S-continuity}
 \norm{S(v_1)-S(v_2)}_Y
 \leq
 C_{\rm st}\,
 \omega_S\!\left(\norm{v_1-v_2}_{X_{\rm data}}\right),
 \qquad v_1,v_2\in K.
\end{equation}
This is the continuity estimate used in the operator-approximation results
below; alternatively, we use the graph topology when appropriate.

\paragraph{Forward-data operator.}
For the linear problems, let $\mathcal T$ collect the PDE, observation, and
prescribed auxiliary constraints,
\begin{equation}\label{eq:abstract-forward-data-operator}
 \mathcal T w
 =
 \bigl(\mathscr D w,\mathscr L w,
       \mathscr B(\operatorname{Tr}w)\bigr),
\end{equation}
with unused components omitted. Whenever the residual topology is weaker than
the natural data topology, we identify $X_{\rm data}$ with its natural image in
the residual-data space. Thus every compatible datum satisfies
\begin{equation}\label{eq:abstract-forward-data-identity}
 \mathcal T S(v)=v,\qquad v\in\mathcal D(S).
\end{equation}
This identity is the basis of the residual-based operator estimates.

\subsection{Operator learning}

In the applications below, the target operator $F^\dagger$ is the
continuation operator $S$ from \eqref{eq:abstract-continuation-operator}. The input topology is either the
inherited natural topology $X_{\rm data}$ on an a priori bounded compatible
class, in which case continuity is supplied by
\eqref{eq:abstract-S-continuity}, or a graph topology on $\mathcal D(S)$.
A parametric model learns $S$ from paired inputs and solution labels
drawn from a distribution $\mu$. The supervised loss and sampling model,
including noisy labels, are specified in \Cref{subsec:supervised-learning}.

Architectures for operator learning include DeepONets \citep{Lu2019LearningNO,lanthaler2022error}, Fourier neural operators \citep{Kovachki2021OnUA}, convolutional neural operators \citep{Raonic2023ConvolutionalNO}, graph neural operators, wavelet neural operators, nonlocal neural operators, PCA-Nets \citep{lanthaler2023operator}, and kernel-based operator regression \citep{BATLLE2023112549}, or CHONKNORIS \citep{Bacho26OLMP}. In this paper the approximation analysis is stated in a form that applies to several of these architectures, with special emphasis on DeepONets and PCA-type decompositions.

We focus on linear forward problems. Nonlinear problems require
separate stability and approximation arguments.

Other methods for solving forward and inverse problems include PINNs, Deep-Ritz, DeepGalerkin, Gaussian Processes based and other methods, see, e.g., \citep{BLW26KROM, DMB27DPINN, RaissiPerdikarisKarniadakis2019PINN,EYu2018DeepRitz, SirignanoSpiliopoulos2018DGM, LagarisLikasFotiadis1998NeuralSolvers,KharazmiZhangKarniadakis2021hpVPINNs, ZangBaoYeZhou2020WeakAdversarial, HanJentzenE2018DeepBSDE, LBK24EE}, and the references therein. 

\subsection{A deterministic DeepONet approximation theorem}

The following abstract theorem will be used repeatedly. It is independent of
the particular PDE and decomposes the approximation error into four
interpretable terms. In the conditional-stability regime we take
$X=X_{\rm data}$, $K\subset\mathcal D(S)$, and use the PDE-specific modulus
from \eqref{eq:abstract-S-continuity}. In the graph-norm regime, $X$ is the
corresponding graph space and the modulus is Lipschitz. In both cases $Y$ is
the PDE-justified target norm.

\begin{theorem}[Deterministic DeepONet error decomposition]\label{thm:abstract-deeponet}
Let \(X\) and \(Y\) be Banach spaces, let \(K\subset\widetilde K\subset X\) with \(K\) compact, and let \(S:\widetilde K\to Y\) be uniformly continuous with a nondecreasing modulus of continuity \(\omega_S\). Let \(P_m:X\to X\) be a stable finite-rank input projection with \(P_m(K)\subset\widetilde K\) satisfying
\[
    \sup_{v\in K}\norm{v-P_mv}_X\leq \eta_m.
\]
Let \(Q_p:Y\to Y\) be a finite-rank output projection of the form
\[
    Q_py=\sum_{k=1}^p c_k(y)\psi_k,
\]
where \(c_k\in Y'\) and \(\psi_k\in Y\), and assume
\[
    \sup_{v\in K}\norm{S(P_mv)-Q_pS(P_mv)}_Y\leq \xi_p.
\]
Assume that the trunk networks \(\psi_k^\theta\) and branch networks \(b_k^\theta\) satisfy
\[
    \max_{1\leq k\leq p}\norm{\psi_k-\psi_k^\theta}_Y
    \leq \eps_{\rm tr},
\]
and
\[
    \max_{1\leq k\leq p}\sup_{v\in K}
    \abs{c_k(S(P_mv))-b_k^\theta(v)}
    \leq \eps_{\rm br}.
\]
Define
\[
    S_\theta(v):=\sum_{k=1}^p b_k^\theta(v)\psi_k^\theta.
\]
Then
\[
    \sup_{v\in K}\norm{S(v)-S_\theta(v)}_Y
    \leq
    \omega_S(\eta_m)+\xi_p+B_p\eps_{\rm tr}+A_p p\eps_{\rm br},
\]
where
\[
    B_p:=\sup_{v\in K}\sum_{k=1}^p\abs{c_k(S(P_mv))},
    \qquad
    A_p:=\max_{1\leq k\leq p}\norm{\psi_k^\theta}_Y.
\]
\end{theorem}
The proof is given in \Cref{app:general-proofs}.

\paragraph{Output approximation on the true solution set.}
An equivalent useful variant replaces the hypothesis on $S(P_mK)$ by
$\zeta_p:=\sup_{v\in K}\norm{(I-Q_p)S(v)}_Y$. The identity
\[
 S(v)-S_\theta(v)=(I-Q_p)S(v)+Q_p(S(v)-S(P_mv))
                         +(Q_pS(P_mv)-S_\theta(v))
\]
gives
\begin{equation}\label{eq:abstract-true-output}
 \sup_K\norm{S-S_\theta}_Y
 \leq \norm{Q_p}_{\mathcal L(Y)}\omega_S(\eta_m)
       +\zeta_p+B_p\eps_{\rm tr}+A_pp\eps_{\rm br}.
\end{equation}
Here no higher regularity of $S(P_mK)$ is needed to estimate $\zeta_p$.
The triangle-inequality arguments also allow a continuous reconstruction
$P_m=R_mE_m$, with finite encoder $E_m$ and compatible reconstruction $R_m$;
linearity or idempotence is not needed for these error decompositions.

\subsection{Graph norms and compatible data spaces}

For the abstract problem above, the compatible data set is precisely
$\mathcal D(S)\subset X_{\rm data}$. If the continuation map
$S:\mathcal D(S)\to V$ has a closed graph in a full-state space $V$, its graph
topology is induced by
\[
    \norm{v}_{\mathfrak H(S)}^2
    :=\norm{v}_{X_{\rm data}}^2+\norm{S(v)}_V^2.
\]
This makes $S:\mathfrak H(S)\to V$ bounded by construction. Approximation
errors may still be measured in a weaker or restricted PDE-specific norm $Y$.
These are the graph topologies used in the PDE sections below.

\begin{lemma}[Abstract graph-norm lemma]\label[lemma]{lem:graph-norm}
Let \(X\) and \(Y\) be Hilbert spaces, and let \(S:\mathcal D(S)\subset X\to Y\) be a linear operator. If \(\mathcal D(S)\) is equipped with the graph norm
\[
    \norm{v}_{\mathcal D(S)}^2:=\norm{v}_X^2+\norm{Sv}_Y^2,
\]
and the graph of \(S\) is closed in \(X\times Y\), then \(\mathcal D(S)\) is a Hilbert space and
\[
    \norm{Sv}_Y\leq \norm{v}_{\mathcal D(S)}.
\]
\end{lemma}

\begin{proof}
Completeness follows from the closedness of the graph. The bound is immediate from the definition of the norm.
\end{proof}

\subsection{Generic residual-based error estimates}
\label{subsec:residual-operator-framework}

The target of residual-based learning is still the continuation operator $S$.
Residuals measure a defect in the known PDE and data constraints, and give
an error certificate without evaluating the unknown full solution $S(v)$.
They may be used as a training loss or to assess a supervised predictor, e.g., a neural operator;
they do not replace the continuation operator by a different prediction target.

\paragraph{The residual as an operator defect.}
Use the notation of \Cref{subsec:abstract-pde-setup}. Let
$K\subset\mathcal D(S)$, let $V$ be the residual-admissible full-state space,
and let $Z=Z_{\rm res}$. By \eqref{eq:abstract-forward-data-identity},
$\mathcal T S(v)=v$, where the natural embedding into $Z$ is understood when
needed.

A learned full-state map $S_\theta:K\to V$ has residual operator and state
error
\begin{equation}\label{eq:operator-residual-identity}
 \mathcal R_\theta(v):=\mathcal T S_\theta(v)-v
 =\mathcal T e_\theta(v),\qquad
 e_\theta(v):=S_\theta(v)-S(v).
\end{equation}
All derivatives act on the physical variables of the predicted state,
not on its input $v$. All forward components needed by the continuation
problem must be included: a PDE residual alone generally does not identify
the solution without its observation and any prescribed boundary data.

Let $\mu$ be a probability measure on $K$ and assume the maps and losses
below are measurable, with the stated norms finite. Define
\begin{align}
 \rho_\theta(v)&:=\norm{\mathcal R_\theta(v)}_Z, &
 \varepsilon_{\infty}(\theta)&:=\sup_{v\in K}\rho_\theta(v),
 \label{eq:residual-uniform-definition}\\
 \mathcal J(\theta)&:=\int_K\rho_\theta(v)^2\,d\mu(v), &
 \varepsilon_2(\theta)&:=\mathcal J(\theta)^{1/2}.
 \label{eq:residual-population-definition}
\end{align}
The corresponding solution-operator errors are
\begin{equation}\label{eq:operator-error-norms}
 \begin{aligned}
 \mathcal E_{\infty,Y}(\theta)&:=
       \sup_{v\in K}\norm{S_\theta(v)-S(v)}_Y,\\
 \mathcal E_{2,Y}(\theta)&:=
       \left(\int_K\norm{S_\theta(v)-S(v)}_Y^2\,d\mu(v)\right)^{1/2}.
 \end{aligned}
\end{equation}
These are errors of maps on $K$, not necessarily bounded-linear-operator
norms. The predictor may be nonlinear. Compactness of $K$ is not needed
for the residual implication itself; uniform PDE hypotheses and constants
are needed. For statistical conclusions, any conditional prior must hold
uniformly over the admissible hypothesis class, independently of sample
size and discretization. A uniform bound on both true and predicted states
is a sufficient way to bound their difference.

\begin{lemma}[Residual-to-operator conversion]\label[lemma]{lem:residual-operator-conversion}
Suppose all state errors under consideration satisfy
\[
 \norm{e_\theta(v)}_Y\leq\Omega(\rho_\theta(v)),
\]
where $\Omega$ is nondecreasing, $\Omega(0)=0$, and its constants and priors
are uniform over $v$ and $\theta$. Then
\begin{equation}\label{eq:uniform-residual-conversion}
 \mathcal E_{\infty,Y}(\theta)
 \leq\Omega(\varepsilon_{\infty}(\theta)).
\end{equation}
If $\Omega(t)=C A^{1-\alpha}t^\alpha$ with $0<\alpha\leq1$, then
\begin{equation}\label{eq:holder-residual-conversion}
 \mathcal E_{2,Y}(\theta)
 \leq C A^{1-\alpha}\mathcal J(\theta)^{\alpha/2}.
\end{equation}
The case $\alpha=1$ is Lipschitz and requires no prior $A$ when the
underlying PDE estimate is unconditional. If instead
\[
 \norm{e_\theta(v)}_Y\leq C L\Lambda_{\gamma,A}(\rho_\theta(v)),
 \qquad \norm{e_\theta(v)}_Y\leq C_0L,
\]
with fixed $A,L,\gamma>0$, then
\begin{equation}\label{eq:log-residual-conversion}
 \mathcal E_{2,Y}(\theta)
 \leq C_1L\Lambda_{\gamma,A}(\mathcal J(\theta)^{1/2}).
\end{equation}
Here $\Lambda$ is the normalized logarithmic factor defined in
\eqref{eq:log-factor}; the constant $C_1$ may differ from $C$.
For an $H^1$ elliptic prior one takes $L=A$.
\end{lemma}
The proof is given in \Cref{app:general-proofs}.

\paragraph{Finite training losses and generalization.}
For independent inputs $v_1,\ldots,v_N$ with law $\mu$, let
\[
 \widehat{\mathcal J}_N(\theta):=
        \frac1N\sum_{i=1}^N\rho_\theta(v_i)^2
\]
be the exact empirical residual loss, and let
$\widehat{\mathcal J}^{\rm disc}_{N,h}$ be its numerical evaluation at
resolution $h$. Both use input data rather than full solution labels.

\begin{theorem}[Residual training and operator generalization]
\label{thm:residual-training}
Assume that on an event of probability at least $1-\eta$,
\begin{equation}\label{eq:residual-training-deviations}
 \begin{aligned}
 \sup_{\theta\in\Theta}
  |\mathcal J(\theta)-\widehat{\mathcal J}_N(\theta)|
       &\leq\Gamma_N,\\
 \sup_{\theta\in\Theta}
  |\widehat{\mathcal J}_N(\theta)
       -\widehat{\mathcal J}^{\rm disc}_{N,h}(\theta)|
       &\leq Q_{N,h}.
 \end{aligned}
\end{equation}
For any data-dependent $\widehat\theta\in\Theta$, define
\begin{equation}\label{eq:residual-training-certificate}
 \mathcal B_{N,h}:=
 \widehat{\mathcal J}^{\rm disc}_{N,h}(\widehat\theta)
                     +\Gamma_N+Q_{N,h}.
\end{equation}
Then $\mathcal J(\widehat\theta)\leq\mathcal B_{N,h}$ on that event.
If, in addition, the optimization error satisfies
\[
 \widehat{\mathcal J}^{\rm disc}_{N,h}(\widehat\theta)
 \leq\inf_{\theta\in\Theta}
       \widehat{\mathcal J}^{\rm disc}_{N,h}(\theta)
          +\varepsilon_{\rm opt},
\]
then
\begin{equation}\label{eq:residual-training-oracle}
 \mathcal J(\widehat\theta)\leq\mathcal O_{N,h},\qquad
 \mathcal O_{N,h}:=\inf_{\theta\in\Theta}\mathcal J(\theta)
               +2\Gamma_N+2Q_{N,h}+\varepsilon_{\rm opt}.
\end{equation}
Consequently, either $b=\mathcal B_{N,h}$ or, under the optimization
hypothesis, $b=\mathcal O_{N,h}$ may replace $\mathcal J(\widehat\theta)$
in \eqref{eq:holder-residual-conversion}--\eqref{eq:log-residual-conversion}.
These conclusions are population operator-error bounds, not uniform
bounds over $K$ from a finite training average alone.
\end{theorem}
The proof is given in \Cref{app:general-proofs}.

The bound $\Gamma_N$ must concern the residual-loss class
$\mathcal L_{\rm res}:=\{v\mapsto\rho_\theta(v)^2:\theta\in\Theta\}$.
For example, if $0\leq\rho_\theta(v)^2\leq B_{\rm res}$ uniformly, the
covering argument of \Cref{thm:covering-generalization} gives, for a fixed
$\epsilon>0$,
\[
 \Gamma_N=2\epsilon+B_{\rm res}
 \sqrt{\frac{\log\mathcal N_\infty(\epsilon,\mathcal L_{\rm res})
                       +\log(2/\eta)}{2N}}.
\]
An $H^1$ state bound alone does not bound second-derivative residuals or
prove this entropy hypothesis. Also, $Q_{N,h}$ must control the actual
continuum norms, including derivative or boundary norms where used; a
small collocation loss alone is not such a bound. If quadrature is random,
its probability statement is included in the joint event in
\eqref{eq:residual-training-deviations}. No independence between a trained
parameter and that event is required because the deviations are uniform.

To estimate $\inf_\Theta\mathcal J$, one needs approximation in a norm
controlling $\mathcal T$, rather than only a weak output norm. Whenever
$\norm{\mathcal Tw}_Z\leq C_T\norm{w}_{V_*}$ on a chosen state space,
\[
 \inf_{\theta\in\Theta}\mathcal J(\theta)^{1/2}
 \leq C_T\inf_{\theta\in\Theta}
              \norm{S_\theta-S}_{L^2(\mu;V_*)}.
\]
This links residual approximation to an appropriate architecture estimate;
it is not an automatic consequence of an $L^2$ output-approximation rate.

\paragraph{Input compression and reconstructed data.}
Let $E_m$ be a finite encoder and let
$S_{\theta,m}(v)=F_\theta(E_mv)\in V$ be the decoded full state.
If the residual is evaluated against the original $v$, the preceding
results apply directly to this map, with no separate encoding term.
If instead it is evaluated against $\widetilde v_m=R_mE_mv\in X$, set
\[
 \widetilde{\mathcal R}_{\theta,m}(v)
       :=\mathcal T F_\theta(E_mv)-\widetilde v_m.
\]
Then
\begin{equation}\label{eq:residual-encoding-identity}
 \mathcal R_{\theta,m}(v)=\widetilde{\mathcal R}_{\theta,m}(v)
                           +(\widetilde v_m-v).
\end{equation}
Use tildes on $\varepsilon_\infty$ and $\mathcal J$ for the norm and loss
of $\widetilde{\mathcal R}_{\theta,m}$. Define $\eta_{m,\infty}:=\sup_K\norm{\widetilde v_m-v}_Z$ and
$\eta_{m,2}:=\norm{\widetilde v_m-v}_{L^2(\mu;Z)}$.
The triangle and Minkowski inequalities imply
\begin{equation}\label{eq:residual-encoding-bounds}
 \begin{aligned}
 \varepsilon_\infty(\theta,m)&\leq
       \widetilde\varepsilon_\infty(\theta,m)+\eta_{m,\infty},\\
 \varepsilon_2(\theta,m)&\leq
       \widetilde{\mathcal J}(\theta,m)^{1/2}+\eta_{m,2}.
 \end{aligned}
\end{equation}
Apply \Cref{lem:residual-operator-conversion} to these upper bounds for the
true residual. With a finite-sample bound
$\widetilde{\mathcal J}(\widehat\theta,m)\leq\widetilde b$ from
\Cref{thm:residual-training}, the population residual argument becomes
$\sqrt{\widetilde b}+\eta_{m,2}$. The reconstruction need not be compatible:
$S(\widetilde v_m)$ is never evaluated. The true input must remain
compatible, the prediction must remain residual-admissible, and all
conditional priors must still hold. Compression can impose a nonzero best
residual error when different inputs have the same encoding. An error
already measured in solution space is instead added directly, not passed
through the PDE modulus a second time.

% =============================================================================
\section{The Poisson equation}
\label{sec:poisson}

\subsection{The inverse problem for the Poisson equation}

Let \(D\subset\R^d\) be an open, bounded, simply connected set with smooth boundary \(\bd D\). We consider the Poisson equation
\begin{equation}\label{eq:poisson}
    -\Delta u=f \quad \text{in }D,
\end{equation}
where \(f\in L^2(D)\). A function \(u\in H^1(D)\) solves \eqref{eq:poisson} weakly if
\begin{equation}\label{eq:poisson-weak}
    \int_D \nabla u\cdot\nabla v\,dx
    =
    \int_D f v\,dx
    \qquad\forall v\in H_0^1(D).
\end{equation}
Let \(D'\Subset D\) be an open observation subdomain with smooth boundary. The unique continuation data are
\begin{equation}\label{eq:poisson-data}
    u|_{D'}=g,
\end{equation}
with \(g\in H^1(D')\). The inverse problem is to recover \(u\) on \(D\) from \((f,g)\).

\paragraph{Instantiation of the abstract framework.}
Here $\mathcal Q=D$, $\mathcal Q'=D'$, and
\begin{equation}\label{eq:poisson-abstract-identification}
 \mathscr D_Pu:=-\Delta u,\qquad
 \mathscr L_Pu:=u|_{D'},\qquad
 X_{{\rm data},P}=:X_P=L^2(D)\times H^1(D').
\end{equation}
There is no prescribed boundary component in the continuation data. The
compatible domain $\mathcal D(S_P)$ is denoted by $\HP$ in
\Cref{def:poisson-graph-space}; the continuation operator is
$S_P=\SP$. On the residual-admissible
state space
\begin{equation}\label{eq:poisson-residual-state-space}
 V_P:=\{w\in H^1(D):\Delta w\in L^2(D)\},\qquad
 Z_P:=L^2(D)\times H^1(D'),
\end{equation}
the unified forward-data operator \eqref{eq:abstract-forward-data-operator}
becomes
\begin{equation}\label{eq:poisson-forward-data-operator}
 \mathcal T_Pw=(\mathscr D_Pw,\mathscr L_Pw)
              =(-\Delta w,w|_{D'}).
\end{equation}

\subsection{Conditional stability}

We use the conditional $L^2$ stability estimates of
\citet[Theorems 5.1 and 5.3]{ALE1} and the interior energy estimate for the
Poisson equation. The same distinction between interior and global $L^2$
stability appears in Burman--Oksanen's course notes.\footnote{E. Burman and
L. Oksanen, \emph{Weakly consistent regularisation methods for ill-posed
problems}, Theorem 1 and Remark 2,
\url{https://discovery.ucl.ac.uk/id/eprint/10073819/1/IHP_BO.pdf}.}
Weak solutions are understood as in \citet{GilTru77EPDE}. In particular, we
use the global $L^2$ conclusion of the underlying stability theorem, rather
than the global $H^1$ left-hand side printed in
\citet[Theorem 3.1, equation (3.6)]{Mishra1}.

% [continuation correction] The prior and the global target are distinct.
\begin{theorem}[Poisson unique continuation stability]\label{thm:poisson-stability}
Let $u\in H^1(D)$ solve \eqref{eq:poisson-weak}, let $u|_{D'}=g$, and assume
$\norm{u}_{H^1(D)}\leq M$, where $M>0$. Put
$\delta=\norm{f}_{L^2(D)}+\norm{g}_{H^1(D')}$.
For every $E$ with $D'\Subset E\Subset D$, there are $C_E>0$ and
$\theta_E\in(0,1)$ such that
\begin{equation}\label{eq:poisson-interior-stability}
    \norm{u}_{H^1(E)}
    \leq C_EM^{1-\theta_E}\delta^{\theta_E}.
\end{equation}
At the global level there are $C>0$ and $\beta\in(0,1)$ such that
\begin{equation}\label{eq:poisson-global-stability}
    \norm{u}_{L^2(D)}\leq CM\Lambda_{\beta,M}(\delta).
\end{equation}
Consequently, for each $0\leq q<1$,
\begin{equation}\label{eq:poisson-Hq-stability}
    \norm{u}_{H^q(D)}\leq C_qM\Lambda_{\beta(1-q),M}(\delta).
\end{equation}
The exponents $\theta_E$ and $\beta$ need not coincide. The constants depend
on the geometry and, where indicated, on $q$.
\end{theorem}
The proof is given in \Cref{app:stability-proofs}.

Thus \Cref{thm:poisson-stability} is the specialization of
\eqref{eq:abstract-modulus-stability}. On a class whose differences satisfy
$\norm{u_1-u_2}_{H^1(D)}\leq A$, the corresponding operator moduli may be
written, up to fixed geometric constants, as
\begin{equation}\label{eq:poisson-operator-moduli}
 \omega_{P,E,A}(t)=A^{1-\theta_E}t^{\theta_E},\qquad
 \omega_{P,q,A}(t)=A\Lambda_{\beta(1-q),A}(t),\quad 0\leq q<1,
\end{equation}
for the targets $H^1(E)$ and $H^q(D)$, respectively.

\begin{remark}[Continuity and stronger priors]\label[remark]{rem:poisson-stronger-prior}
On the compatible class $\mathcal A_{P,M}=\{v:\norm{\SP v}_{H^1(D)}\leq M\}$,
apply the theorem to differences, whose $H^1$ norm is at most $2M$. This
proves continuity from $X_P$ into $H^1_{\mathrm{loc}}(D)$ and into global
$H^q(D)$ for $q<1$. It also gives continuity into $H^1(D)$ with its weak
topology: bounded sequences have weakly convergent subsequences, and the PDE
and observations identify every such limit by uniqueness. The weak topology
on a bounded ball of $H^1(D)$ is metrizable.

If additionally $\norm{u}_{H^r(D)}\leq M_r$ for some $r>1$, interpolation
gives the stronger-prior estimate
\begin{equation}\label{eq:poisson-higher-prior}
 \norm{u}_{H^q(D)}
 \leq C M^{1-q/r}M_r^{q/r}\Lambda_{\beta(1-q/r),M}(\delta),
 \qquad 0\leq q<r.
\end{equation}
In particular the global $H^1$ logarithmic exponent is $\beta(r-1)/r$ under
this stronger prior. An $L^2(D')$ observation discrepancy may replace
$H^1(D')$ in the stability estimates. Sharper weak source norms require the
corresponding stated PDE estimate and interior regularity hypotheses.
\end{remark}

\subsection{The compatible data space and graph norm}

\begin{definition}[Poisson compatible data space]\label[definition]{def:poisson-graph-space}
Consistently with \eqref{eq:abstract-compatible-data}, define
\[
\mathcal D(S_P)=\HP:=
\left\{
(f,g)\in X_P:
\exists!\,u\in H^1(D)\text{ satisfying }\eqref{eq:poisson-weak}\text{ and }u|_{D'}=g
\right\}.
\]
For \(v=(f,g)\in\HP\), write \(\SP v=u\). Equip \(\HP\) with
\[
    \norm{v}_{\HP}^2
    :=
    \norm{f}_{L^2(D)}^2+
\norm{g}_{H^1(D')}^2+
\norm{\SP v}_{H^1(D)}^2.
\]
\end{definition}

\begin{theorem}[Poisson graph-norm well-posedness]\label{thm:poisson-graph}
The space \((\HP,\norm{\cdot}_{\HP})\) is a Hilbert space and
\[
    \norm{\SP v}_{H^1(D)}\leq \norm{v}_{\HP}
    \qquad\forall v\in\HP.
\]
Therefore \(\SP:\HP\to H^1(D)\) is a bounded linear operator.
\end{theorem}
The proof is given in \Cref{app:stability-proofs}.

\begin{proposition}[Why the inherited data norm is insufficient]\label[proposition]{prop:poisson-instability}
In general, $\SP$ is not continuous from $\HP$ equipped with the inherited
norm of $X_P=L^2(D)\times H^1(D')$ into strong $H^1(D)$, even on an
$X_P$-compact set whose solutions have $H^1(D)$ norm at most one.
\end{proposition}

\begin{proof}
Let $D=B_1(0)\subset\R^2$ and $D'=B_\rho(0)$, where $0<\rho<1$. Set
\[
 h_n(r,\vartheta)=r^n\cos(n\vartheta),\qquad
 a_n=\left(\pi n+\frac{\pi}{2n+2}\right)^{-1/2},\qquad u_n=a_nh_n.
\]
Direct computation gives
\[
 \norm{h_n}_{L^2(B_R)}^2=\frac{\pi R^{2n+2}}{2n+2},\qquad
 \norm{\nabla h_n}_{L^2(B_R)}^2=\pi nR^{2n}.
\]
Thus $u_n$ is harmonic, $\norm{u_n}_{H^1(B_1)}=1$, and
$\norm{u_n}_{H^1(B_\rho)}\leq\rho^n\to0$. The compatible data
$v_n=(0,u_n|_{D'})$ converge to zero in $X_P$, but
$\norm{\SP v_n}_{H^1(D)}=1$. Moreover, $K=\{0,v_1,v_2,\ldots\}$ is compact
in $X_P$. No modulus tending to zero can therefore yield strong global
$H^1$ continuity on this bounded class.
\end{proof}

\subsection{Poisson DeepONet approximation estimates}

For compact $K\subset\HP$, the graph-norm estimate is
\Cref{thm:abstract-deeponet} with $X=\HP$, $Y=H^1(D)$, $S=\SP$, and
$\omega_{\SP}(t)=\norm{\SP}_{\mathcal L(\HP,H^1(D))}t$.

\begin{theorem}[Poisson DeepONet estimate under conditional stability]\label{thm:poisson-deeponet-conditional}
Let $K\subset\HP$ be compact in $X_P=L^2(D)\times H^1(D')$ and suppose
\[
 \sup_{v\in K}\norm{\SP v}_{H^1(D)}\leq M,\qquad
 P_m(K)\subset\HP,\qquad
 \sup_m\sup_{v\in K}\norm{\SP(P_mv)}_{H^1(D)}\leq M.
\]
Assume $\sup_{v\in K}\norm{v-P_mv}_{X_P}\leq\eta_m$ and the output,
trunk, and branch hypotheses of \Cref{thm:abstract-deeponet}, all measured
in the same chosen target space $Y$. For $Y=H^1(E)$, $D'\Subset E\Subset D$,
\[
 \sup_{v\in K}\norm{\SP v-S_\theta v}_{H^1(E)}
 \leq C_EM^{1-\theta_E}\eta_m^{\theta_E}
       +\xi_p+B_p\eps_{\rm tr}+A_pp\eps_{\rm br}.
\]
Globally, for $Y=H^q(D)$ with $0\leq q<1$,
\[
 \sup_{v\in K}\norm{\SP v-S_\theta v}_{H^q(D)}
 \leq C_qM\Lambda_{\beta(1-q),M}(\eta_m)
       +\xi_p+B_p\eps_{\rm tr}+A_pp\eps_{\rm br}.
\]
If both $\SP(K)$ and $\SP(P_mK)$ are uniformly bounded in $H^r(D)$, $r>1$,
then $Y=H^1(D)$ is also allowed, using the modulus in
\eqref{eq:poisson-higher-prior} with $q=1$.
\end{theorem}

\begin{proof}
Apply \Cref{thm:abstract-deeponet}. The difference
$\SP v-\SP(P_mv)$ has $H^1(D)$ norm at most $2M$, so
\Cref{thm:poisson-stability} bounds the input error in the indicated $Y$.
The other three errors are estimated in that same space. Under the stronger
prior use \eqref{eq:poisson-higher-prior} on the difference.
\end{proof}

\begin{corollary}[Sobolev-rate version]\label[corollary]{cor:poisson-rates}
Assume \Cref{thm:poisson-deeponet-conditional} and, for $s>1$ and $r>1$,
\[
 \sup_{v\in K}\norm{v}_{H^s(D)\times H^s(D')}\leq M_X,\qquad
 \sup_{v\in K}\norm{\SP v}_{H^r(D)}\leq M_Y.
\]
Suppose the chosen compatible reconstruction actually achieves
$\eta_m\leq C_XM_Xm^{-(s-1)/d}$, and choose uniformly bounded output
projections with
\[
 \zeta_p:=\sup_{v\in K}\norm{(I-Q_p)\SP v}_Y
 \leq CM_Yp^{-(r-q)/d},\qquad Y=H^q(D),
\]
or $\zeta_p\leq CM_Yp^{-(r-1)/d}$ for $Y=H^1(E)$. Such spectral-type
rates are hypotheses on the actual reconstructions; independent truncation
of $f$ and $g$ need not preserve compatibility or the solution prior.
The input exponent $s-1$ reflects the $H^1(D')$ observation component.
Then
\[
\begin{aligned}
 \sup_{v\in K}\norm{\SP v-S_\theta v}_{H^1(E)}
 &\leq CM^{1-\theta_E}M_X^{\theta_E}m^{-\theta_E(s-1)/d}
       +CM_Yp^{-(r-1)/d}\\
 &\quad+B_p\eps_{\rm tr}+A_pp\eps_{\rm br},
\end{aligned}
\]
and, for $0\leq q<1$,
\[
\begin{aligned}
 \sup_{v\in K}\norm{\SP v-S_\theta v}_{H^q(D)}
 &\leq C_qM\Lambda_{\beta(1-q),M}(C_XM_Xm^{-(s-1)/d})
       +CM_Yp^{-(r-q)/d}\\
 &\quad+B_p\eps_{\rm tr}+A_pp\eps_{\rm br}.
\end{aligned}
\]
These inequalities follow from \eqref{eq:abstract-true-output}.
If additionally $\sup_m\sup_K\norm{\SP(P_mv)}_{H^r(D)}\leq M_Y$, the
global $H^1(D)$ counterpart holds with output rate $p^{-(r-1)/d}$ and
stability term
\[
 C M^{1-1/r}M_Y^{1/r}
       \Lambda_{\beta(r-1)/r,M}(C_XM_Xm^{-(s-1)/d}).
\]
\end{corollary}

The average-case Poisson estimate follows from \Cref{thm:arch-pcanet-error}
with $X=\HP$, $Y=H^1(D)$, and $S=\SP$.

\subsection{Residual-based Poisson operator error}
\label{subsec:poisson-residual-operator}

\paragraph{Residual operator and population loss.}
Let $K\subset\HP$ be a class of compatible inputs $v=(f,g)$, and let $\mu$
be a probability measure on $K$. The norms in this subsection use the
inherited data topology $X_P$, not the graph norm. Use the specialization
$V_P$, $Z_P$, and $\mathcal T_P$ from
\eqref{eq:poisson-residual-state-space}--\eqref{eq:poisson-forward-data-operator};
for compatible data, $\mathcal T_P\SP(v)=v$. For a learned continuation
operator $S_{\theta,P}:K\to V_P$, define
\begin{equation}\label{eq:poisson-operator-residual}
 \begin{aligned}
 \mathcal R_{\theta,P}(v)&:=\mathcal T_PS_{\theta,P}(v)-v
                         =(r_{\theta,P}(v),d_{\theta,P}(v)),\\
 r_{\theta,P}(v)&:=-\Delta_xS_{\theta,P}(v)-f,\\
 d_{\theta,P}(v)&:=S_{\theta,P}(v)|_{D'}-g.
 \end{aligned}
\end{equation}
No boundary residual is introduced, since boundary values are not part of
this continuation input. Let
\begin{equation}\label{eq:poisson-residual-loss}
 \begin{aligned}
 \rho_{\theta,P}(v)^2&:=\norm{r_{\theta,P}(v)}_{L^2(D)}^2
                       +\norm{d_{\theta,P}(v)}_{H^1(D')}^2,\\
 \mathcal J_P(\theta)&:=\int_K\rho_{\theta,P}(v)^2\,d\mu(v),\qquad
 \varepsilon_{P,\infty}:=\sup_K\rho_{\theta,P},\quad
 \varepsilon_{P,2}:=\mathcal J_P(\theta)^{1/2}.
 \end{aligned}
\end{equation}
These quantities do not require full solution labels $\SP(v)$.

\paragraph{Uniform and population operator estimates.}
\begin{theorem}[Residual-based Poisson operator error]
\label{thm:poisson-residual}
Assume $S_{\theta,P}(v)\in V_P$ and
\begin{equation}\label{eq:poisson-residual-prior}
 \sup_{\theta\in\Theta}\sup_{v\in K}
       \norm{S_{\theta,P}(v)-\SP(v)}_{H^1(D)}\leq A,
 \qquad A>0.
\end{equation}
For a fixed predictor, only its own bound is needed. For statistical or
convergence statements, $A$ is independent of $N,h,m$ and $\theta$.
For $D'\Subset E\Subset D$,
\begin{align}
 \sup_K\norm{S_{\theta,P}-\SP}_{H^1(E)}
  &\leq C_EA^{1-\theta_E}\varepsilon_{P,\infty}^{\theta_E},
       \label{eq:poisson-residual-uniform-local}\\
 \norm{S_{\theta,P}-\SP}_{L^2(\mu;H^1(E))}
  &\leq C_EA^{1-\theta_E}\mathcal J_P(\theta)^{\theta_E/2}.
       \label{eq:poisson-residual-population-local}
\end{align}
Globally, for $0\leq q<1$,
\begin{align}
 \sup_K\norm{S_{\theta,P}-\SP}_{H^q(D)}
  &\leq C_qA\Lambda_{\beta(1-q),A}(\varepsilon_{P,\infty}),
       \label{eq:poisson-residual-uniform-global}\\
 \norm{S_{\theta,P}-\SP}_{L^2(\mu;H^q(D))}
  &\leq C_qA\Lambda_{\beta(1-q),A}(\mathcal J_P(\theta)^{1/2}).
       \label{eq:poisson-residual-population-global}
\end{align}
For the population estimates, the prior may hold $\mu$-almost surely.
If, for some $r>1$, one additionally has
\[
 \sup_{\theta\in\Theta}\sup_{v\in K}
       \norm{S_{\theta,P}(v)-\SP(v)}_{H^r(D)}\leq B,
\]
then, for $\ell=2,\infty$, the notation in
\eqref{eq:operator-error-norms} gives
\begin{equation}\label{eq:poisson-residual-stronger-target}
 \mathcal E_{\ell,H^1(D)}(\theta)
 \leq C A^{1-1/r}B^{1/r}
              \Lambda_{\beta(1-1/r),A}(\varepsilon_{P,\ell}).
\end{equation}
Without this stronger prior, no global strong $H^1(D)$ conclusion is made.
\end{theorem}

\begin{proof}
The error $e_\theta(v)=S_{\theta,P}(v)-\SP(v)$ satisfies
$-\Delta e_\theta=r_{\theta,P}$ and $e_\theta|_{D'}=d_{\theta,P}$.
Apply \Cref{thm:poisson-stability} to each error. The sum of the two data
norms is at most $\sqrt2\rho_{\theta,P}$, absorbed into the constants.
Taking the supremum and applying
\Cref{lem:residual-operator-conversion} give the four operator bounds.
For the stronger target, interpolate the global $L^2$ estimate with the
uniform $H^r$ bound, then use the logarithmic part of that lemma with
$L=A^{1-1/r}B^{1/r}$. Bounds on both exact and predicted states suffice for
\eqref{eq:poisson-residual-prior}; membership in $H^2(D)$ alone is not a
uniform bound.
\end{proof}

\paragraph{Finite residual training and operator generalization.}
The empirical loss is $\widehat{\mathcal J}_{P,N}(\theta)
=N^{-1}\sum_i\rho_{\theta,P}(v_i)^2$ for independent inputs of law $\mu$.
Use \Cref{thm:residual-training} with this loss, hypothesis class
$\Theta$, and its own bounds $\Gamma_{P,N},Q_{P,N,h}$.
\begin{corollary}[Poisson residual-training bound]
\label[corollary]{cor:poisson-residual-training}
On the joint deviation event, put
\[
 \mathcal B_{P,N,h}:=
 \widehat{\mathcal J}^{\rm disc}_{P,N,h}(\widehat\theta)
                         +\Gamma_{P,N}+Q_{P,N,h}.
\]
Then
\begin{align}
 \norm{S_{\widehat\theta,P}-\SP}_{L^2(\mu;H^1(E))}
 &\leq C_EA^{1-\theta_E}\mathcal B_{P,N,h}^{\theta_E/2},
       \label{eq:poisson-residual-training-local}\\
 \norm{S_{\widehat\theta,P}-\SP}_{L^2(\mu;H^q(D))}
 &\leq C_qA\Lambda_{\beta(1-q),A}(\sqrt{\mathcal B_{P,N,h}}),
 \quad 0\leq q<1.
       \label{eq:poisson-residual-training-global}
\end{align}
For an approximate empirical minimizer, $\mathcal B_{P,N,h}$ may instead
be replaced in these bounds by
\[
 \mathcal O_{P,N,h}:=\inf_{\theta\in\Theta}\mathcal J_P(\theta)
               +2\Gamma_{P,N}+2Q_{P,N,h}+\varepsilon_{\rm opt}.
\]
\end{corollary}
\begin{proof}
The training theorem bounds $\mathcal J_P(\widehat\theta)$ by either
quantity. Substitute into \Cref{thm:poisson-residual}. In particular, the
squared interior solution risk is bounded by
$C A^{2(1-\theta_E)}\mathcal B_{P,N,h}^{\theta_E}$, not by an expression
with the root-mean-square exponent $\theta_E/2$.
\end{proof}
For residual approximation, the state norm
$\norm{w}_{V_P}:=\norm{w}_{H^1(D)}+\norm{\Delta w}_{L^2(D)}$
controls $\mathcal T_P$; a weak output norm alone does not.

For reconstructed Poisson inputs $(f_m,g_m)$, apply
\eqref{eq:residual-encoding-bounds} in $Z_P$. In
\Cref{thm:poisson-residual}, replace the uniform residual argument by
$\widetilde\varepsilon_{P,\infty}+\eta_{P,m,\infty}$ and the population
argument by $\widetilde{\mathcal J}_P^{1/2}+\eta_{P,m,2}$. The norms defining
$\eta_{P,m,\ell}$ use the same residual space $Z_P$.

\subsection{Numerical results for the Poisson equation}\label{subsec:poisson-numerics}

In this section, we perform numerical experiments to the Poisson equation on the domain \(D=[0,1]^2\) and consider five different observation domains \(D'\).  In all experiments the continuation operator is learned from input-output pairs by two methods, a kernel-based operator-learning method and a DeepONet.

\paragraph{Data.}
The domain \(D=(0,1)^2\) is discretized by the uniform grid of \(65\times65\) nodes.
The functions \(f,h:[0,1]^2\to\R\) are generated using truncated Fourier series,
\[
    f(x,y)=A\sum_{m=1}^{64}\sum_{n=1}^{64}\frac{\xi_{mn}}{(m^2+n^2)^{s/2}}\sin(m\pi x)\sin(n\pi y),
\]
and
\[
    h(x,y)=B\sum_{m=0}^{64}\sum_{n=0}^{64}\frac{\eta_{mn}}{\max\{1,m^2+n^2\}^{s/2}}\cos(m\pi x)\cos(n\pi y),
\]
with independent \(\xi_{mn},\eta_{mn}\sim\mathcal N(0,1)\), \(s=5/2\), \(A=60\), and \(B=1\). The finite Fourier sums have algebraically decaying amplitudes. In the corresponding infinite-series model, the expected squared Fourier--Sobolev norm is finite for \(t<s-1=3/2\). The data are obtained by solving the two-dimensional Poisson equation
The function \(h\) defines the Dirichlet boundary condition
\[
    -\Delta u=f\quad\text{in }D,
    \qquad
    u|_{\partial D}=h
\]
with a non-homogeneous Dirichlet boundary condition given by $h$ using a five-point finite-difference method.
 
The input of the learned operator consists of the grid values of \(f\) and of \(g=u|_{D'}\). We note that the boundary datum \(h\) is \emph{not} part of the input but is part of the unknown that has to be recovered. We generate \(M=5000\) samples \(\{(g_i,f_i),u_i\}_{i=1}^M\), of which \(4000\) are used for training, \(500\) for validation, and \(500\) for testing.

\begin{figure}[!htbp]
\centering
\safeincludegraphics[width=\textwidth]{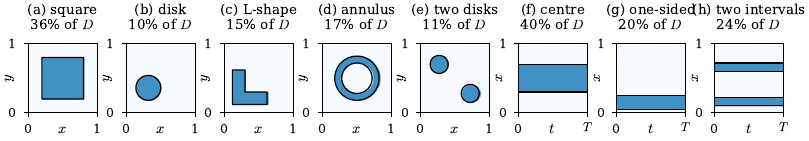}
\caption{Observation subdomains. (a)--(e): subsets \(D'\) of the unit square for the Poisson, Helmholtz, and Stokes problems; (f)--(h): observation cylinders \(D'\times(0,T)\) for the heat and wave equations, with the spatial variable on the vertical axis.}
\label{fig:ucp-domains}
\end{figure}

\paragraph{Observation subdomains.}
\Cref{fig:ucp-domains} shows the all observation sets, including the domains for the time-dependent problems. For the stationary problems we use (a) the centred square \([0.2,0.8]^2\), which covers \(36\%\) of \(D\); (b) the disk of radius \(0.18\) centred at \((0.32,0.36)\), which is far from the upper and right parts of \(\partial D\); (c) an L-shaped, non-convex region; (d) the annulus \(0.22\le|x-(\tfrac12,\tfrac12)|\le0.32\), from which the solution has to be continued into the hole, which is a well-posed Dirichlet problem, and outward, which is not; and (e) two disconnected disks of radius \(0.13\).  For the evolution equations the observation set is \(\DPT=D'\times(0,T)\) with a window \(D'\subset D=(0,1)\): (f) the centred interval \((0.3,0.7)\), (g) the one-sided interval \((0.05,0.25)\), and (h) the disconnected set \((0.10,0.22)\cup(0.60,0.72)\).

\paragraph{Kernel method.}
The input and output functions are represented by their values on the grid. We use Gaussian process regression, i.e.\ we solve
\begin{equation}\label{eq:rkhs}
    \min_{S\in\mathcal H\,:\,S((G,F))=U}\norm{S}_{\mathcal H}^2,
\end{equation}
where \((G,F)\in\R^{m\times(n_1+n_2)}\) is the collection of input data, \(U\in\R^{m\times n_3}\) is the corresponding output data, and \(\mathcal H\) is a suitable reproducing kernel Hilbert space. By the representer theorem, the solution of \eqref{eq:rkhs} has the closed form
\[
    \widetilde S(g,f)
    =
    k((g,f),(G,F))\bigl(k((G,F),(G,F))+s^2I\bigr)^{-1}U,
\]
where a small nugget \(s^2\) has been added for numerical stability. We take the Mat\'ern kernel with smoothness \(\nu=5/2\),
\[
    k(z,z')=\Bigl(1+\sqrt5\,r+\tfrac53r^2\Bigr)e^{-\sqrt5\,r},
    \qquad
    r^2=\sum_{b}\frac{\abs{z_b-z_b'}^2}{n_b\,\sigma_b^2\,\ell_b^2},
\]
where the sum runs over the blocks \(b\in\{g,f\}\) of the input \(z=(g,f)\), \(n_b\) is the number of grid values in the block, and \(\sigma_b\) is its root mean square over the training set. The length scales \(\ell_b\) and the nugget are optimized with ADAM (\(300\) steps with learning rate \(0.1\) for the logarithms of the hyperparameters) on the five-fold cross-validation loss, the mean relative \(\ell^2\) error, which is evaluated on a random subset of \(2000\) training samples. The regression is then fitted on all \(4000\) training samples by a Cholesky factorization. All computations of the kernel method are carried out in double precision.

\paragraph{DeepONet.}
The second method is an unstacked DeepONet \citep{Lu2019LearningNO},
\[
    S_\theta(z)(y)=\sum_{k=1}^{p}b_k^\theta(P_mz)\,\tau_k^\theta(y)+b_0,
    \qquad p=128,
\]
with the same discretized input \(z\). The trunk network \(\tau^\theta:\R^2\to\R^p\) is a fully connected network with three hidden layers of width \(128\), the branch network \(b^\theta:\R^m\to\R^p\) has three hidden layers of width \(256\), and both use the GELU activation; this amounts to about \(2.2\cdot10^5\) parameters. The branch network acts on \(P_mz\), the coefficients of the input in the \(m\) leading principal components of the training inputs, normalized to unit variance. This is a finite-rank input projection in the sense of \Cref{thm:abstract-deeponet}; \(m\) is the number of singular values of the training inputs that exceed \(10^{-3}\) times the largest one. The network is trained with ADAM for \(4000\) epochs with batch size \(128\), a learning rate that decays from \(10^{-3}\) to \(10^{-5}\) along a cosine schedule, and the mean relative \(\ell^2\) error as loss; the parameters with the smallest validation error are retained.

\paragraph{Errors.}
For every test sample we compute the relative \(\ell^2\) error of the prediction over all grid nodes of \(D\) and over the nodes of \(D\setminus D'\). The second number is the actual continuation error, since the solution is given on \(D'\). We report the mean and the standard deviation over the \(500\) test samples. To assess the stability with respect to the data, the models, which are trained on exact data, are in addition evaluated on perturbed observations \(g_\delta=g+\delta\,\mathrm{rms}(g)\,\xi\) with i.i.d.\ standard Gaussian \(\xi\) at the observation nodes and \(\delta=0.01\).

\begin{figure}[p]
\centering

\makebox[\linewidth][c]{%
  \safeincludegraphics[
    width=1.10\linewidth,
    height=0.38\textheight,
    keepaspectratio
  ]{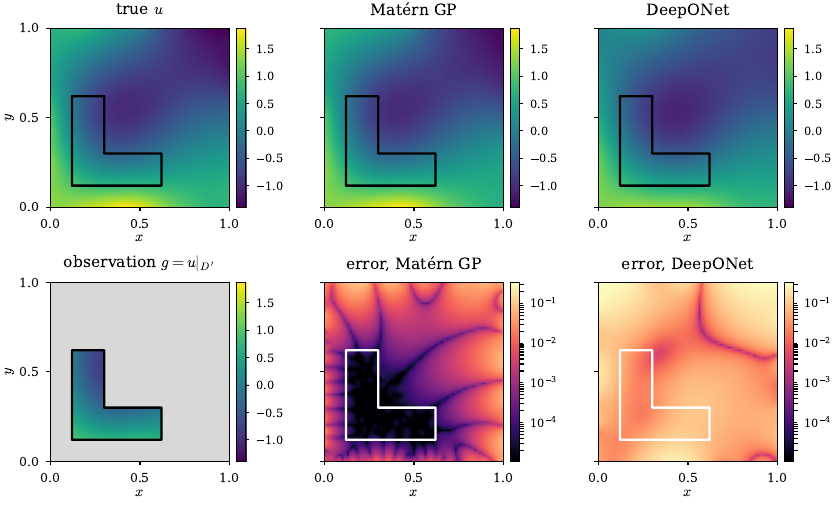}%
}
\caption{Poisson equation with random-field data, L-shaped observation
subdomain (outlined): a test sample with median error. Top row: true
solution and the predictions of the kernel method and of the DeepONet.
Bottom row: the observation \(g=u|_{D'}\), which together with the source
term is the input of both methods, and the pointwise errors relative to
\(\max|u|\) on a common logarithmic scale.}
\label{fig:poisson-example}

\par\smallskip

\makebox[\linewidth][c]{%
  \safeincludegraphics[
    width=1.10\linewidth,
    height=0.35\textheight,
    keepaspectratio
  ]{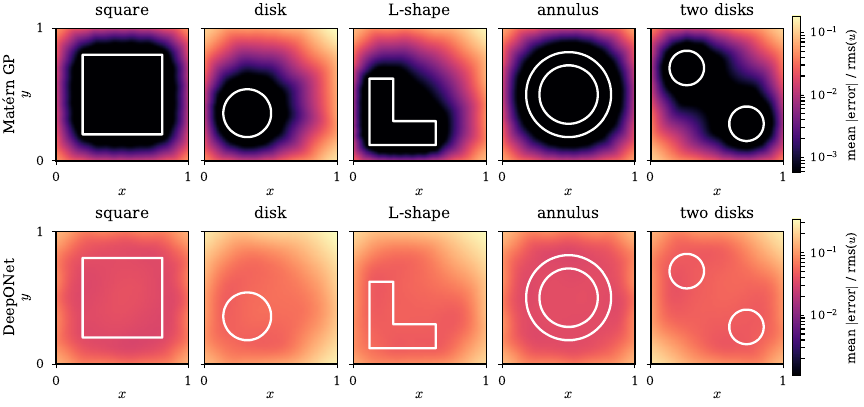}%
}
\caption{Poisson equation with random-field data: absolute error averaged
over the test set, relative to the root mean square of \(u\), for the five
observation subdomains (outlined). Top row: kernel method; bottom row:
DeepONet. Each row has its own logarithmic colour scale.}
\label{fig:poisson-errormaps}

\end{figure}

\paragraph{Results.}
\Cref{tab:poisson-errors} collects the errors for the five subdomains, \Cref{fig:poisson-example} shows a typical test sample for the L-shaped subdomain, and \Cref{fig:poisson-errormaps} shows the spatial distribution of the error averaged over the test set.

\begin{table}[!htbp]
\centering
\footnotesize
\setlength{\tabcolsep}{3.5pt}
\begin{tabular}{l c ccc ccc}
\toprule
 & & \multicolumn{3}{c}{Mat\'ern GP} & \multicolumn{3}{c}{DeepONet}\\
\cmidrule(lr){3-5}\cmidrule(lr){6-8}
$D'$ & $\frac{|D'|}{|D|}$ & $D$ & $D\setminus D'$ & noisy $g$ & $D$ & $D\setminus D'$ & noisy $g$\\
\midrule
(a) square & 0.36 & $1.2\cdot10^{-2}$ & $(1.5\pm0.7)\cdot10^{-2}$ & $5.1\cdot10^{-2}$ & $7.8\cdot10^{-2}$ & $(8.7\pm4.2)\cdot10^{-2}$ & $8.7\cdot10^{-2}$\\
(b) disk & 0.10 & $5.2\cdot10^{-2}$ & $(5.5\pm3.6)\cdot10^{-2}$ & $3.0\cdot10^{-1}$ & $1.8\cdot10^{-1}$ & $(1.8\pm1.0)\cdot10^{-1}$ & $1.8\cdot10^{-1}$\\
(c) L-shape & 0.15 & $4.0\cdot10^{-2}$ & $(4.3\pm2.6)\cdot10^{-2}$ & $1.7\cdot10^{-1}$ & $1.5\cdot10^{-1}$ & $(1.6\pm0.9)\cdot10^{-1}$ & $1.6\cdot10^{-1}$\\
(d) annulus & 0.16 & $1.5\cdot10^{-2}$ & $(1.7\pm0.8)\cdot10^{-2}$ & $7.3\cdot10^{-2}$ & $8.5\cdot10^{-2}$ & $(8.8\pm4.2)\cdot10^{-2}$ & $8.9\cdot10^{-2}$\\
(e) two disks & 0.10 & $2.6\cdot10^{-2}$ & $(2.7\pm1.5)\cdot10^{-2}$ & $1.5\cdot10^{-1}$ & $1.3\cdot10^{-1}$ & $(1.3\pm0.7)\cdot10^{-1}$ & $1.3\cdot10^{-1}$\\
\bottomrule
\end{tabular}
\caption{Relative $\ell^2$ errors of the learned Poisson continuation operator on the 500 test samples: mean error on all of $D$, mean $\pm$ standard deviation on the unobserved part $D\setminus D'$, and mean error on $D\setminus D'$ when the observation $g$ carries $1\%$ Gaussian noise (models trained on exact data). The subdomains are those of \Cref{fig:ucp-domains}.}
\label{tab:poisson-errors}
\end{table}

% \begin{figure}[!htbp]
% \centering
% \safeincludegraphics[width=\textwidth]{Images_rf/poisson_lshape_example.pdf}
% \caption{Poisson equation with random-field data, L-shaped observation subdomain (outlined): a test sample with median error. Top row: true solution and the predictions of the kernel method and of the DeepONet. Bottom row: the observation \(g=u|_{D'}\), which together with the source term is the input of both methods, and the pointwise errors relative to \(\max|u|\) on a common logarithmic scale.}
% \label{fig:poisson-example}
% \end{figure}

% \begin{figure}[!htbp]
% \centering
% \safeincludegraphics[width=5.76in]{Images_rf/poisson_errormaps.pdf}
% \caption{Poisson equation with random-field data: absolute error averaged over the test set, relative to the root mean square of \(u\), for the five observation subdomains (outlined). Top row: kernel method; bottom row: DeepONet. Each row has its own logarithmic colour scale.}
% \label{fig:poisson-errormaps}
% \end{figure}

\begin{figure}[!htbp]
\centering
\safeincludegraphics[width=0.62\textwidth]{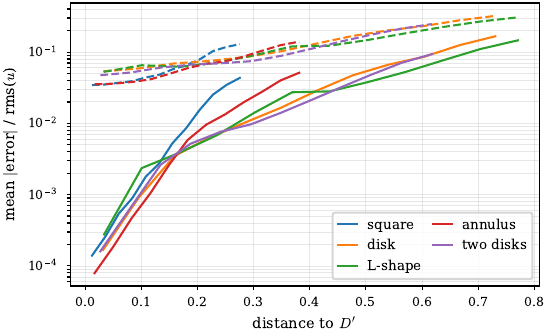}
\caption{Poisson equation with random-field data: error averaged over the test set, relative to the root mean square of \(u\), as a function of the distance to the observation subdomain \(D'\) (solid: kernel method; dashed: DeepONet).}
\label{fig:poisson-error-distance}
\end{figure}

We observe that the error of the kernel method is governed by the geometry in the way predicted by \Cref{thm:poisson-stability}. By construction, it is smallest on and near \(D'\) and grows towards the parts of \(\partial D\) that are far from the observation set (\Cref{fig:poisson-errormaps}, top row). \Cref{fig:poisson-error-distance} makes this quantitative: from the nearest to the most distant tenth of \(D\setminus D'\) the error of the kernel method grows by a factor between \(124\) and \(380\), and the curves for the five subdomains nearly coincide, so that the distance to the observation set determines the local accuracy rather than the shape of \(D'\). This is the propagation of smallness that underlies the H\"older-type interior and logarithmic global estimates. The error of the DeepONet grows only by a factor of \(3\)--\(4\), since its approximation error is already of the order of the continuation error near \(D'\). Furthermore, we note that the noise test displays the conditioning of the continuation problem. With \(1\%\) noise in the observation the error of the kernel method ranges from \(5.1\) for the centred square to \(30\) for the off-centre disk per unit of relative noise and the error of the DeepONet changes by at most \(1\%\) per unit of relative noise, because the noise lies almost entirely in the input directions that the projection \(P_m\) discards. The hyperparameters of the kernel method were optimized on exact data, which yields a nugget of the order \(10^{-8}\); a nugget tuned on noisy validation data would trade accuracy on exact data for stability. These trade-offs are the practical face of the input-compression and stability terms in \Cref{thm:abstract-deeponet}.

% =============================================================================
\section{The heat equation}
\label{sec:heat}

\subsection{The inverse problem for the heat equation}

Let \(D\subset\R^d\) be open, bounded, simply connected, and smooth. Let \(T>0\), \(\DT=D\times(0,T)\), and \(\DPT=D'\times(0,T)\). We consider
\begin{equation}\label{eq:heat}
    \partial_t u-\Delta u=f
    \quad\text{in }\DT,
    \qquad
    u=h
    \quad\text{on }\partial D\times(0,T).
\end{equation}
The observation data are
\begin{equation}\label{eq:heat-data}
    u=g\quad\text{on }\DPT.
\end{equation}
The goal is to recover \(u\) on \(\DT\) from \((f,g,h)\). For nonzero
Dirichlet data we use the sufficient boundary-data space
\[
 B_H:=H^1(0,T;H^{1/2}(\partial D)),\qquad
 X_H:=L^2(\DT)\times L^2(\DPT)\times B_H.
\]

\paragraph{Instantiation of the abstract framework.}
With $\Sigma=\partial D\times(0,T)$,
\begin{equation}\label{eq:heat-abstract-identification}
 \mathscr D_Hu:=(\partial_t-\Delta)u,\qquad
 \mathscr L_Hu:=u|_{\DPT},\qquad
 \mathscr B_H(\operatorname{Tr}u):=u|_{\Sigma},\qquad
 X_{{\rm data},H}=X_H.
\end{equation}
The initial state is not prescribed and is recovered through continuation;
the Dirichlet datum $h$ is prescribed and is therefore a component of the
input. The compatible domain $\mathcal D(S_H)$ is denoted by $\HH$ below, and
the continuation operator $S_H=\SH$ returns the full-time state on $\DT$.
For a fixed $0<\overline T<T$, reconstruction error is measured in the
positive-time norm $Y_H$ defined below. The combined forward-data operator is
\begin{equation}\label{eq:heat-forward-data-operator}
 \mathcal T_Hu=((\partial_t-\Delta)u,u|_{\DPT},u|_{\Sigma}).
\end{equation}
whenever the indicated residuals and trace are defined.

\subsection{Heat continuation stability}

For the full-time state we use
\[
 \mathcal V_H:=H^1(0,T;H^{-1}(D))\cap L^2(0,T;H^1(D)).
\]
For each fixed $0<\overline T<T$, set
\begin{equation}\label{eq:heat-target-space}
 Y_H:=C([\overline T,T];L^2(D))\cap
      L^2(\overline T,T;H^1(D)),
\end{equation}
with the sum of the two displayed norms. For a full-time state $w$ on $\DT$,
$\norm{w}_{Y_H}$ denotes the norm of its restriction to
$D\times[\overline T,T]$. A fixed bounded spatial trace
right-inverse gives a lifting
$z_h\in H^1(0,T;H^1(D))$ for $h\in B_H$. The homogeneous-boundary space is
$\mathcal V_{H,0}:=H^1(0,T;H^{-1}(D))\cap L^2(0,T;H_0^1(D))$.

\begin{theorem}[Heat continuation stability]\label{thm:heat-stability}
Let $u\in\mathcal V_H$ solve \eqref{eq:heat}, with $f\in L^2(\DT)$ and
boundary value $h\in B_H$, so that $u-z_h\in\mathcal V_{H,0}$.
For every $0<\overline T<T$, there is $C=C(D,D',T,\overline T)>0$ such that
\begin{equation}\label{eq:heat-stability}
\begin{aligned}
 &\norm{u}_{C([\overline T,T];L^2(D))}
       +\norm{u}_{L^2(\overline T,T;H^1(D))}\\
 &\qquad\leq C\left(\norm{u}_{L^2(\DPT)}
                    +\norm{f}_{L^2(\DT)}+\norm{h}_{B_H}\right).
\end{aligned}
\end{equation}
\end{theorem}
The proof is given in \Cref{app:stability-proofs}.

By linearity, applying \Cref{thm:heat-stability} to the difference of two
compatible solutions gives the abstract continuity estimate
\begin{equation}\label{eq:heat-abstract-continuity}
 \norm{\SH v_1-\SH v_2}_{Y_H}
 \leq C_{\overline T}\norm{v_1-v_2}_{X_H},
\end{equation}
for fixed $\overline T>0$. Hence the abstract modulus is Lipschitz,
$\omega_H(t)=C_{\overline T}t$, and no elliptic-style a priori bound is
required.

\begin{remark}[On the time interval in \eqref{eq:heat-stability}]\label[remark]{rem:heat-interval}
The estimate controls the solution away from the initial time. A boundary
term measured only in $L^2(\partial D\times(0,T))$ does not control the stated
$L^2(\overline T,T;H^1(D))$ output: time-independent, normalized harmonic
functions as in \Cref{prop:poisson-instability} have vanishing observations
and $L^2$ boundary values, but nonvanishing $H^1$ output. The stronger
lifting norm above repairs this issue. For $h=0$ the boundary term vanishes,
as in the numerical experiments below.
\end{remark}

\begin{remark}
The standard energy-space embeddings also control suitable mixed norms
$L^q(\overline T,T;L^p(D))$ on the same positive-time interval. Any use of
stronger regularity or another time interval requires its corresponding
parabolic estimate.
\end{remark}

\subsection{Heat graph space and continuity}

\begin{definition}[Heat compatible data space]
Fix $0<\overline T<T$ and use the target space $Y_H$ from
\eqref{eq:heat-target-space}. Define the compatible domain $\mathcal D(S_H)=\HH$ as the set of triples
\[
 v=(f,g,h)\in X_H
\]
for which there exists a unique full-time solution $\SH v\in\mathcal V_H$
satisfying \eqref{eq:heat} and \eqref{eq:heat-data}, with
$\SH v-z_h\in\mathcal V_{H,0}$. Equip $\HH$ with
\[
 \norm{v}_{\HH}^2:=\norm{f}_{L^2(\DT)}^2+
\norm{g}_{L^2(\DPT)}^2
                  +\norm{h}_{B_H}^2+\norm{\SH v}_{\mathcal V_H}^2,
\]
where $\mathcal V_H$ carries its Hilbert intersection norm.
\end{definition}

\begin{theorem}[Heat graph-norm boundedness]\label{thm:heat-graph}
The space $(\HH,\norm{\cdot}_{\HH})$ is a Hilbert space, and the full-state
map $\SH:\HH\to\mathcal V_H$ is bounded and linear. It is also Lipschitz in
the inherited $X_H$ norm when measured in the positive-time norm $Y_H$.
\end{theorem}
The proof is given in \Cref{app:stability-proofs}.

For compact $K\subset\HH$, apply \Cref{thm:abstract-deeponet}
with $X=\HH$, $Y=Y_H$, and $S=\SH$.
The modulus is $\omega_S(t)=\norm{S}_{\mathcal L(X,Y)}t$. The
finite-coordinate, output, branch, and trunk approximations give
uniform convergence when the corresponding errors tend to zero.

\subsection{Residual-based heat operator error}

For a full-time prediction, \Cref{lem:residual-operator-conversion}
gives a Lipschitz bound in the positive-time norm $Y_H$ using
$L^2$ PDE and observation residuals and the $B_H$ boundary discrepancy. See \Cref{subsec:heat-residual-operator} for the residual loss and bounds.

\subsection{Numerical experiments for the heat equation}\label{subsec:heat-numerics}

We use the same operator-learning strategy as in the Poisson case. The solution is predicted on the space-time cylinder \(\DT=(0,1)\times(0,T)\) with \(T=0.1\). To generate the data for the numerical experiments represented below, the equation is discretized by second-order finite differences in space with 65 nodes and by the Crank--Nicolson scheme with time step \(T/1024\), and homogeneous Dirichlet boundary conditions are imposed. The source term is a Gaussian random field in space-time,
\[
 \begin{aligned}
 f(x,t)=A\sum_{m=1}^{64}\sin(m\pi x)\Biggl(
     &\sum_{n=0}^{64}\frac{\xi_{mn}\cos(n\pi t/T)}{\max\{1,m^2+n^2\}^{s/2}}\\
     &+\sum_{n=1}^{64}\frac{\xi'_{mn}\sin(n\pi t/T)}{(m^2+n^2)^{s/2}}\Biggr),
 \end{aligned}
\]
with \(\xi_{mn},\xi'_{mn}\sim\mathcal N(0,1)\), \(s=5/2\), and \(A=150\). The initial state is the random field
\[
    u(x,0)=C\sum_{m=1}^{64}\frac{\zeta_m}{m^{s}}\sin(m\pi x),\qquad \zeta_m\sim\mathcal N(0,1),\quad C=3.
\]
For the corresponding infinite-series model, the expected squared Fourier--Sobolev norm of the initial state is finite for \(t<s-\tfrac12=2\). The learned operator maps the grid values of \(f\) and of the observation \(g=u|_{\DPT}\) to \(u\) on \(\DT\). Again, the initial state is \emph{not} part of the input but the unknown of the continuation problem. The observation windows are the sets (f)--(h) of \Cref{fig:ucp-domains}.

\paragraph{Results.}
\Cref{tab:heat-errors} reports the errors, \Cref{fig:heat-example} shows a test sample for the window that consists of two intervals, and \Cref{fig:heat-errormaps} shows the distribution of the error in space-time.

\begin{table}[!htbp]
\centering
\footnotesize
\setlength{\tabcolsep}{3.5pt}
\begin{tabular}{l c ccc ccc}
\toprule
 & & \multicolumn{3}{c}{Mat\'ern GP} & \multicolumn{3}{c}{DeepONet}\\
\cmidrule(lr){3-5}\cmidrule(lr){6-8}
$D_T'$ & $\frac{|D_T'|}{|D_T|}$ & $D_T$ & $D_T\setminus D_T'$ & noisy $g$ & $D_T$ & $D_T\setminus D_T'$ & noisy $g$\\
\midrule
(f) $(0.3,0.7)$ & 0.38 & $9.9\cdot10^{-4}$ & $(1.6\pm1.1)\cdot10^{-3}$ & $1.1\cdot10^{-2}$ & $4.9\cdot10^{-2}$ & $(5.4\pm4.2)\cdot10^{-2}$ & $5.4\cdot10^{-2}$\\
(g) $(0.05,0.25)$ & 0.20 & $3.3\cdot10^{-3}$ & $(3.5\pm3.3)\cdot10^{-3}$ & $1.5\cdot10^{-2}$ & $5.5\cdot10^{-2}$ & $(5.4\pm5.5)\cdot10^{-2}$ & $5.4\cdot10^{-2}$\\
(h) two intervals & 0.25 & $7.5\cdot10^{-4}$ & $(8.7\pm6.5)\cdot10^{-4}$ & $6.6\cdot10^{-3}$ & $5.0\cdot10^{-2}$ & $(5.0\pm4.9)\cdot10^{-2}$ & $5.0\cdot10^{-2}$\\
\bottomrule
\end{tabular}
\caption{Relative $\ell^2$ errors of the learned continuation operator for the heat equation on 500 test samples: mean error on all of $D_T$, mean $\pm$ standard deviation on the unobserved part $D_T\setminus D_T'$, and mean error on $D_T\setminus D_T'$ when the observation $g$ carries $1\%$ Gaussian noise (models trained on exact data). The subdomains are depicted in \Cref{fig:ucp-domains}.}
\label{tab:heat-errors}
\end{table}

% \begin{figure}[!htbp]
% \centering
% \safeincludegraphics[width=\textwidth]{Images_rf/heat_two_example.pdf}
% \caption{Heat equation with random-field data, observation on \((0.10,0.22)\cup(0.60,0.72)\) for all times (between the horizontal lines): a test sample with median error. Top row: true solution and the predictions of the kernel method and of the DeepONet. Bottom row: the observation \(g=u|_{D'}\), which together with the source term is the input of both methods, and the pointwise errors relative to \(\max|u|\) on a common logarithmic scale.}
% \label{fig:heat-example}
% \end{figure}

% \begin{figure}[!htbp]
% \centering
% \safeincludegraphics[width=5.86in]{Images_rf/heat_errormaps.pdf}
% \caption{Heat equation with random-field data: absolute error averaged over the test set, relative to the root mean square of \(u\), for the three observation windows (between the horizontal lines). Top row: kernel method; bottom row: DeepONet. Each row has its own logarithmic colour scale.}
% \label{fig:heat-errormaps}
% \end{figure}

\newsavebox{\heatstack}
\newlength{\heatfigurewidth}

\begin{figure}[p]
\centering
\setlength{\abovecaptionskip}{5pt}
\setlength{\belowcaptionskip}{0pt}

% Measure the two graphics at the target width.
\sbox{\heatstack}{%
  \vbox{%
    \offinterlineskip
    \hbox{\safeincludegraphics[width=1.10\linewidth]{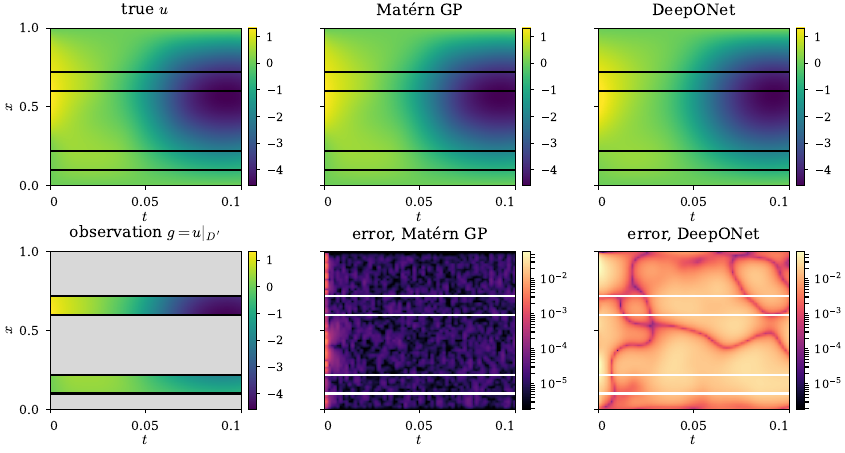}}%
    \hbox{\safeincludegraphics[width=1.10\linewidth]{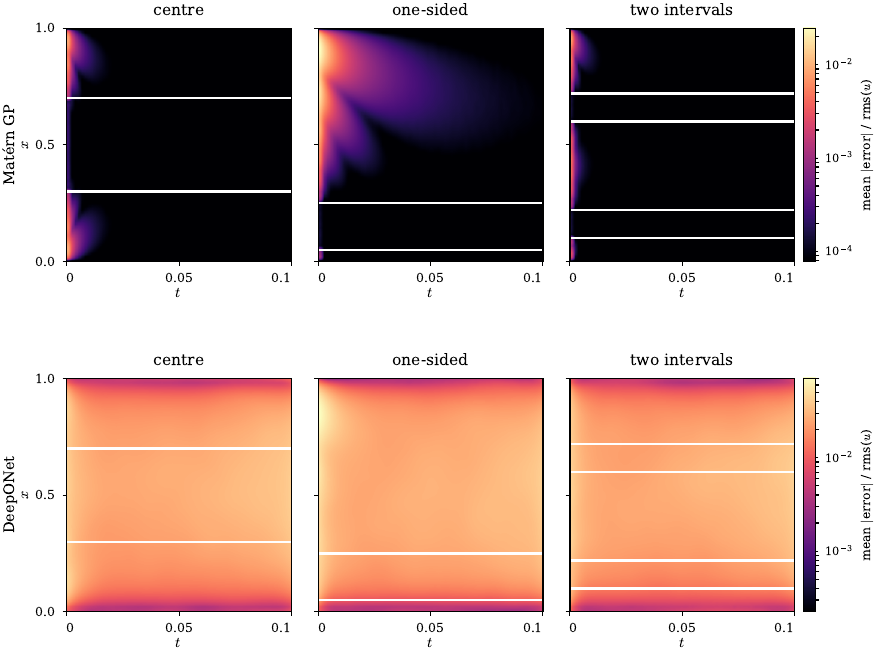}}%
  }%
}

\setlength{\heatfigurewidth}{\wd\heatstack}
\ifdim\dimexpr\ht\heatstack+\dp\heatstack\relax>0.73\textheight
  \settowidth{\heatfigurewidth}{%
    \resizebox*{!}{0.73\textheight}{\usebox{\heatstack}}%
  }%
\fi

\makebox[\linewidth][c]{%
  \safeincludegraphics[width=\heatfigurewidth]{Images_rf/heat_two_example.pdf}%
}
\caption{Heat equation with random-field data, observation on
\((0.10,0.22)\cup(0.60,0.72)\) for all times (between the horizontal
lines): a test sample with median error. Top row: true solution and the
predictions of the kernel method and of the DeepONet. Bottom row: the
observation \(g=u|_{D'}\), which together with the source term is the
input of both methods, and the pointwise errors relative to \(\max|u|\)
on a common logarithmic scale.}
\label{fig:heat-example}

\par\medskip

\makebox[\linewidth][c]{%
  \safeincludegraphics[width=\heatfigurewidth]{Images_rf/heat_errormaps.pdf}%
}
\caption{Heat equation with random-field data: absolute error averaged
over the test set, relative to the root mean square of \(u\), for the
three observation windows (between the horizontal lines). Top row:
kernel method; bottom row: DeepONet. Each row has its own logarithmic
colour scale.}
\label{fig:heat-errormaps}

\end{figure}

Both methods recover the solution on the whole space-time cylinder from observations in a window that covers between \(20\%\) and \(40\%\) of \(D\), without knowledge of the initial state. On \(\DT\setminus\DPT\) the mean relative error of the kernel method lies between \(8.7\cdot10^{-4}\) and \(3.5\cdot10^{-3}\) and that of the DeepONet between \(5.0\cdot10^{-2}\) and \(5.4\cdot10^{-2}\). Due to the regularizing effect of the heat equation, it is the easiest of the five problems for the kernel method: the solution at positive times is smooth, and its values in the window determine it well away from the initial time. The error of the kernel method is concentrated at the initial time outside the observation window (\Cref{fig:heat-errormaps}, top row): its average over the first tenth of the time interval is \(28\) to \(51\) times larger than over the second half. This is the numerical counterpart of \Cref{rem:heat-interval}: the stability estimate \eqref{eq:heat-stability} controls the solution only away from the initial time, since the recovery of the initial state is a backward heat problem. The error of the DeepONet is nearly uniform in space-time (ratio \(1.2\)--\(1.4\)). The error per unit of relative observation noise ranges from \(0.66\) for the two-interval window to \(1.5\) for the one-sided window for the kernel method.

% =============================================================================
\section{The wave equation}
\label{sec:wave}

\subsection{The inverse problem for the wave equation}

Let \(D\subset\R^d\) be open, bounded, simply connected, and smooth, and let \(T>0\). We consider
\begin{equation}\label{eq:wave}
    \partial_{tt}u-\Delta u=f
    \quad\text{in }\DT,
    \qquad
    u=h
    \quad\text{on }\partial D\times(0,T).
\end{equation}
The observation is
\begin{equation}\label{eq:wave-data}
    u=g\quad\text{on }\DPT.
\end{equation}
The data assimilation problem consists of recovering \(u\) on \(\DT\), and implicitly its initial data, from \((f,g,h)\). We assume throughout that the observation region satisfies the time-dependent geometric control condition:

\begin{definition}[Time-dependent Geometric Control Condition
{\citep{LeRousseau2017}}]
Let $\omega(t)\subset D$ be a time-dependent observation
domain and let $T>0$. We say that $\omega(t)$ satisfies the
time-dependent Geometric Control Condition (GCC) in time $T$
if every generalized geodesic $\gamma$ propagating at unit
speed in $\overline{D}$ satisfies
\[
\exists\, t\in(0,T)
\quad\text{such that}\quad
\gamma(t)\in\omega(t).
\]
\end{definition}

In other words, every generalized geometric optic ray must intersect the moving observation region at some time strictly between \(0\) and \(T\).

\paragraph{Instantiation of the abstract framework.}
With $\Sigma=\partial D\times(0,T)$, set
\begin{equation}\label{eq:wave-abstract-identification}
 \mathscr D_Wu:=(\partial_{tt}-\Delta)u,\qquad
 \mathscr L_Wu:=u|_{\DPT},\qquad
 \mathscr B_W(\operatorname{Tr}u):=u|_{\Sigma},
\end{equation}
and
\begin{equation}\label{eq:wave-natural-data-space}
 X_{{\rm data},W}=:X_W
 :=L^2(\DT)\times L^2(\DPT)\times L^2(\Sigma).
\end{equation}
The initial data are not prescribed; the boundary datum $h$ is prescribed.
The compatible domain $\mathcal D(S_W)$ is denoted by $\HW$ below, and the
continuation operator is $S_W=\SW$. On the residual-admissible transposition
class the unified forward-data map is
\begin{equation}\label{eq:wave-forward-data-operator}
 \mathcal T_Wu=((\partial_{tt}-\Delta)u,u|_{\DPT},u|_{\Sigma}).
\end{equation}

\subsection{Wave observability and continuation}

The following observability estimate is given in \citet[Theorem 2.2]{BO3}. It rests on the propagation-of-singularities results of \citet{BLR} (see \citet{TRE} for the time-dependent case) and is stated in \citet[Theorem 5.2]{Mishra1}.
\begin{theorem}[Wave continuation stability]\label{thm:wave-stability}
Assume the geometric control condition holds. Let $u\in Y_W=C([0,T];L^2(D))\cap C^1([0,T];H^{-1}(D))$ be a transposition solution with bulk residual in $L^2(\DT)$ and Dirichlet data in $L^2(\partial D\times(0,T))$. Then there is a constant \(\kappa>0\) such that
\[
\begin{aligned}
 &\sup_{t\in[0,T]}
  \left(\norm{u(t)}_{L^2(D)}+\norm{\partial_t u(t)}_{H^{-1}(D)}\right)\\
 &\qquad\leq\kappa\left(\norm{u}_{L^2(\DPT)}+
  \norm{\partial_{tt}u-\Delta u}_{L^2(\DT)}+
  \norm{u}_{L^2(\partial D\times(0,T))}\right).
\end{aligned}
\]
\end{theorem}

By linearity, \Cref{thm:wave-stability} applied to differences yields
\begin{equation}\label{eq:wave-abstract-continuity}
 \norm{\SW v_1-\SW v_2}_{Y_W}\leq C_W\norm{v_1-v_2}_{X_W},
\end{equation}
for compatible data under the fixed geometric control condition. Thus this
example realizes \eqref{eq:abstract-S-continuity} with the Lipschitz modulus
$\omega_W(t)=C_Wt$.

\subsection{Wave graph space and approximation}

\begin{definition}[Wave compatible data space]
Let
\[
    Y_W:=C([0,T];L^2(D))\cap C^1([0,T];H^{-1}(D)).
\]
Define the compatible domain $\mathcal D(S_W)=\HW$ as the set of triples
\[
    (f,g,h)\in X_W
\]
for which there is a unique $u\in Y_W$ satisfying \eqref{eq:wave} in the transposition sense and \eqref{eq:wave-data} in $L^2(\DPT)$. Boundary values are specified in that formulation; no ordinary trace map on arbitrary $Y_W$ functions is asserted. Let \(\SW(f,g,h)=u\), and equip \(\HW\) with the graph norm
\[
\begin{aligned}
\norm{(f,g,h)}_{\HW}^2
&:=
\norm{f}_{L^2(\DT)}^2+
\norm{g}_{L^2(\DPT)}^2+
\norm{h}_{L^2(\partial D\times(0,T))}^2
\\
&\quad+
\sup_{t\in[0,T]}
\left(\norm{\SW(f,g,h)(t)}_{L^2(D)}^2+
\norm{\partial_t\SW(f,g,h)(t)}_{H^{-1}(D)}^2\right).
\end{aligned}
\]
\end{definition}

%% [verification fix 2026-09-03] ``Hilbert'' replaced by ``Banach'' (sup-in-time norm).
\begin{theorem}[Wave graph-norm boundedness]\label{thm:wave-graph}
The space \((\HW,\norm{\cdot}_{\HW})\) is a Banach space and \(\SW:\HW\to Y_W\) is bounded and linear.
\end{theorem}

\begin{proof}
Use the Banach-space version of the closed-graph argument: under convergence of the data and outputs, the transposition identity and interior observations pass to the limit, and uniqueness identifies the limiting solution. Linearity is immediate. The observability estimate also yields Lipschitz continuity in the inherited data norm, so the graph norm and data norm are equivalent on this compatible class.
\end{proof}

For compact $K\subset\HW$, apply \Cref{thm:abstract-deeponet}
with $X=\HW$, $Y=Y_W$, and $S=\SW$.
The modulus is $\omega_S(t)=\norm{S}_{\mathcal L(X,Y)}t$. The
finite-coordinate, output, branch, and trunk approximations give
uniform convergence when the corresponding errors tend to zero.

\subsection{Residual-based wave operator error}

Under geometric control, \Cref{lem:residual-operator-conversion}
gives a Lipschitz bound in $Y_W$ from the product residual in $X_W$.
The lateral Dirichlet residual is interpreted in the transposition formulation. See \Cref{subsec:wave-residual-operator} for the residual loss and bounds.

\subsection{Numerical experiments for the wave equation}\label{subsec:wave-numerics}

We use the same setup as for the heat equation, i.e., the spatio-temporal domain is \(\DT=(0,1)\times(0,T)\) and discretized by \(65\times65\) space-time nodes, we impose homogeneous Dirichlet boundary conditions, and use the same random-field source term with \(A=40\) and unknown random initial data
\[
    u(x,0)=\frac{5}{2}\sum_{m=1}^{64}\frac{\zeta_m}{m^{s}}\sin(m\pi x),\qquad
    \partial_tu(x,0)=\frac{5}{2}\sum_{m=1}^{64}\frac{\zeta'_m}{m^{s-1}}\sin(m\pi x),
\]
where \(\zeta_m,\zeta'_m\sim\mathcal N(0,1)\).
For the corresponding infinite series the expected squared norms are finite in \(H^t\) for the displacement and \(H^{t-1}\) for the velocity when \(t<2\). The data for the numerical experiments are generated by discretizing the equation with a second-order finite differences method in space and integrated with the Newmark average-acceleration scheme, which is unconditionally stable and conserves the discrete energy, with time step \(T/1024\). The learned continuation operator maps \((f,u|_{\DPT})\) to \(u\) on \(\DT\).

For a window \(D'=(a,b)\subset(0,1)\) and unit wave speed, every ray of geometric optics, reflected at \(x=0\) and \(x=1\), meets \(D'\times(0,T)\) if and only if \(T>T_{\rm GCC}:=2\max\{a,1-b\}\). This gives \(T_{\rm GCC}=0.6\), \(1.5\), and \(0.56\) for the windows (f), (g), and (h) of \Cref{fig:ucp-domains}, respectively. We take \(T=2\), for which the geometric control condition of \Cref{thm:wave-stability} holds for all three windows, and add the one-sided window (g) with \(T=1<T_{\rm GCC}\) which violates GCC.

\paragraph{Results.}
\Cref{tab:wave-errors} reports the errors, \Cref{fig:wave-example} shows a test sample for the one-sided window, and \Cref{fig:wave-errormaps} shows the distribution of the error in space-time.

\begin{table}[!htbp]
\centering
\footnotesize
\setlength{\tabcolsep}{2.5pt}
\begin{tabular}{@{}l c ccc ccc@{}}
\toprule
 & & \multicolumn{3}{c}{Mat\'ern GP} & \multicolumn{3}{c}{DeepONet}\\
\cmidrule(lr){3-5}\cmidrule(lr){6-8}
$D_T'$ & $\frac{|D_T'|}{|D_T|}$ & $D_T$ & $D_T\setminus D_T'$ & noisy $g$ & $D_T$ & $D_T\setminus D_T'$ & noisy $g$\\
\midrule
(f) $(0.3,0.7)$, $T=2$ & 0.38 & $1.7\cdot10^{-4}$ & $(2.6\pm1.3)\cdot10^{-4}$ & $4.3\cdot10^{-3}$ & $4.8\cdot10^{-2}$ & $(5.5\pm3.4)\cdot10^{-2}$ & $5.5\cdot10^{-2}$\\
(g) $(0.05,0.25)$, $T=2$ & 0.20 & $2.7\cdot10^{-4}$ & $(2.8\pm1.6)\cdot10^{-4}$ & $2.3\cdot10^{-3}$ & $5.1\cdot10^{-2}$ & $(4.9\pm3.5)\cdot10^{-2}$ & $4.9\cdot10^{-2}$\\
(g) $(0.05,0.25)$, $T=1$$^{\ast}$ & 0.20 & $1.9\cdot10^{-2}$ & $(2.0\pm2.0)\cdot10^{-2}$ & $2.8\cdot10^{-2}$ & $7.4\cdot10^{-2}$ & $(7.4\pm5.4)\cdot10^{-2}$ & $7.4\cdot10^{-2}$\\
(h) two intervals, $T=2$ & 0.25 & $1.5\cdot10^{-4}$ & $(1.6\pm0.9)\cdot10^{-4}$ & $3.1\cdot10^{-3}$ & $5.2\cdot10^{-2}$ & $(5.1\pm3.6)\cdot10^{-2}$ & $5.1\cdot10^{-2}$\\
\bottomrule
\end{tabular}
\caption{Relative $\ell^2$ errors of the learned wave continuation operator on the 500 test samples: mean error on all of $D_T$, mean $\pm$ standard deviation on the unobserved part $D_T\setminus D_T'$, and mean error on $D_T\setminus D_T'$ when the observation $g$ carries $1\%$ Gaussian noise. The subdomains are those of \Cref{fig:ucp-domains}. The asterisk indicates an observation time below the geometric control time.}
\label{tab:wave-errors}
\end{table}

% \begin{figure}[!htbp]
% \centering
% \safeincludegraphics[width=\textwidth]{Images_rf/wave_left_example.pdf}
% \caption{Wave equation with random-field data, \(T=2\), observation on \((0.05,0.25)\) (between the horizontal lines): a test sample with median error. Top row: true solution and the predictions of the kernel method and of the DeepONet. Bottom row: the observation \(g=u|_{D'}\), which together with the source term is the input of both methods, and the pointwise errors relative to \(\max|u|\) on a common logarithmic scale.}
% \label{fig:wave-example}
% \end{figure}

% \begin{figure}[!htbp]
% \centering
% \safeincludegraphics[width=5.84in]{Images_rf/wave_errormaps.pdf}
% \caption{Wave equation with random-field data: absolute error averaged over the test set, relative to the root mean square of \(u\) (observation windows between the horizontal lines). Top row: kernel method; bottom row: DeepONet. Each row has its own logarithmic colour scale.}
% \label{fig:wave-errormaps}
% \end{figure}

\newsavebox{\wavestack}
\newlength{\wavefigurewidth}

\begin{figure}[p]
\centering
\setlength{\abovecaptionskip}{5pt}
\setlength{\belowcaptionskip}{0pt}

% Measure both graphics at the target width.
\sbox{\wavestack}{%
  \vbox{%
    \offinterlineskip
    \hbox{\safeincludegraphics[width=1.10\linewidth]{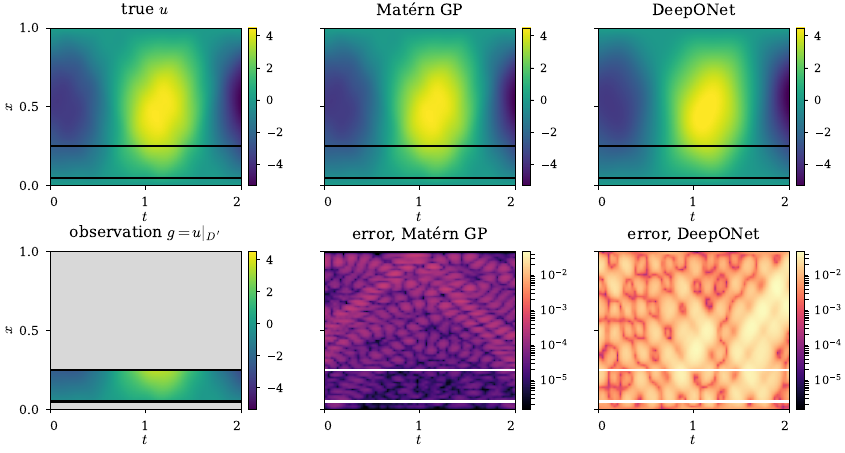}}%
    \hbox{\safeincludegraphics[width=1.10\linewidth]{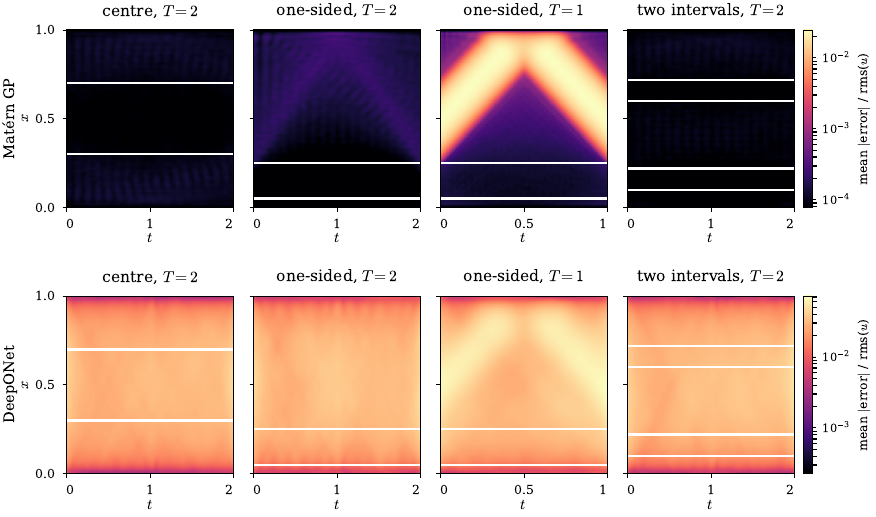}}%
  }%
}

\setlength{\wavefigurewidth}{\wd\wavestack}
\ifdim\dimexpr\ht\wavestack+\dp\wavestack\relax>0.73\textheight
  \settowidth{\wavefigurewidth}{%
    \resizebox*{!}{0.73\textheight}{\usebox{\wavestack}}%
  }%
\fi

\makebox[\linewidth][c]{%
  \safeincludegraphics[width=\wavefigurewidth]{Images_rf/wave_left_example.pdf}%
}
\caption{Wave equation with random-field data, \(T=2\), observation on
\((0.05,0.25)\) (between the horizontal lines): a test sample with median error.
Top row: true solution and the predictions of the kernel method and of the
DeepONet. Bottom row: the observation \(g=u|_{D'}\), which together with the
source term is the input of both methods, and the pointwise errors relative
to \(\max|u|\) on a common logarithmic scale.}
\label{fig:wave-example}

\par\medskip

\makebox[\linewidth][c]{%
  \safeincludegraphics[width=\wavefigurewidth]{Images_rf/wave_errormaps.pdf}%
}
\caption{Wave equation with random-field data: absolute error averaged over
the test set, relative to the root mean square of \(u\) (observation windows
between the horizontal lines). Top row: kernel method; bottom row: DeepONet.
Each row has its own logarithmic colour scale.}
\label{fig:wave-errormaps}

\end{figure}

Under the geometric control condition (\(T=2\)) the mean relative error of the kernel method on \(\DT\setminus\DPT\) lies between \(1.6\cdot10^{-4}\) and \(2.8\cdot10^{-4}\) and that of the DeepONet between \(4.9\cdot10^{-2}\) and \(5.5\cdot10^{-2}\). The error of relative observation noise per unit is between \(0.23\) and \(0.43\) for the kernel method. Compared to the elliptic and parabolic problems, the error of the kernel method is nearly uniform in space-time (\Cref{fig:wave-errormaps}); it neither grows with the distance to the observation set nor concentrates at the initial time, because every mode of the initial data, however high, passes through the window undamped, and the information is transported along the rays without loss, in accordance with the Lipschitz stability of \Cref{thm:wave-stability}. For the one-sided window and \(T=1<T_{\rm GCC}\) the error of the kernel method increases from \(2.8\cdot10^{-4}\) to \(2.0\cdot10^{-2}\) and the noise amplification from \(0.23\) to \(2.81\), and the error is concentrated in the part of space-time that is swept by the rays which do not meet \(\DPT\) (\Cref{fig:wave-errormaps}, third column). The obstruction is sharpest for data that are localized along rays, which we consider next.

\paragraph{Travelling pulses.}
To make the role of the geometric control condition visible, we replace the random initial data by two compactly supported pulses,
\[
    u(x,0)=\sum_{j=1}^{2}a_j\,\varphi\Bigl(\frac{x-c_j}{w_j}\Bigr),\quad
    \partial_tu(x,0)=-\sum_{j=1}^{2}d_j\,a_j\,\partial_x\varphi\Bigl(\frac{x-c_j}{w_j}\Bigr),
\]
where \(\varphi(z)=e^{1-1/(1-z^2)}\) for \(|z|<1\) and \(\varphi(z)=0\) otherwise, with \(|a_j|\sim\mathcal U(0.5,1)\) and random sign, centres \(c_j\sim\mathcal U(0.2,0.8)\), half-widths \(w_j\sim\mathcal U(0.10,0.15)\), and directions \(d_j=\pm1\) with equal probability. Each pulse travels along a single ray with unit speed and is reflected at the boundary, and since the pulses vanish identically near \(\partial D\), a pulse that does not enter the observation window leaves no trace in the data. The source term is the random field of the previous paragraph with \(A=1.5\). By linearity the solution is the sum of the response to the source, which is computed with the scheme above, and of the travelling pulses, which are evaluated exactly by d'Alembert's formula with reflections at \(x=0\) and \(x=1\); in this way the finite speed of propagation holds exactly in the data. The observation window is the one-sided interval \((0.05,0.25)\), for which \(T_{\rm GCC}=1.5\). For \(T=1\) a pulse that travels to the right and whose support lies in \((0.25,0.75)\) does not reach the window before the final time.

\begin{table}[!htbp]
\centering
\footnotesize
\setlength{\tabcolsep}{2.5pt}
\begin{tabular}{@{}l c ccc ccc@{}}
\toprule
 & & \multicolumn{3}{c}{Mat\'ern GP} & \multicolumn{3}{c}{DeepONet}\\
\cmidrule(lr){3-5}\cmidrule(lr){6-8}
$D'$ & $\frac{|D'|}{|D|}$ & $D$ & $D\setminus D'$ & noisy $g$ & $D$ & $D\setminus D'$ & noisy $g$\\
\midrule
(g) $(0.05,0.25)$, $T=2$ & 0.20 & $5.6\cdot10^{-5}$ & $(5.7\pm4.7)\cdot10^{-5}$ & $3.7\cdot10^{-3}$ & $1.2\cdot10^{-1}$ & $(1.2\pm0.6)\cdot10^{-1}$ & $1.2\cdot10^{-1}$\\
(g) $(0.05,0.25)$, $T=1$$^{\ast}$ & 0.20 & $3.8\cdot10^{-1}$ & $(4.1\pm3.4)\cdot10^{-1}$ & $4.1\cdot10^{-1}$ & $5.4\cdot10^{-1}$ & $(5.8\pm3.8)\cdot10^{-1}$ & $5.8\cdot10^{-1}$\\
\bottomrule
\end{tabular}
\caption{Relative $\ell^2$ errors of the learned wave (unknown initial data: travelling pulses) continuation operator on the 500 test samples: mean error on all of $D$, mean $\pm$ standard deviation on the unobserved part $D\setminus D'$, and mean error on $D\setminus D'$ when the observation $g$ carries $1\%$ Gaussian noise. The models were trained on exact data. The subdomains are those of \Cref{fig:ucp-domains}. The asterisk marks an observation time below the geometric control time.}
\label{tab:wave-pulses-errors}
\end{table}

% \begin{figure}[!htbp]
% \centering
% \safeincludegraphics[width=\textwidth]{Images_rf/wave_left_pulses_example.pdf}
% \caption{Wave equation with travelling pulses, \(T=2>T_{\rm GCC}\), observation on \((0.05,0.25)\) (between the horizontal lines): a test sample with two pulses, both of which pass through the observation window. Top row: true solution and the predictions of the kernel method and of the DeepONet. Bottom row: the observation \(g=u|_{D'}\), which together with the source term is the input of both methods, and the pointwise errors relative to \(\max|u|\) on a common logarithmic scale.}
% \label{fig:wave-pulses-example}
% \end{figure}

% \begin{figure}[!htbp]
% \centering
% \safeincludegraphics[width=\textwidth]{Images_rf/wave_left_pulsesT1_example.pdf}
% \caption{Wave equation with travelling pulses, \(T=1<T_{\rm GCC}\): the same initial data and source as in \Cref{fig:wave-pulses-example}, observed only up to \(T=1\). The pulse that starts at \(x\approx0.52\) and travels to the right does not reach the observation window before the final time; its values in \(\DPT\) are exactly zero, and it is absent from both predictions, whereas the pulse that passes through the window is reconstructed.}
% \label{fig:wave-pulses-example-T1}
% \end{figure}

\newsavebox{\wavepulsestack}
\newlength{\wavepulsefigurewidth}

\begin{figure}[p]
\centering
\setlength{\abovecaptionskip}{5pt}
\setlength{\belowcaptionskip}{0pt}

\sbox{\wavepulsestack}{%
  \vbox{%
    \offinterlineskip
    \hbox{\safeincludegraphics[width=1.10\linewidth]{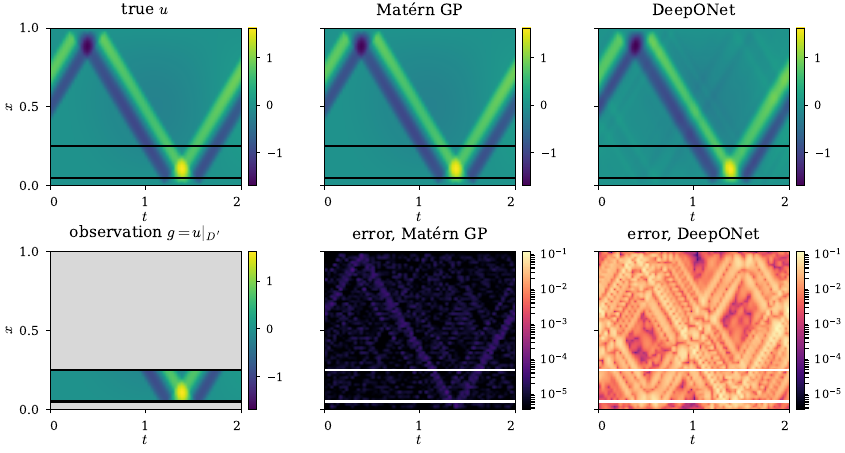}}%
    \hbox{\safeincludegraphics[width=1.10\linewidth]{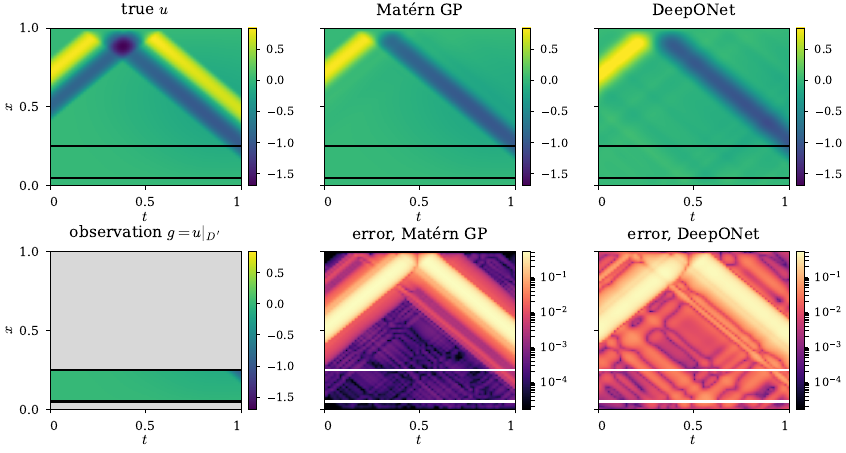}}%
  }%
}

\setlength{\wavepulsefigurewidth}{\wd\wavepulsestack}
\ifdim\dimexpr\ht\wavepulsestack+\dp\wavepulsestack\relax>0.73\textheight
  \settowidth{\wavepulsefigurewidth}{%
    \resizebox*{!}{0.73\textheight}{\usebox{\wavepulsestack}}%
  }%
\fi

\makebox[\linewidth][c]{%
  \safeincludegraphics[width=\wavepulsefigurewidth]{Images_rf/wave_left_pulses_example.pdf}%
}
\caption{Wave equation with travelling pulses, \(T=2>T_{\rm GCC}\), observation on \((0.05,0.25)\) (between the horizontal lines): a test sample with two pulses, both of which pass through the observation window. Top row: true solution and the predictions of the kernel method and of the DeepONet. Bottom row: the observation \(g=u|_{D'}\), which together with the source term is the input of both methods, and the pointwise errors relative to \(\max|u|\) on a common logarithmic scale.}
\label{fig:wave-pulses-example}

\par\medskip

\makebox[\linewidth][c]{%
  \safeincludegraphics[width=\wavepulsefigurewidth]{Images_rf/wave_left_pulsesT1_example.pdf}%
}
\caption{Wave equation with travelling pulses, \(T=1<T_{\rm GCC}\): the same initial data and source as in \Cref{fig:wave-pulses-example}, observed only up to \(T=1\). The pulse that starts at \(x\approx0.52\) and travels to the right does not reach the observation window before the final time; its values in \(\DPT\) are exactly zero, and it is absent from both predictions, whereas the pulse that passes through the window is reconstructed.}
\label{fig:wave-pulses-example-T1}

\end{figure}

\begin{figure}[!htbp]
\centering
\safeincludegraphics[width=0.7\textwidth]{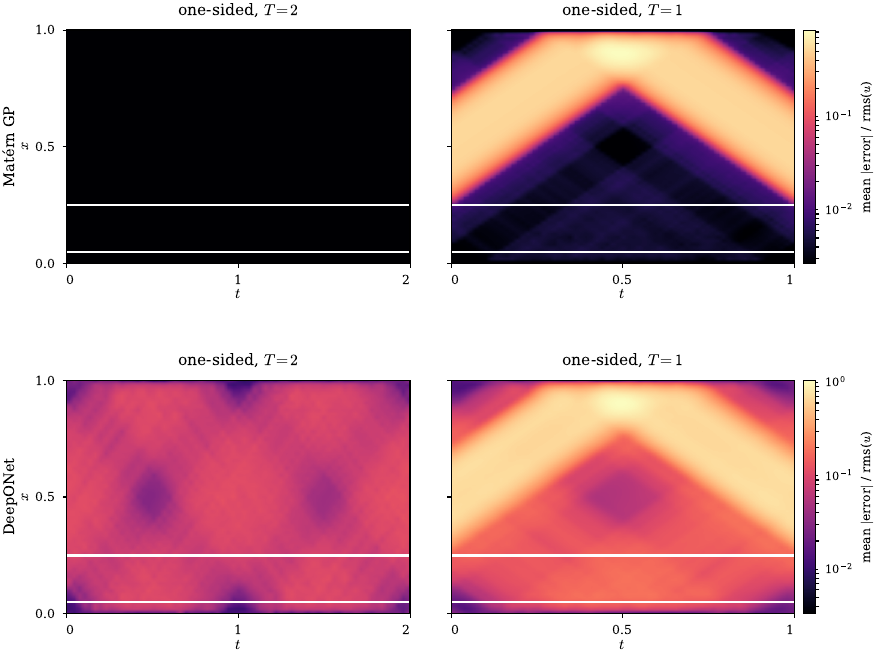}
\caption{Wave equation with travelling pulses: absolute error averaged over the test set, relative to the root mean square of \(u\), for \(T=2\) (left) and \(T=1\) (right). Top row: kernel method; bottom row: DeepONet.}
\label{fig:wave-pulses-errormaps}
\end{figure}

For \(T=2\) both methods reconstruct the rays from the passage of the pulses through the window: the mean relative error on \(\DT\setminus\DPT\) is \(5.7\cdot10^{-5}\) for the kernel method and \(0.12\) for the DeepONet (\Cref{tab:wave-pulses-errors}, \Cref{fig:wave-pulses-example}). For \(T=1\) the errors are \(0.41\) and \(0.58\): the rays that do not meet \(\DPT\) leave no trace in the data and therefore cannot be recovered by any method, and the error is concentrated along these rays (\Cref{fig:wave-pulses-example-T1,fig:wave-pulses-errormaps}). This is the content of the geometric control condition in \Cref{thm:wave-stability}, and it shows that the observation time, and not only the observation set, has to be chosen in accordance with the stability theory of the underlying continuation problem.

% =============================================================================
\section{The Stokes system}
\label{sec:stokes}

\subsection{The inverse problem for the Stokes system}

Let \(D\subset\R^d\) be open, bounded, simply connected, and smooth, with $d=2$ or $3$ for the three-ball theorem used below. We consider the stationary Stokes system
\begin{equation}\label{eq:stokes}
\begin{aligned}
    \Delta\bu+\nabla p&=\ff &&\text{in }D,\\
    \divop\bu&=f_d &&\text{in }D.
\end{aligned}
\end{equation}
The unknowns are the velocity \(\bu:D\to\R^d\) and pressure \(p:D\to\R\). The observation data are
\begin{equation}\label{eq:stokes-data}
    \bu=\bg\quad\text{in }D'.
\end{equation}
The weak formulation seeks \(\bu\in H^1(D;\R^d)\) and \(p\in L_0^2(D)\) such that
\begin{equation}\label{eq:stokes-weak}
\begin{aligned}
    \int_D \nabla\bu:\nabla\bv\,dx+
    \int_D p\,\divop\bv\,dx
    &=
    -\int_D \ff\cdot\bv\,dx,
    &&\forall \bv\in H_0^1(D;\R^d),\\
    \int_D (\divop\bu)w\,dx
    &=
    \int_D f_dw\,dx,
    &&\forall w\in L^2(D).
\end{aligned}
\end{equation}

\paragraph{Instantiation of the abstract framework.}
Here the full state is the pair $U=(\bu,p)$. Put
\begin{equation}\label{eq:stokes-abstract-identification}
 \mathscr D_SU:=(\Delta\bu+\nabla p,\divop\bu),\qquad
 \mathscr L_SU:=\bu|_{D'},
\end{equation}
and define the natural data space
\begin{equation}\label{eq:stokes-natural-data-space}
 X_{{\rm data},S}=:X_S
 :=L^2(D;\R^d)\times L^2(D)\times H^1(D';\R^d).
\end{equation}
There is no prescribed boundary component. The compatible domain
$\mathcal D(S_S)$ is denoted by $\HS$ below, and $S_S=\SSop$ returns the full
velocity--pressure pair. For the local conditional estimate, the error is
measured only in the velocity component on $B_{R_2}(x_0)$. For residuals we use
\begin{equation}\label{eq:stokes-residual-data-space}
 Z_S:=L^2(D;\R^d)\times L^2(D)\times L^2(D';\R^d).
\end{equation}
We identify $X_S$ with its natural image in $Z_S$ and define
\begin{equation}\label{eq:stokes-forward-data-operator}
 \mathcal T_S(\boldsymbol w,\pi)
   =(\Delta\boldsymbol w+\nabla\pi,\divop\boldsymbol w,
     \boldsymbol w|_{D'}).
\end{equation}
The momentum component is interpreted distributionally unless stronger
residual regularity is imposed.

\subsection{Stokes conditional stability}

%% [verification fix 2026-09-03] the bound was restated in the form that the superposition argument of \citet[Theorem 6.1]{Mishra1} actually produces; see the remark after the theorem.
The data assimilation problem for the Stokes system is studied in \citet{BH1} and the references therein; the conditional stability estimate below combines the classical well-posedness of the Dirichlet problem with the optimal three-ball inequality of \citet{Uhl}, following \citet[Theorem 6.1]{Mishra1}.
\begin{theorem}[Local Stokes stability]\label{thm:stokes-stability}
Let \(B_{R_1}(x_0)\subset D'\) and let \(R_1<R_2<R_3\) be such that \(B_{R_3}(x_0)\Subset D\). Assume also the admissible-radius condition $R_2/R_3<\widetilde R<1$ of \citet[Theorem 1.1]{Uhl} after scaling. Let \((\bu,p)\in H^1(D;\R^d)\times L_0^2(D)\) satisfy \eqref{eq:stokes-weak}. Then there exist constants \(C>0\) and \(\tau\in(0,1)\), depending on \(D\), \(d\), and \(R_1/R_3\), \(R_2/R_3\), such that
\begin{equation}\label{eq:stokes-stability}
\norm{\bu}_{L^2(B_{R_2}(x_0))}^2
\leq
C\left(
\mathcal F
+
\mathcal F^{\tau}\,\mathcal M_S^{1-\tau}
+
\bigl(\mathcal F^{1-\tau}+\mathcal M_S^{1-\tau}\bigr)
\norm{\bu}_{L^2(D')}^{2\tau}
\right),
\end{equation}
where
\[
    \mathcal F:=\norm{\ff}_{L^2(D)}^2+
\norm{f_d}_{L^2(D)}^2,
    \qquad
    \mathcal M_S:=\norm{\bu}_{L^2(D)}^2.
\]
\end{theorem}
The proof is given in \Cref{app:stability-proofs}.

\begin{corollary}[Stokes conditional continuity in the abstract form]
\label[corollary]{cor:stokes-abstract-continuity}
Let two compatible states have velocity difference $e_{\bu}$ satisfying
$\norm{e_{\bu}}_{L^2(D)}\leq A$. Let $\delta_S$ be the difference of their
data measured by
\[
 \delta_S:=\norm{\delta\ff}_{L^2(D)}+
           \norm{\delta f_d}_{L^2(D)}+
           \norm{\delta\bg}_{L^2(D')}.
\]
Then, for the fixed admissible balls in \Cref{thm:stokes-stability},
\begin{equation}\label{eq:stokes-abstract-continuity}
 \norm{\bu_1-\bu_2}_{L^2(B_{R_2})}
 \leq C A^{1-\tau}\delta_S^{\tau}.
\end{equation}
Since $H^1(D')\hookrightarrow L^2(D')$, the same conclusion holds with the
inherited $X_S$ discrepancy. Thus the Stokes local-velocity target realizes
\eqref{eq:abstract-S-continuity} with a conditional H\"older modulus.
\end{corollary}
The proof is given in \Cref{app:stability-proofs}.

\subsection{Stokes graph space and neural approximation}

\begin{definition}[Stokes compatible data space]
Let \(Y_S=H^1(D;\R^d)\times L_0^2(D)\). Define the compatible domain $\mathcal D(S_S)=\HS$ as the set of triples
\[
    (\ff,f_d,\bg)\in X_S
\]
for which there exists a unique pair \((\bu,p)\in Y_S\) satisfying \eqref{eq:stokes-weak} and \eqref{eq:stokes-data}. Let
\[
    \SSop(\ff,f_d,\bg)=(\bu,p).
\]
Equip \(\HS\) with
\[
\begin{aligned}
\norm{(\ff,f_d,\bg)}_{\HS}^2
&:=
\norm{\ff}_{L^2(D)}^2+
\norm{f_d}_{L^2(D)}^2+
\norm{\bg}_{H^1(D')}^2
+
\norm{\SSop(\ff,f_d,\bg)}_{Y_S}^2.
\end{aligned}
\]
\end{definition}

\begin{theorem}[Stokes graph-norm boundedness]\label{thm:stokes-graph}
The space \((\HS,\norm{\cdot}_{\HS})\) is a Hilbert space and \(\SSop:\HS\to Y_S\) is bounded and linear.
\end{theorem}

\begin{proof}
The proof follows from the closedness of the weak Stokes equations under graph-norm convergence and from linearity of the system.
\end{proof}

For compact $K\subset\HS$, apply \Cref{thm:abstract-deeponet}
with $X=\HS$, $Y=Y_S$, and $S=\SSop$.
The modulus is $\omega_S(t)=\norm{S}_{\mathcal L(X,Y)}t$. The
finite-coordinate, output, branch, and trunk approximations give
uniform convergence when the corresponding errors tend to zero.

\subsection{Residual-based Stokes operator error}

Under the uniform global velocity prior, the momentum,
divergence, and observation residuals give a H\"older estimate for
the velocity on the admissible interior ball in \Cref{thm:stokes-stability}. See \Cref{subsec:stokes-residual-operator} for the residual loss and bounds.

\subsection{Numerical experiments for the Stokes system}\label{subsec:stokes-numerics}

We consider the Stokes problem \eqref{eq:stokes} on \(D=(0,1)^2\) with \(f_d=0\) and non-homogeneous Dirichlet data. The force components are Gaussian random fields,
\[
    f_i(x,y)=120\sum_{m=1}^{47}\sum_{n=1}^{47}\frac{\xi^{(i)}_{mn}}{(m^2+n^2)^{s/2}}\sin(m\pi x)\sin(n\pi y),\quad i=1,2,
\]
with \(\xi^{(i)}_{mn}\sim\mathcal N(0,1)\) and \(s=5/2\). The boundary velocity is the trace of the divergence-free field \((\partial_y\psi,-\partial_x\psi)\) of the random stream function
\[
    \psi(x,y)=\sum_{\substack{m,n=0\\(m,n)\neq(0,0)}}^{24}\frac{\gamma_{mn}}{\max\{1,m^2+n^2\}^{s_\psi/2}}\cos(m\pi x-\vartheta_{mn})\cos(n\pi y-\varphi_{mn}),
\]
with \(\gamma_{mn}\sim\mathcal N(0,0.3^2)\), \(s_\psi=7/2\), and phases \(\vartheta_{mn},\varphi_{mn}\sim\mathcal U(0,2\pi)\), so that the compatibility condition \(\int_{\partial D}\bu\cdot n=0\) holds. The data for the numerical experiments is generated by discretizing the system on a staggered (MAC) grid with \(48\times48\) cells and solved by a sparse direct method with the pressure being normalized to zero mean. The velocity and pressure are then evaluated at the cell centres. The learned operator maps the grid values of \(\ff\) and of the velocity observation \(\bg=\bu|_{D'}\) to the pair \((\bu,p)\) on \(D\), i.e., neither the boundary velocity nor any pressure information is given. 

\begin{figure}[!htbp]
\centering
\safeincludegraphics[width=4.34in,height=0.80\textheight,keepaspectratio]{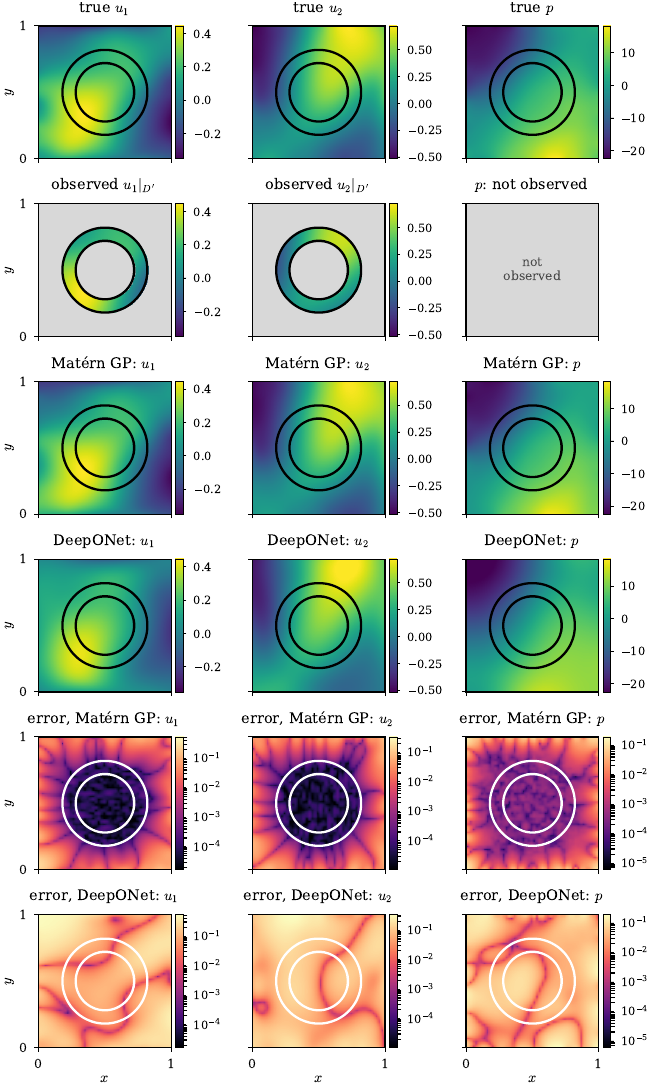}
\caption{Stokes system with random-field data, observation of the velocity on an annulus (outlined): a test sample with median error. Columns: the velocity components \(u_1\), \(u_2\) and the pressure \(p\). Rows: true field; the observation \(\bg=\bu|_{D'}\), which together with the force is the input of both methods (the pressure is not observed); the predictions of the kernel method and of the DeepONet; and the two pointwise errors relative to the maximum of the field on a common logarithmic scale.}
\label{fig:stokes-example}
\end{figure}

\begin{figure}[!htbp]
\centering
\safeincludegraphics[width=5.76in]{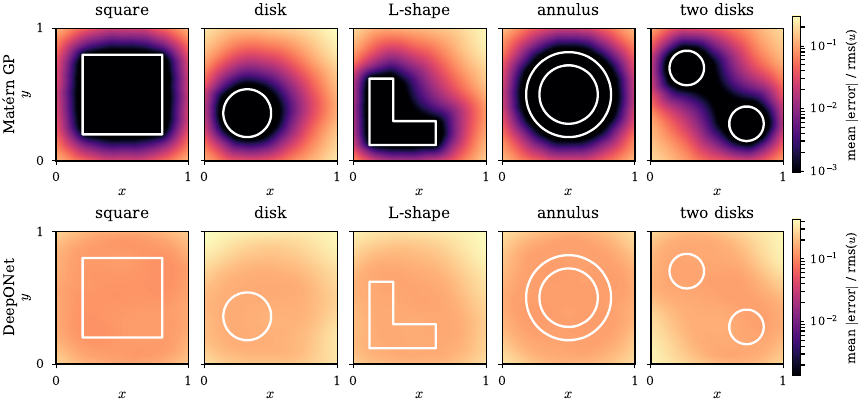}
\caption{Stokes system with random-field data: absolute error of the velocity component \(u_1\) averaged over the test set, relative to its root mean square, for the five observation subdomains (outlined). Top row: kernel method; bottom row: DeepONet. Each row has its own logarithmic colour scale.}
\label{fig:stokes-errormaps}
\end{figure}

\begin{figure}[!htbp]
\centering
\safeincludegraphics[width=0.62\textwidth]{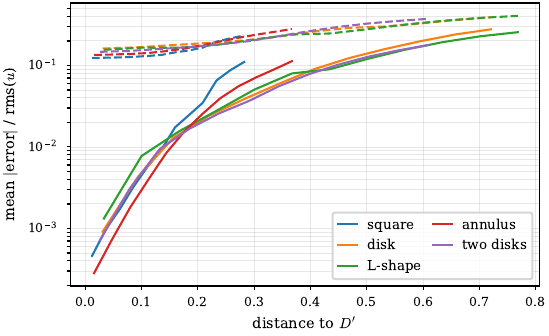}
\caption{Stokes system with random-field data: error of \(u_1\) averaged over the test set, relative to its root mean square, as a function of the distance to \(D'\) (solid: kernel method; dashed: DeepONet).}
\label{fig:stokes-error-distance}
\end{figure}

\paragraph{Results.}
\Cref{tab:stokes-errors,tab:stokes-pressure-errors} report the errors of the velocity and of the pressure, \Cref{fig:stokes-example} shows a test sample for the annular subdomain, and \Cref{fig:stokes-errormaps,fig:stokes-error-distance} show the distribution of the velocity error.

\begin{table}[!htbp]
\centering
\footnotesize
\setlength{\tabcolsep}{3.5pt}
\begin{tabular}{l c ccc ccc}
\toprule
 & & \multicolumn{3}{c}{Mat\'ern GP} & \multicolumn{3}{c}{DeepONet}\\
\cmidrule(lr){3-5}\cmidrule(lr){6-8}
$D'$ & $\frac{|D'|}{|D|}$ & $D$ & $D\setminus D'$ & noisy $g$ & $D$ & $D\setminus D'$ & noisy $g$\\
\midrule
(a) square & 0.34 & $3.5\cdot10^{-2}$ & $(4.4\pm2.2)\cdot10^{-2}$ & $7.2\cdot10^{-2}$ & $2.2\cdot10^{-1}$ & $(2.4\pm1.0)\cdot10^{-1}$ & $2.4\cdot10^{-1}$\\
(b) disk & 0.10 & $1.3\cdot10^{-1}$ & $(1.4\pm0.8)\cdot10^{-1}$ & $2.2\cdot10^{-1}$ & $3.6\cdot10^{-1}$ & $(3.7\pm1.5)\cdot10^{-1}$ & $3.7\cdot10^{-1}$\\
(c) L-shape & 0.14 & $1.1\cdot10^{-1}$ & $(1.2\pm0.7)\cdot10^{-1}$ & $1.7\cdot10^{-1}$ & $3.4\cdot10^{-1}$ & $(3.5\pm1.6)\cdot10^{-1}$ & $3.5\cdot10^{-1}$\\
(d) annulus & 0.17 & $4.2\cdot10^{-2}$ & $(4.6\pm2.3)\cdot10^{-2}$ & $8.5\cdot10^{-2}$ & $2.6\cdot10^{-1}$ & $(2.7\pm1.1)\cdot10^{-1}$ & $2.7\cdot10^{-1}$\\
(e) two disks & 0.11 & $7.6\cdot10^{-2}$ & $(8.1\pm4.5)\cdot10^{-2}$ & $1.4\cdot10^{-1}$ & $3.1\cdot10^{-1}$ & $(3.1\pm1.4)\cdot10^{-1}$ & $3.1\cdot10^{-1}$\\
\bottomrule
\end{tabular}
\caption{Relative $\ell^2$ errors of the learned Stokes (velocity $\bu$) continuation operator on the 500 test samples: mean error on all of $D$, mean $\pm$ standard deviation on the unobserved part $D\setminus D'$, and mean error on $D\setminus D'$ when the observation $g$ carries $1\%$ Gaussian noise (models trained on exact data). The subdomains are those of \Cref{fig:ucp-domains}.}
\label{tab:stokes-errors}
\end{table}

\begin{table}[!htbp]
\centering
\footnotesize
\setlength{\tabcolsep}{3.5pt}
\begin{tabular}{l c ccc ccc}
\toprule
 & & \multicolumn{3}{c}{Mat\'ern GP} & \multicolumn{3}{c}{DeepONet}\\
\cmidrule(lr){3-5}\cmidrule(lr){6-8}
$D'$ & $\frac{|D'|}{|D|}$ & $D$ & $D\setminus D'$ & noisy $g$ & $D$ & $D\setminus D'$ & noisy $g$\\
\midrule
(a) square & 0.34 & $3.1\cdot10^{-2}$ & $(3.4\pm2.1)\cdot10^{-2}$ & $5.2\cdot10^{-2}$ & $1.9\cdot10^{-1}$ & $(1.9\pm1.1)\cdot10^{-1}$ & $1.9\cdot10^{-1}$\\
(b) disk & 0.10 & $6.0\cdot10^{-2}$ & $(6.1\pm3.7)\cdot10^{-2}$ & $9.5\cdot10^{-2}$ & $2.4\cdot10^{-1}$ & $(2.4\pm1.4)\cdot10^{-1}$ & $2.4\cdot10^{-1}$\\
(c) L-shape & 0.14 & $5.1\cdot10^{-2}$ & $(5.5\pm3.3)\cdot10^{-2}$ & $7.8\cdot10^{-2}$ & $2.3\cdot10^{-1}$ & $(2.3\pm1.3)\cdot10^{-1}$ & $2.3\cdot10^{-1}$\\
(d) annulus & 0.17 & $3.3\cdot10^{-2}$ & $(3.5\pm2.1)\cdot10^{-2}$ & $5.9\cdot10^{-2}$ & $2.1\cdot10^{-1}$ & $(2.1\pm1.1)\cdot10^{-1}$ & $2.1\cdot10^{-1}$\\
(e) two disks & 0.11 & $4.2\cdot10^{-2}$ & $(4.4\pm2.6)\cdot10^{-2}$ & $7.1\cdot10^{-2}$ & $2.2\cdot10^{-1}$ & $(2.2\pm1.2)\cdot10^{-1}$ & $2.2\cdot10^{-1}$\\
\bottomrule
\end{tabular}
\caption{Relative $\ell^2$ errors of the learned Stokes (pressure $p$, normalised to zero mean) continuation operator on the 500 test samples: mean error on all of $D$, mean $\pm$ standard deviation on the unobserved part $D\setminus D'$, and mean error on $D\setminus D'$ when the observation $g$ carries $1\%$ Gaussian noise (models trained on exact data). The subdomains are those of \Cref{fig:ucp-domains}.}
\label{tab:stokes-pressure-errors}
\end{table}

The Stokes system is again the hardest of the five problems. The velocity is continued with a mean relative error on \(D\setminus D'\) between \(4.4\cdot10^{-2}\) and \(0.14\) by the kernel method and between \(0.24\) and \(0.37\) by the DeepONet, in the same order of the subdomains as for the Poisson equation: the centred square and the annulus are the easiest, the off-centre disk and the L-shaped region the hardest. The pressure, of which nothing is observed, is recovered with errors between \(3.4\cdot10^{-2}\) and \(6.1\cdot10^{-2}\) by the kernel method and between \(0.19\) and \(0.24\) by the DeepONet; it is again easier than the velocity because most of it is determined by the known force. The error of the kernel method grows with the distance to \(D'\) by a factor between \(74\) and \(256\) (\Cref{fig:stokes-error-distance}), as for the scalar problems, whereas that of the DeepONet grows only by a factor of \(1.5\)--\(2.2\). The DeepONet reaches its best validation error after \(60\)--\(100\) epochs and then overfits.

With \(1\%\) observation noise the error of the kernel method per unit of relative noise is between \(7\) (the centred square) and \(22\) (the off-centre disk), compared with \(5.1\)--\(30\) for the Poisson equation. The DeepONet's error is unchanged by the noise, as before.

% =============================================================================
\section{The Helmholtz equation}
\label{sec:helmholtz}

\subsection{The inverse problem for the Helmholtz equation}

Let \(D\subset\R^d\) be open, bounded, simply connected, and smooth. For a wave number \(k>0\), consider
\begin{equation}\label{eq:helmholtz}
    -\Delta u-k^2u=f
    \quad\text{in }D.
\end{equation}
The weak formulation is
\begin{equation}\label{eq:helmholtz-weak}
    \int_D \nabla u\cdot\nabla v\,dx
    -k^2\int_D uv\,dx
    =
    \int_D fv\,dx
    \qquad\forall v\in H_0^1(D).
\end{equation}
The observation data are
\begin{equation}\label{eq:helmholtz-data}
    u|_{D'}=g.
\end{equation}
The unique continuation problem is to recover \(u\) on \(D\) from \((f,g)\).

\paragraph{Instantiation of the abstract framework.}
For fixed $k>0$,
\begin{equation}\label{eq:helmholtz-abstract-identification}
 \mathscr D_ku:=(-\Delta-k^2)u,\qquad
 \mathscr L_ku:=u|_{D'},\qquad
 X_{{\rm data},k}=:X_k=L^2(D)\times H^1(D').
\end{equation}
There is no prescribed boundary component. The compatible domain
$\mathcal D(S_k)$ is denoted by $\HHlm$ below, and the continuation operator
is $S_k=\SHlm$. On
\begin{equation}\label{eq:helmholtz-residual-state-space}
 V_k:=\{w\in H^1(D):(-\Delta-k^2)w\in L^2(D)\},\qquad
 Z_k:=L^2(D)\times H^1(D'),
\end{equation}
the unified forward-data operator is
\begin{equation}\label{eq:helmholtz-forward-data-operator}
 \mathcal T_kw=(( -\Delta-k^2)w,w|_{D'}).
\end{equation}

\subsection{Helmholtz conditional stability}

For each fixed $k>0$, scalar elliptic continuation applied to
$\Delta u+k^2u=-f$ yields the same target-norm distinction as in
\Cref{thm:poisson-stability}; see \citet{ALE1}. Constants and exponents below
may depend on $k$. Wave-number-dependent estimates under particular
geometries are studied in \citet{MR3998787}; no uniform estimate as
$k\to\infty$ is asserted here.
\begin{theorem}[Helmholtz continuation stability]\label{thm:helmholtz-stability}
Let $u\in H^1(D)$ solve \eqref{eq:helmholtz-weak}, satisfy $u|_{D'}=g$,
and satisfy $\norm{u}_{H^1(D)}\leq M$. Put
$\delta=\norm{f}_{L^2(D)}+\norm{g}_{H^1(D')}$.
For $D'\Subset E\Subset D$, there are $C_{E,k}>0$ and
$\theta_{E,k}\in(0,1)$ such that
\[
 \norm{u}_{H^1(E)}\leq C_{E,k}M^{1-\theta_{E,k}}\delta^{\theta_{E,k}}.
\]
Globally, there is $\beta_k\in(0,1)$ such that
\[
 \norm{u}_{H^q(D)}\leq C_{q,k}M\Lambda_{\beta_k(1-q),M}(\delta),
 \qquad 0\leq q<1.
\]
If also $\norm{u}_{H^r(D)}\leq M_r$ with $r>1$, then
\[
 \norm{u}_{H^1(D)}\leq C_k M^{1-1/r}M_r^{1/r}
                              \Lambda_{\beta_k(r-1)/r,M}(\delta).
\]
\end{theorem}
\begin{proof}
Use the fixed-coefficient scalar elliptic propagation estimates, followed
by the interior energy estimate and interpolation as in the Poisson proof.
\end{proof}

Thus, on a class whose differences satisfy an $H^1(D)$ bound by $A$,
\Cref{thm:helmholtz-stability} realizes \eqref{eq:abstract-S-continuity} with
\begin{equation}\label{eq:helmholtz-operator-moduli}
 \omega_{k,E,A}(t)=A^{1-\theta_{E,k}}t^{\theta_{E,k}},\qquad
 \omega_{k,q,A}(t)=A\Lambda_{\beta_k(1-q),A}(t),\quad 0\leq q<1,
\end{equation}
up to fixed $k$-dependent constants.

\subsection{Helmholtz graph space and approximation}

\begin{definition}[Helmholtz compatible data space]
Define
\[
\mathcal D(S_k)=\HHlm:=
\left\{
(f,g)\in X_k:
\exists!\,u\in H^1(D)\text{ satisfying }\eqref{eq:helmholtz-weak}\text{ and }u|_{D'}=g
\right\}.
\]
Let \(\SHlm(f,g)=u\), and equip \(\HHlm\) with
\[
    \norm{(f,g)}_{\HHlm}^2
    :=
    \norm{f}_{L^2(D)}^2+
\norm{g}_{H^1(D')}^2+
\norm{\SHlm(f,g)}_{H^1(D)}^2.
\]
\end{definition}

\begin{theorem}[Helmholtz graph-norm boundedness]\label{thm:helmholtz-graph}
The space \((\HHlm,\norm{\cdot}_{\HHlm})\) is a Hilbert space and \(\SHlm:\HHlm\to H^1(D)\) is bounded and linear.
\end{theorem}

\begin{proof}
The proof follows as in the Poisson graph-norm case, replacing the Poisson weak formulation by \eqref{eq:helmholtz-weak}.
\end{proof}

For compact $K\subset\HHlm$, apply \Cref{thm:abstract-deeponet} with
$X=\HHlm$, $Y=H^1(D)$, $S=\SHlm$, and
$\omega_S(t)=\norm{\SHlm}_{\mathcal L(\HHlm,H^1(D))}t$.
For compact $K$ in the inherited data norm, assume $P_m(K)\subset\HHlm$
and a common $H^1(D)$ bound on $\SHlm(K)$ and $\SHlm(P_mK)$ for all $m$.
Use the local $H^1(E)$ or global $H^q(D)$ modulus in
\eqref{eq:helmholtz-operator-moduli} and measure all output errors in the
chosen target norm. For global $H^1(D)$, use the stronger $H^r(D)$ prior
on both sets and the corresponding modulus in \Cref{thm:helmholtz-stability}.

\subsection{Residual-based Helmholtz operator error}

For fixed $k$, \Cref{thm:helmholtz-stability} gives H\"older
residual estimates in interior $H^1$ and logarithmic estimates in
global $H^q$, $0\leq q<1$, under the uniform $H^1(D)$ prior. See \Cref{subsec:helmholtz-residual-operator} for the residual loss and bounds.

\subsection{Numerical experiments for the Helmholtz equation}\label{subsec:helmholtz-numerics}

The setting is the same as for the Poisson equation in \Cref{subsec:poisson-numerics}, with wave number \(k=15\), i.e.\ about \(2.4\) wavelengths across \(D\). The source and the Dirichlet datum are the same Gaussian random fields, with \(A=600\) and \(B=1\), and \(-\Delta u-k^2u=f\) is discretized by the five-point scheme and solved exactly in the discrete sine basis. The value \(k^2=225\) lies between the Dirichlet eigenvalues \(20\pi^2\approx197.4\) and \(25\pi^2\approx246.7\) of \(-\Delta\) on \(D\), so that the boundary value problem that generates the data is well posed. The boundary condition is again not part of the input.

\begin{figure}[!htbp]
\centering
\safeincludegraphics[width=\textwidth]{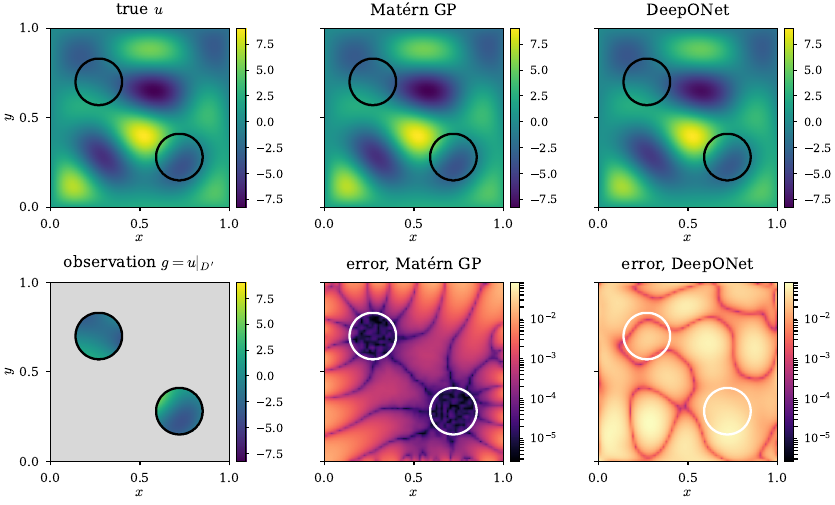}
\caption{Helmholtz equation with \(k=15\) and random-field data, observation on two disks (outlined): a test sample with median error. Top row: true solution and the predictions of the kernel method and of the DeepONet. Bottom row: the observation \(g=u|_{D'}\), which together with the source term is the input of both methods, and the pointwise errors relative to \(\max|u|\) on a common logarithmic scale.}
\label{fig:helmholtz-example}
\end{figure}

\begin{figure}[!htbp]
\centering
\safeincludegraphics[width=5.76in]{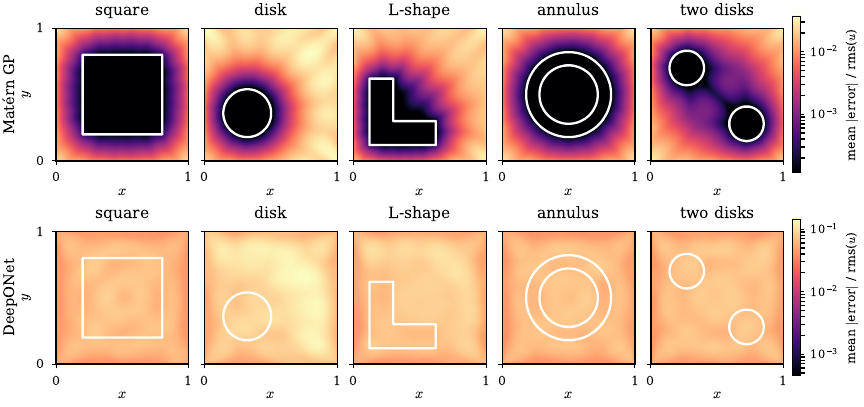}
\caption{Helmholtz equation with random-field data: absolute error averaged over the test set, relative to the root mean square of \(u\), for the five observation subdomains (outlined). Top row: kernel method; bottom row: DeepONet. Each row has its own logarithmic colour scale.}
\label{fig:helmholtz-errormaps}
\end{figure}

\begin{figure}[!htbp]
\centering
\safeincludegraphics[width=0.62\textwidth]{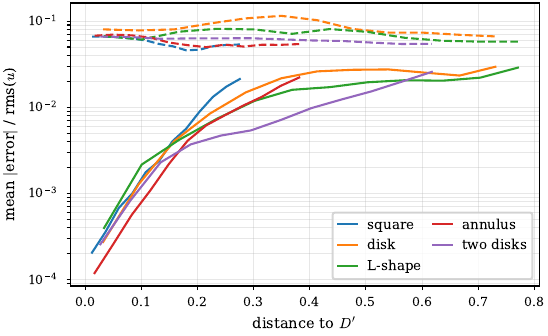}
\caption{Helmholtz equation with random-field data: error averaged over the test set, relative to the root mean square of \(u\), as a function of the distance to \(D'\) (solid: kernel method; dashed: DeepONet).}
\label{fig:helmholtz-error-distance}
\end{figure}

\paragraph{Results.}
\Cref{tab:helmholtz-errors} reports the errors, \Cref{fig:helmholtz-example} shows a test sample for the subdomain that consists of two disks, and \Cref{fig:helmholtz-errormaps,fig:helmholtz-error-distance} show the distribution of the error.

\begin{table}[!htbp]
\centering
\footnotesize
\setlength{\tabcolsep}{3.5pt}
\begin{tabular}{l c ccc ccc}
\toprule
 & & \multicolumn{3}{c}{Mat\'ern GP} & \multicolumn{3}{c}{DeepONet}\\
\cmidrule(lr){3-5}\cmidrule(lr){6-8}
$D'$ & $\frac{|D'|}{|D|}$ & $D$ & $D\setminus D'$ & noisy $g$ & $D$ & $D\setminus D'$ & noisy $g$\\
\midrule
(a) square & 0.36 & $6.3\cdot10^{-3}$ & $(9.4\pm3.8)\cdot10^{-3}$ & $2.2\cdot10^{-2}$ & $8.9\cdot10^{-2}$ & $(9.8\pm3.7)\cdot10^{-2}$ & $9.8\cdot10^{-2}$\\
(b) disk & 0.10 & $2.4\cdot10^{-2}$ & $(2.6\pm1.2)\cdot10^{-2}$ & $1.3\cdot10^{-1}$ & $1.3\cdot10^{-1}$ & $(1.4\pm0.6)\cdot10^{-1}$ & $1.4\cdot10^{-1}$\\
(c) L-shape & 0.15 & $1.5\cdot10^{-2}$ & $(1.7\pm0.8)\cdot10^{-2}$ & $4.9\cdot10^{-2}$ & $1.0\cdot10^{-1}$ & $(1.1\pm0.4)\cdot10^{-1}$ & $1.1\cdot10^{-1}$\\
(d) annulus & 0.16 & $7.4\cdot10^{-3}$ & $(8.2\pm3.3)\cdot10^{-3}$ & $2.2\cdot10^{-2}$ & $9.0\cdot10^{-2}$ & $(9.0\pm3.3)\cdot10^{-2}$ & $9.0\cdot10^{-2}$\\
(e) two disks & 0.10 & $9.3\cdot10^{-3}$ & $(1.0\pm0.4)\cdot10^{-2}$ & $3.0\cdot10^{-2}$ & $9.3\cdot10^{-2}$ & $(9.4\pm3.2)\cdot10^{-2}$ & $9.5\cdot10^{-2}$\\
\bottomrule
\end{tabular}
\caption{Relative $\ell^2$ errors of the learned Helmholtz ($k=15$) continuation operator on the 500 test samples: mean error on all of $D$, mean $\pm$ standard deviation on the unobserved part $D\setminus D'$, and mean error on $D\setminus D'$ when the observation $g$ carries $1\%$ Gaussian noise (models trained on exact data). The subdomains are those of \Cref{fig:ucp-domains}.}
\label{tab:helmholtz-errors}
\end{table}

The oscillatory solutions are continued from all five subdomains with a mean relative error on \(D\setminus D'\) between \(8.2\cdot10^{-3}\) and \(2.6\cdot10^{-2}\) for the kernel method and between \(9.0\cdot10^{-2}\) and \(0.14\) for the DeepONet. As for the Poisson equation, the error of the kernel method grows with the distance to the observation set, by a factor between \(47\) and \(113\) from the nearest to the most distant tenth of \(D\setminus D'\) (\Cref{fig:helmholtz-error-distance}), and the error of the DeepONet is nearly uniform. The random-field data contain all boundary modes up to \(m=64\), of which only \(m\le4\) are propagating; the others are evanescent, their extensions decay like \(e^{-\sqrt{m^2\pi^2-k^2}\,d}\) with the distance \(d\) from the boundary, and they can be recovered only close to the observation set. The error per unit of relative observation noise ranges from \(2.2\) for the annulus to \(13\) for the off-centre disk, compared with \(5.1\) to \(30\) for the Poisson equation on the same subdomains. This observation concerns the fixed wave number and the data of this experiment; the constants in \Cref{thm:helmholtz-stability} depend on \(k\), and we refer to \citep{MR3998787} for wave-number-explicit stability estimates.

\paragraph{Computational cost.}
\Cref{tab:cost} lists the cost of the two methods for all five equations. Training takes a few minutes for either method on one consumer GPU. The kernel method has only two hyperparameters per input block besides the nugget and no further trainable parameters, but its evaluation requires the kernel between the new input and all training inputs; the DeepONet is cheaper to evaluate.

\begin{table}[!htbp]
\centering
\small
\begin{tabular}{l cc ccc}
\toprule
 & \multicolumn{2}{c}{Mat\'ern GP} & \multicolumn{3}{c}{DeepONet}\\
\cmidrule(lr){2-3}\cmidrule(lr){4-6}
PDE & training [s] & inference [ms] & parameters & training [s] & inference [ms]\\
\midrule
Poisson & 164 & 0.24 & 306\,305 & 144 & 0.013\\
Helmholtz & 164 & 0.24 & 309\,684 & 140 & 0.013\\
Stokes & 164 & 0.32 & 411\,523 & 161 & 0.020\\
Heat & 164 & 0.25 & 293\,931 & 161 & 0.015\\
Wave & 164 & 0.25 & 297\,409 & 158 & 0.014\\
\bottomrule
\end{tabular}
\caption{Cost per experiment on one consumer GPU (NVIDIA RTX 4060 Ti), averaged over the subdomains: training time (for the GP: hyperparameter optimisation and factorisation) and inference time per input.}
\label{tab:cost}
\end{table}

% =============================================================================
\section{Architecture-specific approximation estimates}\label{sec:architecture-specific-estimates}

Let $K\subset X$ be compact in the inherited data or graph norm.
Let $P_m$ be an input reconstruction with $P_m(K)\subset\mathcal D(S)$.
For $v\in K$, assume
$\norm{S(v)-S(P_m v)}_Y\leq\Omega_K(\norm{v-P_m v}_X)$
with a nondecreasing modulus $\Omega_K$.
Let $Q_R$ be a finite-rank output map and $\mathcal N_\theta$ a predictor.
Define the input, output, and approximation errors by
\[
 \begin{aligned}
 \eta_m&=\sup_{v\in K}\norm{v-P_mv}_X,\qquad
 \xi_R=\sup_{v\in K}\norm{(I-Q_R)S(P_mv)}_Y,\\
 \eps_{\mathsf A}&=\sup_{v\in K}\norm{Q_RS(P_mv)-\mathcal N_\theta(v)}_Y.
 \end{aligned}
\]

\begin{theorem}[Master architecture error bound]\label{thm:master-architecture-bound}
Under the assumptions above,
\[
    \sup_{v\in K}\norm{S(v)-\mathcal N_\theta(v)}_Y
    \leq
    \Omega_K(\eta_m)+\xi_R+\eps_{\mathsf A}.
\]
\end{theorem}

\begin{proof}
Insert $S(P_m v)$ and $Q_RS(P_m v)$, apply the continuity modulus
to the first difference, and take the supremum over $v\in K$.
\end{proof}

For bounded linear $Q_R$, put
$\zeta_R:=\sup_{v\in K}\norm{(I-Q_R)S(v)}_Y$. The identity used in
\eqref{eq:abstract-true-output} gives
\begin{equation}\label{eq:master-true-output}
 \sup_{v\in K}\norm{S(v)-\mathcal N_\theta(v)}_Y
 \leq \norm{Q_R}_{\mathcal L(Y)}\Omega_K(\eta_m)+\zeta_R+\eps_{\mathsf A}.
\end{equation}
This avoids assuming higher regularity of $S(P_mK)$ merely from regularity
of $S(K)$. For uniformly bounded projections, if the chosen compatible
encoder realizes $\eta_m\lesssim m^{-a_X}$ and the true outputs are uniformly
bounded in $H^r$, an output projection measured in $H^q$ may satisfy
\[
 \zeta_R\lesssim R^{-(r-q)/d},\qquad
 \sup_K\norm{S-\mathcal N_\theta}_{H^q}
 \lesssim\Omega_K(m^{-a_X})+R^{-(r-q)/d}+\eps_{\mathsf A}.
\]
Here $R$ counts output coefficients. The input exponent is determined by the
norm in $X$: for $H^s$ data measured in $L^2$ it is typically $s/d$, whereas
for $X_P$ it is $(s-1)/d$, when an admissible reconstruction actually
realizes the rate. Keeping the original $\xi_R$ instead requires output
regularity on $S(P_mK)$. Point evaluations are not bounded sensors on
$L^2$, or on $H^1$ in dimension at least two; their use requires more
regular inputs, a fixed discretization, or replacement by averaged sensors.

The rest of the section identifies \(\eps_{\mathsf A}\) for several
architectures.

\subsection{DeepONet}\label{subsec:arch-deeponet}

The branch and trunk approximation from \Cref{thm:abstract-deeponet}, with
$p=R$, gives $\eps_{\mathsf{DeepONet}}\leq B_R\eps_{\rm tr}+A_RR\eps_{\rm br}$
in \Cref{thm:master-architecture-bound}. The target norm and the compatible
input projection determine the applicable modulus and projection rates,
as illustrated for Poisson in \Cref{cor:poisson-rates}.
For the DeepONet architecture \citep{Lu2019LearningNO} and its approximation
theory see \citet{lanthaler2022error}.

\subsection{Fourier Neural Operators}\label{subsec:arch-fno}

For Fourier neural operators we assume, for simplicity, that \(D\) is a
periodic box for the approximation, or that a fixed bounded Sobolev extension to a periodic box is used. This is an approximation device, not an added periodic boundary condition for the continuation PDE. Let
\(\Pi_R\) denote the Fourier projection onto modes \(\abs{k}\leq R\), and let
\(Y=H^q(D)\). The compressed target is
\[
    \Pi_RS(P_mv).
\]
An FNO with mode budget \(\kappa\geq R\) and parameters \(\theta\) is viewed as
a neural approximation to the finite-dimensional Fourier-coefficient map
\[
    v\mapsto \Pi_RS(P_mv).
\]

Universal approximation and error bounds for FNOs are established in \citep{Kovachki2021OnUA}.
\begin{theorem}[FNO approximation estimate]\label{thm:arch-fno-error}
Assume that $\sup_{v\in K}\norm{S(v)}_{H^r(D)}<\infty$ with \(r>q\), and that the compatible input projection
satisfies \(\eta_m\to0\). Write $C_Q=\sup_R\norm{\Pi_R}_{\mathcal L(H^q(D))}<\infty$, with $C_Q=1$ on the periodic box and the fixed extension/restriction bound otherwise. Let \(\mathcal F_\theta\) be an FNO such that
\[
    \sup_{v\in K}
    \norm{\Pi_RS(P_mv)-\mathcal F_\theta(v)}_{H^q(D)}
    \leq
    \eps_{\rm FNO}.
\]
Then
\[
    \sup_{v\in K}
    \norm{S(v)-\mathcal F_\theta(v)}_{H^q(D)}
    \leq
    C_Q\Omega_K(\eta_m)
    +
    C\sup_{v\in K}\norm{S(v)}_{H^r(D)}R^{q-r}
    +
    \eps_{\rm FNO}.
\]
If, in addition, the compatible encoder achieves $\eta_m\lesssim m^{-s/d}$ in the chosen data norm,
then
\[
    \sup_{v\in K}
    \norm{S(v)-\mathcal F_\theta(v)}_{H^q(D)}
    \lesssim
    \Omega_K(m^{-s/d})+R^{q-r}+\eps_{\rm FNO}.
\]
\end{theorem}
The proof is given in \Cref{app:learning-proofs}.

For Poisson continuation measured globally in $H^q(D)$, $0\leq q<1$,
under the uniform $H^1$ prior for both true and reconstructed solutions, the FNO rate reads
\[
    \sup_{v\in K}
    \norm{S(v)-\mathcal F_\theta(v)}_{H^q(D)}
    \lesssim
    \Lambda_{\beta(1-q),M}(m^{-s/d})+R^{q-r}+\eps_{\rm FNO}.
\]
For fixed-$k$ Helmholtz the same expression uses $\beta_k$ and $k$-dependent constants. With a bounded extension from an interior subdomain $E\Subset D$, and the output projection and FNO error measured in $H^q(E)$, $0\leq q\leq1$, the corresponding estimate becomes
\[
    \sup_{v\in K}
    \norm{S(v)-\mathcal F_\theta(v)}_{H^q(E)}
    \lesssim
    m^{-\tau s/d}+R^{q-r}+\eps_{\rm FNO}.
\]

\subsection{Convolutional Neural Operators}\label{subsec:arch-cno}

CNO-type architectures are naturally tied to multiresolution discretizations.
Let \(h>0\) denote the grid scale, let $I_h:X\to X_h\subset X$ be a reconstruction from sampled or averaged inputs, and let \(D_h:Y_h\to Y\) be a reconstruction map. A CNO
is viewed as an approximation to the grid-to-grid map
\[
    I_hv\mapsto Q_hS(I_hv),
\]
where \(Q_h:Y\to Y_h\) is the output sampling or projection.

Convolutional neural operators are introduced in \citep{Raonic2023ConvolutionalNO}.
\begin{theorem}[CNO approximation estimate]\label{thm:arch-cno-error}
Assume $I_h(K)$ is compatible and the same solution prior and modulus $\Omega_K$ apply to every pair $(v,I_hv)$. Assume that for all \(v\in K\),
\[
    \norm{v-I_hv}_X\leq C_Xh^s,
\]
and that for all \(w\in S(I_hK)\),
\[
    \norm{w-D_hQ_hw}_Y\leq C_Yh^\beta.
\]
Let \(\mathcal C_\theta\) be a CNO satisfying
\[
    \sup_{v\in K}
    \norm{D_hQ_hS(I_hv)-\mathcal C_\theta(v)}_Y
    \leq
    \eps_{\rm CNO}(h,\theta).
\]
Then
\[
    \sup_{v\in K}\norm{S(v)-\mathcal C_\theta(v)}_Y
    \leq
    \Omega_K(C_Xh^s)+C_Yh^\beta+\eps_{\rm CNO}(h,\theta).
\]
\end{theorem}
The proof is given in \Cref{app:learning-proofs}.

If the output is measured in \(H^q\) and \(S(I_hK)\) is bounded in \(H^r\),
then one can often take \(\beta=r-q\). Hence the CNO rate has the form
\[
    \sup_{v\in K}\norm{S(v)-\mathcal C_\theta(v)}_{H^q}
    \lesssim
    \Omega_K(h^s)+h^{r-q}+\eps_{\rm CNO}(h,\theta).
\]
In global elliptic continuation this becomes logarithmic in \(h^s\), while in
interior elliptic continuation it becomes \(h^{\tau s}\).

\subsection{Kernel operator regression}\label{subsec:arch-kernel}

Kernel operator regression is naturally formulated after finite-dimensional
input and output compression. Let
\[
    z=E_m(v)\in Z_m\subset \R^m
\]
be the encoded input. Assume $P_m=R_mE_m$ with a compatible reconstruction $R_m$, and let
\[
    F_R(z):=Q_RS(R_mz)=Q_RS(P_mv)\in Y_R
\]
be the projected output. We assume that $Y_R$ is a finite-dimensional Hilbert space and use a scalar positive-definite kernel acting componentwise, that is, the kernel $kI_{Y_R}$. Assume that
\(F_R\) belongs to the corresponding vector-valued RKHS \(\mathcal H_k(Z_m;Y_R)\) with kernel
\(k\). Given training data \(z_i=E_m(v_i)\), \(i=1,\dots,n\), let
\[
    K_n=(k(z_i,z_j))_{i,j=1}^n,
    \qquad
    k_z=(k(z,z_1),\dots,k(z,z_n))^T.
\]
In the noiseless case, the kernel interpolant is
\[
    \widehat F_{n,R}(z)=k_z^TK_n^{-1}F_R(Z),
\]
where \(F_R(Z)=(F_R(z_1),\dots,F_R(z_n))^T\).

Kernel operator regression in this form is studied in \citet{BATLLE2023112549}; the power-function bound below is the standard estimate of scattered-data interpolation in reproducing kernel Hilbert spaces \citep{steinwart2008support}.
\begin{theorem}[Kernel operator regression error]\label{thm:arch-kernel-error}
Assume that \(K_n\) is invertible and that \(F_R\in\mathcal H_k(Z_m;Y_R)\).
Define the power function
\[
    P_{n,k}(z)^2
    :=
    k(z,z)-k_z^TK_n^{-1}k_z.
\]
Then
\[
    \norm{F_R(z)-\widehat F_{n,R}(z)}_{Y_R}
    \leq
    P_{n,k}(z)\norm{F_R}_{\mathcal H_k(Z_m;Y_R)}.
\]
Consequently, the corresponding kernel operator approximation
\(\mathcal K_{n,R}(v):=\widehat F_{n,R}(E_m v)\) satisfies
\[
\begin{aligned}
    \sup_{v\in K}\norm{S(v)-\mathcal K_{n,R}(v)}_Y
    &\leq
    \Omega_K(\eta_m)+\xi_R
    \\
    &\quad+
    \left(\sup_{z\in E_mK}P_{n,k}(z)\right)
    \norm{F_R}_{\mathcal H_k(Z_m;Y_R)}.
\end{aligned}
\]
\end{theorem}
The proof is given in \Cref{app:learning-proofs}.

If the training outputs contain noise \(\varepsilon_i\in Y_R\),
\(\norm{(\varepsilon_1,\dots,\varepsilon_n)}_{\ell^2(Y_R)}\leq\delta\), and
one uses the interpolating formula with noisy data, then the additional
stability factor is
\[
    \sup_{z\in E_mK}\norm{k_z^TK_n^{-1}}_{\ell^2}\,\delta.
\]
For Tikhonov-regularized kernel regression with the averaged squared loss, replace $K_n^{-1}$ by $(K_n+n\lambda I)^{-1}$, which trades this noise-amplification factor against a regularization bias.

For Matern kernels on a quasi-uniform training set in an \(m\)-dimensional
encoded input domain, the power function decays algebraically with the fill
distance. Thus, in the noiseless case, the kernel operator error has the
representative form
\[
    \sup_{v\in K}\norm{S(v)-\mathcal K_{n,R}(v)}_Y
    \lesssim
    \Omega_K(\eta_m)+\xi_R+h_Z^\nu
    \norm{F_R}_{\mathcal H_k},
\]
where \(h_Z\) is the fill distance of the encoded training inputs and \(\nu\)
is the smoothness parameter of the kernel-dependent native space.

\subsection{PCA-Net}\label{subsec:arch-pcanet}

PCA-Net uses data-adapted input and output bases. Throughout this subsection $X$ and $Y$ are Hilbert spaces. For the Banach outputs $Y_H$ and $Y_W$, one must first choose a suitable Hilbert target norm controlled by the corresponding stability estimate and use that norm for the graph and covariance construction. Let \(\mu\) be a probability
measure on the graph-norm data space, with finite second moment. Let
\((\lambda_j,\phi_j)_{j\geq1}\) be the covariance eigenpairs of \(\mu\) in
\(X\), and let \((\rho_j,\psi_j)_{j\geq1}\) be the covariance eigenpairs of
\(S_\#\mu\) in \(Y\). Define the PCA projections
\[
    P_mv=\sum_{j=1}^m \ip{v}{\phi_j}_X\phi_j,
    \qquad
    Q_py=\sum_{j=1}^p \ip{y}{\psi_j}_Y\psi_j.
\]
If \(S:X\to Y\) is bounded and linear, then the ideal PCA-Net is the finite
rank operator
\[
    \mathcal P_{p,m}:=Q_pSP_m.
\]

Upper and lower complexity bounds for PCA-Net are given in \citep{lanthaler2023operator}.
\begin{theorem}[PCA-Net average-case estimate]\label{thm:arch-pcanet-error}
Assume \(S:X\to Y\) is bounded and linear and that \(\mu\) is centred. Then
\[
    \left(
    \int_X\norm{Sv-\mathcal P_{p,m}v}_Y^2\,d\mu(v)
    \right)^{1/2}
    \leq
    \norm{S}_{\mathcal L(X,Y)}
    \left(\sum_{j>m}\lambda_j\right)^{1/2}
    +
    \left(\sum_{j>p}\rho_j\right)^{1/2}.
\]
If the finite-dimensional matrix representing \(Q_pSP_m\) is learned with
operator error \(\eps_{\rm mat}\), then the learned PCA-Net
\(\widehat{\mathcal P}_{p,m}\) satisfies
\[
\begin{aligned}
    &
    \left(
    \int_X\norm{Sv-\widehat{\mathcal P}_{p,m}v}_Y^2\,d\mu(v)
    \right)^{1/2}
    \\
    &\qquad\leq
    \norm{S}_{\mathcal L(X,Y)}
    \left(\sum_{j>m}\lambda_j\right)^{1/2}
    +
    \left(\sum_{j>p}\rho_j\right)^{1/2}
    +
    \eps_{\rm mat}
    \left(\sum_{j=1}^m\lambda_j\right)^{1/2}.
\end{aligned}
\]
\end{theorem}
The proof is given in \Cref{app:learning-proofs}.

If
\[
    \lambda_j\lesssim j^{-2a},
    \qquad
    \rho_j\lesssim j^{-2b},
    \qquad
    a,b>1/2,
\]
then the ideal PCA-Net error satisfies
\[
    \left(
    \int_X\norm{Sv-\mathcal P_{p,m}v}_Y^2\,d\mu(v)
    \right)^{1/2}
    \lesssim
    m^{1/2-a}+p^{1/2-b}.
\]

\subsection{Summary of architecture-dependent terms}

Combining \Cref{thm:master-architecture-bound} with the estimates above gives
\[
    \boxed{
    \text{total error}
    \leq
    \text{PDE stability term}
    +
    \text{output projection term}
    +
    \text{architecture term}.
    }
\]
The architecture terms are:
\[
\begin{array}{c|c}
\text{Architecture} & \text{Architecture term} \\
\hline
\text{DeepONet} & B_R\eps_{\rm tr}+A_RR\eps_{\rm br} \\
\text{FNO} & \eps_{\rm FNO} \\
\text{CNO} & \eps_{\rm CNO}(h,\theta) \\
\text{Kernel operator regression} &
\displaystyle
\sup_{z\in E_mK}P_{n,k}(z)\norm{F_R}_{\mathcal H_k} \\
\text{PCA-Net} &
\displaystyle
\eps_{\rm mat}\left(\sum_{j=1}^m\lambda_j\right)^{1/2}
\end{array}
\]
For Poisson and fixed-$k$ Helmholtz continuation in the full domain, the conditional stability term is logarithmic in $H^q(D)$, $0\leq q<1$, under the uniform $H^1$ prior. A global $H^1$ target requires the stronger prior stated earlier. For interior $H^1$ continuation the modulus is H\"older. For the
heat and wave estimates used in this paper it is Lipschitz in the stated
residual or graph norms.

% =============================================================================
\section{Learning-theoretic generalization and sample complexity}
\label{sec:learning-theoretic-generalization}

The estimates in the previous sections are primarily approximation and
stability estimates: they quantify how well a chosen architecture can
represent the continuation map, and how errors are amplified by the PDE
stability modulus. We now add a statistical layer. This section shows how
finite training data affect the learned operator.

\subsection{Supervised learning setup}\label{subsec:supervised-learning}

Let $X$ denote either the natural space $X_{\rm data}$ of
\Cref{subsec:abstract-pde-setup} for the PDE under consideration (for instance
$X_P=L^2(D)\times H^1(D')$ for Poisson) or the corresponding graph space such
as $\HP$. Let $Y$ denote the chosen target norm for $S$. Let
\(K\subset X\) be the compact
admissible set of inputs under consideration, and let
\[
    S:K\to Y
\]
be the exact continuation operator. We assume that training data are sampled
as
\[
    v_i\sim \mu,\qquad
    y_i=S(v_i)+\xi_i,\qquad
    i=1,\dots,N,
\]
where \(\mu\) is a probability measure supported on \(K\), and \(\xi_i\) is
an observation noise term. The pairs are sampled independently and identically. In the noiseless case, \(\xi_i=0\). In the elliptic natural-data setting, the admissible target is $H^q(D)$, $q<1$, or interior $H^1$, unless a stronger prior is imposed.

Let \(\mathcal A\) be a hypothesis class of neural or kernel operators
\(A:K\to Y\). For a loss function \(\ell:Y\times Y\to\R_+\), define the
population risk and empirical risk by
\[
    \mathcal R(A)
    :=
    \mathbb E_{v\sim\mu}\left[\ell(A(v),S(v))\right],
    \qquad
    \widehat{\mathcal R}_N(A)
    :=
    \frac1N\sum_{i=1}^N\ell(A(v_i),y_i).
\]
When there is no noise, the empirical risk uses \(y_i=S(v_i)\). When there is
noise, \(\widehat{\mathcal R}_N\) is the noisy empirical risk. A trained model
is an approximate empirical risk minimizer:
\[
    \widehat A_N
    \in
    \mathcal A,
    \qquad
    \widehat{\mathcal R}_N(\widehat A_N)
    \leq
    \inf_{A\in\mathcal A}\widehat{\mathcal R}_N(A)
    +
    \varepsilon_{\rm opt},
\]
where \(\varepsilon_{\rm opt}\geq0\) accounts for optimization error.

\begin{definition}[Truncated square loss]
For \(M>0\), define
\[
    \ell_M(y,z):=\min\{\norm{y-z}_Y^2,M^2\}.
\]
This loss is bounded by \(M^2\). On a bounded subset of \(Y\), it is
Lipschitz with constant at most \(2M\).
\end{definition}

\begin{remark}
The truncation is a technical device that yields clean high-probability
generalization estimates. If all hypotheses and targets are uniformly bounded
in \(Y\), then the ordinary square loss is already bounded and the same
estimates hold without truncation, with constants depending on the uniform
bound. A truncated loss controls only truncated risk, not the ordinary
mean-square solution error unless truncation is inactive or a separate tail
estimate is supplied.

The covering and Rademacher results below are stated for noiseless labels.
With noisy labels one must instead use the loss class on the joint
input--label distribution and its population risk. For untruncated squared
loss in a Hilbert $Y$, conditionally mean-zero, square-integrable noise gives
\[
 \mathcal R_{\rm noisy}(A)=\mathcal R(A)+\mathbb E\norm{\xi}_Y^2,
\]
so excess risks coincide when concentration is proved for the noisy loss.
This cancellation need not hold for truncated squared loss.
\end{remark}

\subsection{General approximation--estimation--optimization decomposition}

The following decomposition is standard in statistical learning theory \citep{shalev2014understanding}.
\begin{theorem}[Basic generalization decomposition]
\label{thm:basic-generalization-decomposition}
For any fixed sample and an approximate empirical minimizer of the same loss, the following deterministic inequality holds:
\[
    \mathcal R(\widehat A_N)
    \leq
    \inf_{A\in\mathcal A}\mathcal R(A)
    +
    2\sup_{A\in\mathcal A}
    \left|
    \mathcal R(A)-\widehat{\mathcal R}_N(A)
    \right|
    +
    \varepsilon_{\rm opt}.
\]
A uniform deviation bound $\varepsilon_{\rm stat}$ therefore contributes
$2\varepsilon_{\rm stat}$ to the risk bound.
\end{theorem}
The proof is given in \Cref{app:learning-proofs}.

Thus the total learning error has three sources: the best approximation error
inside the architecture class, the statistical error from having only \(N\)
samples, and the optimization error from imperfect training.

\subsection{Covering-number bound}

Let
\[
    \mathcal L_{\mathcal A}
    :=
    \left\{
    v\mapsto \ell(A(v),S(v)):\ A\in\mathcal A
    \right\}
\]
be the induced scalar-valued loss class. For \(\epsilon>0\), let
\(\mathcal N_\infty(\epsilon,\mathcal L_{\mathcal A})\) denote its covering
number in \(L^\infty(K)\).

\begin{theorem}[Uniform covering-number generalization bound]
\label{thm:covering-generalization}
Assume \(0\leq \ell(A(v),S(v))\leq B\) for all \(A\in\mathcal A\) and
\(v\in K\). Then, for every \(\epsilon>0\), with probability at least
\(1-\delta\),
\[
    \sup_{A\in\mathcal A}
    \left|
    \mathcal R(A)-\widehat{\mathcal R}_N(A)
    \right|
    \leq
    2\epsilon
    +
    B
    \sqrt{
    \frac{
    \log \mathcal N_\infty(\epsilon,\mathcal L_{\mathcal A})
    +
    \log(2/\delta)
    }{2N}
    }.
\]
Substitute this deviation into \Cref{thm:basic-generalization-decomposition}
to obtain the risk bound.
\end{theorem}
The proof is given in \Cref{app:learning-proofs}.

\begin{corollary}[Sample complexity from metric entropy]
Assume
\[
 \log\mathcal N_\infty(\epsilon,\mathcal L_{\mathcal A})
 \leq C_{\mathcal A}\epsilon^{-q},\qquad q>0.
\]
Optimizing the covering scale in \Cref{thm:covering-generalization} gives,
with probability at least $1-\delta$,
\[
\begin{aligned}
 \mathcal R(\widehat A_N)-\inf_{A\in\mathcal A}\mathcal R(A)
 &\leq C\left(\frac{B^2C_{\mathcal A}}{N}\right)^{1/(q+2)}
       +CB\sqrt{\frac{\log(2/\delta)}{N}}+\varepsilon_{\rm opt}.
\end{aligned}
\]
The constant $C$ may depend on the entropy exponent $q$.
\end{corollary}

\subsection{Rademacher-complexity bound for neural operators}

Let \(\widehat{\mathfrak R}_N(\mathcal L_{\mathcal A})\) be the empirical
Rademacher complexity of the loss class:
\[
    \widehat{\mathfrak R}_N(\mathcal L_{\mathcal A})
    :=
    \mathbb E_\sigma
    \left[
    \sup_{L\in\mathcal L_{\mathcal A}}
    \frac1N
    \sum_{i=1}^N \sigma_i L(v_i)
    \right],
\]
where \(\sigma_i\) are independent Rademacher signs.

The following bound is due to \citet{bartlett2002rademacher}.
\begin{theorem}[Rademacher generalization bound]
\label{thm:rademacher-generalization}
Assume \(0\leq L(v)\leq B\) for all \(L\in\mathcal L_{\mathcal A}\). Then,
with probability at least \(1-\delta\),
\[
    \sup_{A\in\mathcal A}
    \left|
    \mathcal R(A)-\widehat{\mathcal R}_N(A)
    \right|
    \leq
    2\widehat{\mathfrak R}_N(\mathcal L_{\mathcal A})
    +
    3B\sqrt{\frac{\log(2/\delta)}{2N}}.
\]
Substitute this deviation into \Cref{thm:basic-generalization-decomposition}
to obtain the risk bound.
\end{theorem}

For a fixed-discretization neural-operator class with $P$ parameters, a bounded parameter set and a uniform Lipschitz bound from parameters to losses yield an entropy estimate of the form $\log\mathcal N_\infty(\epsilon,\mathcal L_{\mathcal A})\leq P\log(1+C/\epsilon)$. Under such an actual complexity estimate one obtains bounds of the form
\[
    \widehat{\mathfrak R}_N(\mathcal L_{\mathcal A})
    \lesssim
    L_\ell B_{\mathcal A}
    \sqrt{\frac{P\log N}{N}},
\]
where \(L_\ell\) is the Lipschitz constant of the loss on the relevant bounded
range and \(B_{\mathcal A}\) collects architecture-dependent norm bounds. Thus,
for DeepONets, FNOs, and CNOs satisfying this uniform complexity hypothesis,
\[
    \mathcal R(\widehat A_N)
    \leq
    \inf_{A\in\mathcal A}\mathcal R(A)
    +
    C_{\mathcal A}
    \sqrt{\frac{P\log N+\log(1/\delta)}{N}}
    +
    \varepsilon_{\rm opt}.
\]
Here \(P\) should be interpreted as the effective number of controlled
parameters after fixing the discretization level, number of Fourier modes,
number of channels, branch/trunk widths, or convolutional filters.

\subsection{Combining statistical error with PDE stability}

The residual results in \Cref{subsec:residual-operator-framework,subsec:poisson-residual-operator,app:pde-residuals}
certify approximation of the same continuation operator
$S$ introduced in \Cref{subsec:abstract-pde-setup}. For a trained full-state
map $\widehat S$, \eqref{eq:abstract-forward-data-identity} gives the exact
identity
\[
 \mathcal T(\widehat S(v)-S(v))
        =\mathcal T\widehat S(v)-v.
\]
If the population root-mean-square residual is bounded by $e_N$,
the uniform priors and geometry in the applicable PDE theorem give
\begin{equation}\label{eq:mean-square-stability}
 \norm{\widehat S-S}_{L^2(\mu;Y)}\lesssim\omega_{\rm PDE}(e_N).
\end{equation}
The operator-level moduli, up to fixed constants, are
\[
 \omega_{\rm PDE}(t)=
 \begin{cases}
 A\Lambda_{\beta(1-q),A}(t),
       &\text{Poisson, }Y=H^q(D),\ 0\leq q<1,\\
 A^{1-\theta_E}t^{\theta_E},
       &\text{Poisson, }Y=H^1(E),\ D'\Subset E\Subset D,\\
 A\Lambda_{\beta_k(1-q),A}(t),
       &\text{fixed-$k$ Helmholtz, }Y=H^q(D),\ 0\leq q<1,\\
 A^{1-\theta_{E,k}}t^{\theta_{E,k}},
       &\text{fixed-$k$ Helmholtz, }Y=H^1(E),\\
 A^{1-\tau}t^\tau,
       &\text{Stokes, local velocity in }L^2(B_{R_2}),\\
 t,    &\text{heat in }Y_H\text{ and wave in }Y_W.
 \end{cases}
\]
The logarithmic mean-square conversion is proved by the threshold argument
in \Cref{lem:residual-operator-conversion}, not by assuming concavity of
the logarithmic factor. Global elliptic $H^1$ targets require the stronger
priors and exponents in \eqref{eq:poisson-residual-stronger-target} and
\eqref{eq:helmholtz-residual-stronger-target}. The heat modulus applies to
the restricted positive-time output of a full-time prediction, with the
$B_H$ boundary discrepancy. The wave estimate retains its transposition
boundary formulation and geometric control condition. The Stokes modulus
does not certify the global velocity--pressure pair.

For residual training, take $e_N=\sqrt{\mathcal B_{N,h}}$ or
$e_N=\sqrt{\mathcal O_{N,h}}$ from \Cref{thm:residual-training}, using the
PDE-specific losses and deviations in
\Cref{cor:poisson-residual-training,app:pde-residuals}. A reconstructed-data loss instead gives
the argument $\sqrt{\widetilde b}+\eta_{m,2}$ by
\eqref{eq:residual-encoding-bounds}. These statements separate input-sample
error from physical residual quadrature and optimization error. They do
not derive a uniform-in-input certificate from a training average alone.

For fixed priors, an algebraic root-mean-square residual bound
$e_N\lesssim N^{-a}$ gives upper guarantees
$(\log N)^{-\beta(1-q)}$ globally for Poisson,
$N^{-a\theta_E}$ for its interior output, $N^{-a\tau}$ for local Stokes
velocity, and $N^{-a}$ in the stated heat and wave targets. The Helmholtz
exponents are replaced by their fixed-$k$ versions. These are implications
of residual control, not lower bounds on every supervised learning rate.

A direct output-regression error, already measured in solution norm, is
added to other solution-space errors rather than passed through a PDE
modulus a second time. Likewise, graph-norm comparisons use that stronger
input norm, which includes an unknown solution term; they are not
computable natural-data residual certificates. Residual training is an
optional surrogate for learning $S$, not a different target operator and
not a premise of the supervised numerical experiments.

\subsection{Learning-theoretic master bound}

Combining the approximation estimates of
\Cref{sec:architecture-specific-estimates} with
\Cref{thm:basic-generalization-decomposition}, one obtains the following
end-to-end statement for the risk actually being controlled.

\begin{theorem}[End-to-end learning bound]
\label{thm:end-to-end-learning-bound}
Let \(\mathcal A\) be one of the architecture classes considered above:
DeepONet, FNO, CNO, kernel operator regression, or PCA-Net. Let
\(\widehat A_N\) be an approximate empirical risk minimizer over
\(\mathcal A\), with noiseless labels and squared output loss (or its stated truncation). Let $\mathcal E_{\rm det}(\mathcal A)$ be a verified deterministic solution-norm approximation bound for a member of the class. Assume that the corresponding loss class satisfies either the
covering-number bound of \Cref{thm:covering-generalization} or the
Rademacher bound of \Cref{thm:rademacher-generalization}. Then, with
probability at least \(1-\delta\),
\[
    \mathcal R(\widehat A_N)
    \leq
    \underbrace{\mathcal E_{\rm det}(\mathcal A)^2}_{\text{squared approximation bound}}
    +
    \underbrace{\mathcal E_{\rm stat}(N,\delta,\mathcal A)}_{\text{sample error}}
    +
    \underbrace{\varepsilon_{\rm opt}}_{\text{optimization error}}.
\]
The norm bound $\mathcal E_{\rm det}(\mathcal A)$ is given by the architecture-specific estimates in \Cref{sec:architecture-specific-estimates} with the appropriate target and prior. For PCA-Net it may instead be a verified root-mean-square approximation bound. The statistical term below is twice the uniform deviation bound. The statistical term is, for
example,
\[
    \mathcal E_{\rm stat}
    \lesssim
    \left(\frac{B^2C_{\mathcal A}}{N}\right)^{1/(q+2)}
    +B\sqrt{\frac{\log(2/\delta)}{N}}
\]
under a metric-entropy assumption
\(\log \mathcal N_\infty(\epsilon,\mathcal L_{\mathcal A})
\leq C_{\mathcal A}\epsilon^{-q}\), or
\[
    \mathcal E_{\rm stat}
    \lesssim
    C_{\mathcal A}\sqrt{\frac{P\log N+\log(1/\delta)}{N}}
\]
for a $P$-parameter class satisfying the stated uniform complexity hypothesis. These are risk bounds; an ordinary squared-risk bound is converted to root-mean-square error by taking its square root. Noisy labels require concentration for the joint input--label loss, as explained above. Only a genuine data or residual discrepancy is propagated through $\omega_{\rm PDE}$, using \eqref{eq:mean-square-stability}; a direct solution-regression error remains additive.
\end{theorem}

\begin{remark}
This theorem separates sample error from approximation and optimization. Passing algebraically decreasing residual or data errors through a global elliptic logarithmic modulus gives a logarithmic upper guarantee in the stated target norm. It does not prove that every supervised learner, or every restricted solution distribution, can converge only logarithmically.
\end{remark}

% =============================================================================
\section{Conclusion}\label{sec:conclusion}

We developed a rigorous operator-learning framework for unique continuation problems associated with the Poisson, heat, wave, Stokes, and Helmholtz equations. The key point is that unique continuation operators should not be treated as bounded maps in inherited data norms without additional assumptions. Instead, one can either use graph norms on compatible data spaces or use conditional stability estimates on a priori bounded solution classes.

Within this framework, we obtained deterministic DeepONet error bounds, FNO and CNO approximation estimates, kernel operator regression bounds, PCA-Net average-case estimates, learning-theoretic generalization bounds, and residual-based operator-error estimates
with uniform, population, finite-training, and input-compression versions. These results clarify how the stability of the inverse problem controls the achievable approximation rate. In particular, under an $H^1$ prior elliptic continuation yields logarithmic global guarantees in $H^q(D)$ for $q<1$, while interior $H^1$ reconstruction has H\"older-type guarantees. Global $H^1$ estimates require a stronger prior. Direct output-regression errors enter additively, separately from the PDE modulus. For heat and wave continuation, the residual bounds follow directly from Carleman and observability estimates.

The numerical experiments compare Gaussian process regression and DeepONet on several observation geometries, with finite Fourier approximations to Gaussian random fields as data. They demonstrate that the continuation maps can be learned in this setting, with errors between a few tenths of a per cent and a few per cent for the kernel method, and they display the structure that the theory predicts. For the Poisson and Helmholtz equations the error grows by two orders of magnitude with the distance from the observation set, because the evanescent boundary modes are visible only close to it; for the heat equation the error is concentrated near the initial time; for the wave equation it is uniform in space-time under the geometric control condition, and the reconstruction fails precisely along the rays that violate it; and the sensitivity to observation noise is governed by the conditioning of the continuation problem on the given subdomain. On exact data the kernel method had lower mean relative error on the unobserved region in the reported comparisons. DeepONet uses a finite-rank input projection, and its errors changed little under the observation noise used here. The rank of the projection displays the compromise between input compression and stability that appears in \Cref{thm:abstract-deeponet}. The theoretical estimates explain why the error depends strongly on the observation geometry, the distance from the observation set, the a priori regularity of the data, and the stability modulus of the underlying PDE.

\acks{A. B. thanks the German Research Foundation who supported this work through the Walter-Benjamin program, and the California Institute of Technology.}

\appendix
\section{Proofs of Main Results}
\label[appendix]{app:proofs}

\subsection{General approximation and residual bounds}
\label[appendix]{app:general-proofs}

\begin{proof} \textit{(\Cref{thm:abstract-deeponet})}
For any \(v\in K\), use the decomposition
\[
\begin{aligned}
\norm{S(v)-S_\theta(v)}_Y
&\leq
\norm{S(v)-S(P_mv)}_Y
+\norm{S(P_mv)-Q_pS(P_mv)}_Y \\
&\quad+
\left\|Q_pS(P_mv)-\sum_{k=1}^p c_k(S(P_mv))\psi_k^\theta\right\|_Y \\
&\quad+
\left\|\sum_{k=1}^p
\bigl(c_k(S(P_mv))-b_k^\theta(v)\bigr)\psi_k^\theta
\right\|_Y.
\end{aligned}
\]
The first term is bounded by \(\omega_S(\eta_m)\) and the second by \(\xi_p\). The third term satisfies
\[
\left\|\sum_{k=1}^p c_k(S(P_mv))(\psi_k-\psi_k^\theta)\right\|_Y
\leq
\left(\sum_{k=1}^p\abs{c_k(S(P_mv))}\right)\eps_{\rm tr}
\leq B_p\eps_{\rm tr}.
\]
For the fourth term,
\[
\left\|\sum_{k=1}^p
\bigl(c_k(S(P_mv))-b_k^\theta(v)\bigr)\psi_k^\theta
\right\|_Y
\leq p\eps_{\rm br}A_p.
\]
Taking the supremum over \(K\) proves the claim.
\end{proof}

\begin{proof} \textit{(\Cref{lem:residual-operator-conversion})}
Taking the supremum gives \eqref{eq:uniform-residual-conversion}. For the
power modulus, square the pointwise estimate and use
\[
 \int_K\rho_\theta^{2\alpha}\,d\mu
 \leq\left(\int_K\rho_\theta^2\,d\mu\right)^\alpha.
\]
For the logarithmic case put $\varepsilon=\mathcal J(\theta)^{1/2}$.
A split into $\{\rho_\theta\leq a\}$ and its complement, followed by
Markov's inequality, gives for every $a>0$
\[
 \mathcal E_{2,Y}(\theta)^2
 \leq C_2L^2\left(\Lambda_{\gamma,A}(a)^2+
                         \frac{\varepsilon^2}{a^2}\right).
\]
If $0<\varepsilon<A$, choose $a=\sqrt{A\varepsilon}$. The logarithms at
$a$ and $\varepsilon$ are comparable, and
$\varepsilon/A\leq C_\gamma\Lambda_{\gamma,A}(\varepsilon)^2$.
If $\varepsilon\geq A$, use the uniform bound $C_0L$. If
$\varepsilon=0$, the residual vanishes almost surely and the pointwise
estimate gives zero target error. No unproved concavity of the logarithmic
factor is used.
\end{proof}

\begin{proof} \textit{(\Cref{thm:residual-training})}
The two deviations give the first claim by the triangle inequality.
For any comparator $\theta\in\Theta$, apply them before and after the
empirical optimization inequality to obtain
\[
 \mathcal J(\widehat\theta)
 \leq\mathcal J(\theta)+2\Gamma_N+2Q_{N,h}
                         +\varepsilon_{\rm opt}.
\]
Take the infimum and apply \Cref{lem:residual-operator-conversion}.
\end{proof}

\subsection{PDE stability and graph spaces}
\label[appendix]{app:stability-proofs}

\begin{proof} \textit{(\Cref{thm:poisson-stability})}
Choose $E\Subset E_1\Subset D$. Interior conditional $L^2$ stability and the
interior energy estimate give
\[
 \norm{u}_{H^1(E)}
 \leq C\bigl(\norm{u}_{L^2(E_1)}+\norm{f}_{L^2(D)}\bigr)
 \leq CM^{1-\theta_E}\delta^{\theta_E}+C\delta.
\]
If $\delta\leq M$, the last term is absorbed into the first; otherwise use
$\norm{u}_{H^1(E)}\leq M$. The global normalized logarithmic estimate follows
from \citet[Theorem 5.3]{ALE1} for $\delta/M$ small, and extends to the
remaining range by $\norm{u}_{L^2(D)}\leq M$ and an increase of the constant.
The source term in that theorem is bounded by $C\norm{f}_{L^2(D)}$, and the
observation norm $L^2(D')$ is bounded by the chosen $H^1(D')$ norm. Finally,
\[
 \norm{u}_{H^q(D)}\leq C_q\norm{u}_{L^2(D)}^{1-q}\norm{u}_{H^1(D)}^q
\]
yields \eqref{eq:poisson-Hq-stability}.
\end{proof}

\begin{proof} \textit{(\Cref{thm:poisson-graph})}
Linearity follows from the linearity of \eqref{eq:poisson-weak} and the restriction map. Let \(v_n=(f_n,g_n)\) be a Cauchy sequence in \(\HP\). Then \((f_n)\) is Cauchy in \(L^2(D)\), \((g_n)\) is Cauchy in \(H^1(D')\), and \((\SP v_n)\) is Cauchy in \(H^1(D)\). Hence there exist \(f\in L^2(D)\), \(g\in H^1(D')\), and \(u\in H^1(D)\) such that \(f_n\to f\), \(g_n\to g\), and \(\SP v_n\to u\) in the corresponding spaces. Passing to the limit in the weak formulation gives
\[
    \int_D \nabla u\cdot\nabla\varphi\,dx
    =
    \int_D f\varphi\,dx
    \qquad\forall \varphi\in H_0^1(D).
\]
Continuity of the restriction map gives \(u|_{D'}=g\). Thus \((f,g)\in\HP\) and \(\SP(f,g)=u\). Completeness follows. The operator bound follows directly from the graph norm.
\end{proof}

\begin{proof} \textit{(\Cref{thm:heat-stability})}
For $w\in\mathcal V_{H,0}$, the homogeneous-Dirichlet observability estimate
from the heat Carleman inequality gives
\[
 \norm{w}_{C([\overline T,T];L^2(D))}
 +\norm{w}_{L^2(\overline T,T;H^1(D))}
 \leq C\left(\norm{w}_{L^2(\DPT)}
       +\norm{\partial_tw-\Delta w}_{L^2(0,T;H^{-1}(D))}\right);
\]
see \citet{Im1,BO1}, or Theorem 3 of the Burman--Oksanen course notes cited
in \Cref{sec:poisson}. Apply this to $w=u-z_h$. The lifting bounds its
observation, output, and weak heat residual by $C\norm{h}_{B_H}$.
Finally $L^2(\DT)$ embeds continuously into $L^2(0,T;H^{-1}(D))$.
\end{proof}

\begin{proof} \textit{(\Cref{thm:heat-graph})}
For a graph-norm Cauchy sequence, the data converge in $X_H$ and the full
solutions in $\mathcal V_H$. The heat equation passes to the limit in
$L^2(0,T;H^{-1}(D))$, the observation in $L^2(\DPT)$, and the boundary
trace in $L^2(0,T;H^{1/2}(\partial D))$. The limit is compatible, with a
unique solution by \Cref{thm:heat-stability}, applied for every positive
$\overline T$. Thus the full-time graph is closed. Boundedness into $Y_H$
and the natural-data Lipschitz estimate follow from
\Cref{thm:heat-stability}. A graph norm containing only the future-time
output would not justify completeness of this full-energy compatible class.
\end{proof}

\begin{proof} \textit{(sketch of \Cref{thm:stokes-stability})}
Put $c=|D|^{-1}\int_Df_d$ and $\boldsymbol z(x)=cx/d$. Solve the
zero-boundary Stokes problem with forcing $\ff$ and divergence $f_d-c$,
which has zero mean, obtaining $(\bv_1,p_1)$. Then
$\bu_1:=\bv_1+\boldsymbol z$ has divergence $f_d$ and the required forcing,
since $\Delta\boldsymbol z=0$. Classical Stokes well-posedness gives
$\norm{\bu_1}_{H^1(D)}^2\leq C\mathcal F$. The boundary value of this lifting
need not vanish. Thus $\bu_2:=\bu-\bu_1$ solves the homogeneous,
divergence-free Stokes system, and the three-ball inequality of \citet{Uhl}
under the stated radius conditions gives
\(\norm{\bu_2}_{L^2(B_{R_2})}^2\leq C\norm{\bu_2}_{L^2(B_{R_1})}^{2\tau}\norm{\bu_2}_{L^2(B_{R_3})}^{2(1-\tau)}\).
Inserting \(\bu_2=\bu-\bu_1\), expanding the two factors with \((a+b)^{\theta}\leq a^\theta+b^\theta\), and using \(B_{R_1}(x_0)\subset D'\), \(B_{R_3}(x_0)\subset D\) yields the four terms of \eqref{eq:stokes-stability}.
\end{proof}

\begin{proof} \textit{(\Cref{cor:stokes-abstract-continuity})}
Apply \Cref{thm:stokes-stability} to the difference of the two states. Its
forcing quantity satisfies $\mathcal F\leq\delta_S^2$ and its global velocity
quantity satisfies $\mathcal M_S\leq A^2$. If $\delta_S\leq A$, every term in
\eqref{eq:stokes-stability} is bounded by
$CA^{2(1-\tau)}\delta_S^{2\tau}$. If $\delta_S>A$, the desired estimate follows
from the prior $\norm{e_{\bu}}_{L^2(D)}\leq A$ after increasing $C$.
\end{proof}

\subsection{Architecture and generalization bounds}
\label[appendix]{app:learning-proofs}

\begin{proof} \textit{(\Cref{thm:arch-fno-error})}
Apply \eqref{eq:master-true-output} with \(Q_R=\Pi_R\). On the periodic box this projection is contractive in $H^q$; the fixed extension/restriction bound is retained in $C_Q$. The Fourier
projection estimate gives
\[
    \norm{w-\Pi_Rw}_{H^q(D)}\leq CR^{q-r}\norm{w}_{H^r(D)},
    \qquad w\in H^r(D),\ r>q.
\]
The assumed FNO approximation gives the architecture term
\(\eps_{\rm FNO}\).
\end{proof}

\begin{proof} \textit{(\Cref{thm:arch-cno-error})}
Use \Cref{thm:master-architecture-bound} with \(P_m=I_h\) and
\(Q_R=D_hQ_h\). The first term is the input discretization error propagated
through the stability modulus. The second term is the reconstruction error in
the output space. The last term is the CNO approximation error for the finite
resolution map.
\end{proof}

\begin{proof} \textit{(\Cref{thm:arch-kernel-error})}
The RKHS interpolation bound is the standard power-function estimate. Applying
\Cref{thm:master-architecture-bound} with
\[
\eps_{\mathsf A}
=
\sup_{z\in E_mK}P_{n,k}(z)\norm{F_R}_{\mathcal H_k(Z_m;Y_R)}
\]
gives the result.
\end{proof}

\begin{proof} \textit{(\Cref{thm:arch-pcanet-error})}
The first estimate follows from the decomposition
\[
    Sv-Q_pSP_mv=(I-Q_p)Sv+Q_pS(v-P_mv),
\]
Minkowski's inequality in \(L^2(\mu)\), and the contraction property of the orthogonal projection \(Q_p\):
the term \(Q_pS(v-P_mv)\) is bounded by \(\norm{S}_{\mathcal L(X,Y)}\norm{v-P_mv}_X\), whose mean square is the PCA tail
of \(\mu\), and the mean square of \((I-Q_p)Sv\) is the PCA tail of \(S_\#\mu\). If
the matrix map on the first \(m\) PCA coefficients is learned with operator
error \(\eps_{\rm mat}\), the additional mean-square error is bounded by
\[
    \eps_{\rm mat}\left(\sum_{j=1}^m\lambda_j\right)^{1/2}.
\]
\end{proof}

\begin{proof} \textit{(\Cref{thm:basic-generalization-decomposition})}
By definition of \(\widehat A_N\),
\[
    \widehat{\mathcal R}_N(\widehat A_N)
    \leq
    \inf_{A\in\mathcal A}\widehat{\mathcal R}_N(A)
    +
    \varepsilon_{\rm opt}.
\]
Therefore, for any \(A\in\mathcal A\),
\[
\begin{aligned}
    \mathcal R(\widehat A_N)
    &\leq
    \widehat{\mathcal R}_N(\widehat A_N)
    +
    \sup_{G\in\mathcal A}
    \left|\mathcal R(G)-\widehat{\mathcal R}_N(G)\right|
    \\
    &\leq
    \widehat{\mathcal R}_N(A)
    +
    \varepsilon_{\rm opt}
    +
    \sup_{G\in\mathcal A}
    \left|\mathcal R(G)-\widehat{\mathcal R}_N(G)\right|
    \\
    &\leq
    \mathcal R(A)
    +
    \varepsilon_{\rm opt}
    +
    2\sup_{G\in\mathcal A}
    \left|\mathcal R(G)-\widehat{\mathcal R}_N(G)\right|.
\end{aligned}
\]
Taking the infimum over \(A\in\mathcal A\) gives the result.
\end{proof}

\begin{proof} \textit{(\Cref{thm:covering-generalization})}
Let \(\{L_j\}_{j=1}^M\) be an \(\epsilon\)-net of
\(\mathcal L_{\mathcal A}\) in \(L^\infty(K)\), where
\(M=\mathcal N_\infty(\epsilon,\mathcal L_{\mathcal A})\). For every
\(L\in\mathcal L_{\mathcal A}\), choose \(L_j\) such that
\(\norm{L-L_j}_{L^\infty(K)}\leq\epsilon\). Then
\[
    \left|\mathbb E L-\frac1N\sum_{i=1}^N L(v_i)\right|
    \leq
    2\epsilon
    +
    \left|\mathbb E L_j-\frac1N\sum_{i=1}^N L_j(v_i)\right|.
\]
For each fixed \(L_j\), Hoeffding's inequality gives
\[
    \mathbb P\left(
    \left|\mathbb E L_j-\frac1N\sum_{i=1}^N L_j(v_i)\right|>t
    \right)
    \leq
    2\exp\left(-\frac{2Nt^2}{B^2}\right).
\]
A union bound over \(j=1,\dots,M\) gives the first estimate after choosing
\[
    t
    =
    B
    \sqrt{
    \frac{\log M+\log(2/\delta)}{2N}
    }.
\]
The second estimate follows from
\Cref{thm:basic-generalization-decomposition}.
\end{proof}

\section{PDE-Specific Residual Estimates}
\label[appendix]{app:pde-residuals}

For each residual loss below, the assumptions of \Cref{thm:residual-training}
allow $\mathcal J(\widehat\theta)^{1/2}$ to be replaced by
$\sqrt{\mathcal B_{N,h}}$, or by $\sqrt{\mathcal O_{N,h}}$ for an approximate
empirical minimizer. The deviations and optimization error are those of
the corresponding residual loss. For reconstructed-data residuals,
\eqref{eq:residual-encoding-bounds} instead uses
$\widetilde\varepsilon_\infty+\eta_{m,\infty}$ and
$\widetilde{\mathcal J}^{1/2}+\eta_{m,2}$, with compression measured
in the same residual space. If $\widetilde{\mathcal J}\leq \widetilde b$
is certified by \Cref{thm:residual-training}, the latter argument is
$\sqrt{\widetilde b}+\eta_{m,2}$.

Use $\rho_{\theta,j}$, $\mathcal J_j$, and
$\varepsilon_{j,\ell}$ for the residual norm, population loss, and input
supremum or root-mean-square residual in
\eqref{eq:residual-uniform-definition}--\eqref{eq:residual-population-definition}
with the corresponding operator $\mathcal T_j$ and data space $Z_j$.
In each case $\mathcal T_j(S_{\theta,j}(v)-S_j(v))$ equals the residual
on the compatible input $v$. We use $\mathcal E_{\ell,Y}$ from
\eqref{eq:operator-error-norms} with $\ell=2,\infty$.

\subsection{Heat}
\label[appendix]{subsec:heat-residual-operator}

Use the forward-data operator in \eqref{eq:heat-forward-data-operator}
with the Hilbert product norm on $Z_H=L^2(\DT)\times L^2(\DPT)\times B_H$.
An admissible prediction is a full-time state $w\in\mathcal V_H$
with $(\partial_t-\Delta)w\in L^2(\DT)$, $h_w=\tr_\Sigma w\in B_H$,
and $w-z_{h_w}\in\mathcal V_{H,0}$ for the fixed lifting in
\Cref{thm:heat-stability}. If the error is $e$ and the boundary mismatch
is $b$, then $e-z_b\in\mathcal V_{H,0}$. By \Cref{thm:heat-stability},
\[
 \mathcal E_{\ell,Y_H}(\theta)\leq C_{\overline T}\varepsilon_{H,\ell}(\theta),
 \quad Y_H=C([\overline T,T];L^2(D))\cap L^2(\overline T,T;H^1(D)).
\]
The constant is uniform over the input and model class at fixed geometry,
$T$, and $0<\overline T<T$. Measure boundary discrepancies in $B_H$ and
evaluate the loss over the full observation time interval. The
approximation norm must control the heat operator, observation, and
boundary trace on that interval.

\subsection{Wave}
\label[appendix]{subsec:wave-residual-operator}

Under geometric control, use $Z_W=X_W$ with the Hilbert product norm and
the forward-data operator in \eqref{eq:wave-forward-data-operator}. An
admissible prediction belongs to $Y_W$, has a wave residual in $L^2(\DT)$,
and has a lateral Dirichlet value in $L^2(\Sigma)$ in the transposition
formulation. Applying \Cref{thm:wave-stability} to the error gives
\[
 \mathcal E_{\ell,Y_W}(\theta)\leq C_W\varepsilon_{W,\ell}(\theta),
 \qquad
 \norm{w}_{Y_W}=\sup_{t\in[0,T]}
 \bigl(\norm{w(t)}_{L^2(D)}+\norm{\partial_t w(t)}_{H^{-1}(D)}\bigr).
\]
The constant is uniform over the input and model class at fixed geometry
and observation time. The approximation norm must control the wave
operator, observation, and transposition boundary data.

\subsection{Stokes}
\label[appendix]{subsec:stokes-residual-operator}

Use \eqref{eq:stokes-forward-data-operator} and the product norm
on $Z_S$ in \eqref{eq:stokes-residual-data-space}. The prediction
$(\bu_\theta,p_\theta)$ belongs to $H^1(D;\R^d)\times L_0^2(D)$, with
$\Delta\bu_\theta+\nabla p_\theta\in L^2(D;\R^d)$ distributionally.
This norm and the divergence and velocity observation terms determine
the residual. Fix admissible balls as in \Cref{thm:stokes-stability}.
Assume the global velocity error is uniformly bounded by $A$ in
$L^2(D;\R^d)$, with $A$ independent of the model, sample size, and
discretization. Applying \Cref{cor:stokes-abstract-continuity} to the
error gives
\[
 \mathcal E_{\ell,Y_{S,\mathrm{loc}}}(\theta)
 \leq C A^{1-\tau}\varepsilon_{S,\ell}(\theta)^\tau,
 \qquad Y_{S,\mathrm{loc}}=L^2(B_{R_2}(x_0);\R^d).
\]
For a fixed predictor only its own prior is needed, and it may hold
almost surely for the population estimate. The error norm here is applied
to the local velocity component.
The pressure retains its zero-mean normalization. The approximation norm
must control the momentum, divergence, and velocity-observation residuals.

\subsection{Helmholtz}
\label[appendix]{subsec:helmholtz-residual-operator}

For fixed $k>0$, use $V_k$, $Z_k$, and $\mathcal T_k$ from
\eqref{eq:helmholtz-residual-state-space}--\eqref{eq:helmholtz-forward-data-operator}.
Assume that predictions lie in $V_k$ and that the error is bounded by
$A$ in $H^1(D)$, uniformly in the model, sample size, and discretization.
For a fixed predictor only its own prior is needed, and it may hold
almost surely for the population estimate. Applying
\Cref{thm:helmholtz-stability} and \Cref{lem:residual-operator-conversion} gives
\begin{align*}
 \mathcal E_{\ell,H^1(E)}(\theta)
 &\leq C_{E,k}A^{1-\theta_{E,k}}\varepsilon_{k,\ell}(\theta)^{\theta_{E,k}},
 \qquad D'\Subset E\Subset D,\\
 \mathcal E_{\ell,H^q(D)}(\theta)
 &\leq C_{q,k}A\Lambda_{\beta_k(1-q),A}(\varepsilon_{k,\ell}(\theta)),
 \qquad 0\leq q<1.
\end{align*}
If the error also has a uniform $H^r(D)$ bound $B$ for $r>1$,
interpolation and the logarithmic residual conversion yield
\begin{equation}\label{eq:helmholtz-residual-stronger-target}
 \mathcal E_{\ell,H^1(D)}(\theta)
 \leq C_kA^{1-1/r}B^{1/r}
              \Lambda_{\beta_k(1-1/r),A}(\varepsilon_{k,\ell}(\theta)).
\end{equation}
For residual approximation, the norm
$\norm{w}_{H^1(D)}+\norm{(-\Delta-k^2)w}_{L^2(D)}$ controls $\mathcal T_k$.
The constants and complexity assumptions are for the fixed wave number.

\bibliography{references}

@article{Bacho26OLMP,
  author  = {Bacho, Aras and Sorokin, Aleksei G. and Yang, Xianjin
             and Bourdais, Th{\'{e}}o and Calvello, Edoardo and Darcy, Matthieu
             and Hsu, Alexander W. and Hosseini, Bamdad and Owhadi, Houman},
  title   = {Operator learning at machine precision},
  journal = {Journal of Computational Physics},
  volume  = {566},
  pages   = {115240},
  year    = {2026},
  doi     = {10.1016/j.jcp.2026.115240},
}

@article{DMB27DPINN,
  author  = {Disar{\`{o}}, Sean and Maity, Ruma Rani and Bacho, Aras},
  title   = {{Deflation-PINNs} and {Deflation--Deep-Ritz}: Multi-Solution Discovery, Certification, and Refinement for Nonlinear {PDEs}},
  journal = {Computer Methods in Applied Mechanics and Engineering},
  volume  = {464},
  pages   = {119476},
  year    = {2027},
  doi     = {10.1016/j.cma.2026.119476},
}

@book{steinwart2008support,
  author    = {Steinwart, Ingo and Christmann, Andreas},
  title     = {Support Vector Machines},
  publisher = {Springer},
  address   = {New York},
  year      = {2008},
  doi       = {10.1007/978-0-387-77242-4},
}

@book{shalev2014understanding,
  author    = {Shalev-Shwartz, Shai and Ben-David, Shai},
  title     = {Understanding Machine Learning: From Theory to Algorithms},
  publisher = {Cambridge University Press},
  year      = {2014},
  doi       = {10.1017/CBO9781107298019},
}

@article{LeRousseau2017,
  author  = {Le Rousseau, J{\'e}r{\^o}me and Lebeau, Gilles
             and Terpolilli, Peppino and Tr{\'e}lat, Emmanuel},
  title   = {Geometric control condition for the wave equation
             with a time-dependent observation domain},
  journal = {Analysis \& PDE},
  volume  = {10},
  number  = {4},
  pages   = {983--1015},
  year    = {2017},
  doi     = {10.2140/apde.2017.10.983}
}

@article{bartlett2002rademacher,
  author  = {Bartlett, Peter L. and Mendelson, Shahar},
  title   = {{Rademacher} and {Gaussian} Complexities: Risk Bounds and
             Structural Results},
  journal = {Journal of Machine Learning Research},
  volume  = {3},
  pages   = {463--482},
  year    = {2002},
  month   = nov,
  url     = {https://www.jmlr.org/papers/v3/bartlett02a.html},
}

@article{RaissiPerdikarisKarniadakis2019PINN,
  author  = {Raissi, Maziar and Perdikaris, Paris and Karniadakis, George Em},
  title   = {Physics-informed neural networks: A deep learning framework for
             solving forward and inverse problems involving nonlinear partial
             differential equations},
  journal = {Journal of Computational Physics},
  volume  = {378},
  pages   = {686--707},
  year    = {2019},
  doi     = {10.1016/j.jcp.2018.10.045},
}

@article{EYu2018DeepRitz, 
  author  = {E, Weinan and Yu, Bing},
  title   = {The {Deep Ritz Method}: A deep learning-based numerical
             algorithm for solving variational problems},
  journal = {Communications in Mathematics and Statistics},
  volume  = {6},
  number  = {1},
  pages   = {1--12},
  year    = {2018},
  doi     = {10.1007/s40304-018-0127-z},
}

@article{SirignanoSpiliopoulos2018DGM, 
  author  = {Sirignano, Justin and Spiliopoulos, Konstantinos},
  title   = {{DGM}: A deep learning algorithm for solving partial
             differential equations},
  journal = {Journal of Computational Physics},
  volume  = {375},
  pages   = {1339--1364},
  year    = {2018},
  doi     = {10.1016/j.jcp.2018.08.029},
}

@article{LagarisLikasFotiadis1998NeuralSolvers,
  author  = {Lagaris, I. E. and Likas, A. and Fotiadis, D. I.},
  title   = {Artificial neural networks for solving ordinary and partial
             differential equations},
  journal = {IEEE Transactions on Neural Networks},
  volume  = {9},
  number  = {5},
  pages   = {987--1000},
  year    = {1998},
  doi     = {10.1109/72.712178},
}

@article{KharazmiZhangKarniadakis2021hpVPINNs, 
  author  = {Kharazmi, Ehsan and Zhang, Zhongqiang and Karniadakis, George Em},
  title   = {{hp-VPINNs}: Variational physics-informed neural networks
             with domain decomposition},
  journal = {Computer Methods in Applied Mechanics and Engineering},
  volume  = {374},
  pages   = {113547},
  year    = {2021},
  doi     = {10.1016/j.cma.2020.113547},
}

@article{ZangBaoYeZhou2020WeakAdversarial, 
  author  = {Zang, Yaohua and Bao, Gang and Ye, Xiaojing and Zhou, Haomin},
  title   = {Weak adversarial networks for high-dimensional partial
             differential equations},
  journal = {Journal of Computational Physics},
  volume  = {411},
  pages   = {109409},
  year    = {2020},
  doi     = {10.1016/j.jcp.2020.109409},
}

@article{HanJentzenE2018DeepBSDE,
  author  = {Han, Jiequn and Jentzen, Arnulf and E, Weinan},
  title   = {Solving high-dimensional partial differential equations
             using deep learning},
  journal = {Proceedings of the National Academy of Sciences},
  volume  = {115},
  number  = {34},
  pages   = {8505--8510},
  year    = {2018},
  doi     = {10.1073/pnas.1718942115},
}

@misc{BLW26KROM,
  author        = {Bacho, Aras and Lee, Jonghyeon and Owhadi, Houman},
  title         = {{KROM}: Kernelized Reduced Order Modeling},
  howpublished  = {arXiv:2603.00360},
  eprint        = {2603.00360},
  archiveprefix = {arXiv},
  primaryclass  = {math.NA},
  year          = {2026},
  doi           = {10.48550/arXiv.2603.00360},
  url           = {https://arxiv.org/abs/2603.00360},
}

@misc{LBK24EE,
  author        = {Lorenz, Beatrice and Bacho, Aras and Kutyniok, Gitta},
  title         = {Error Estimation for Physics-informed Neural Networks Approximating Semilinear Wave Equations},
  howpublished  = {arXiv:2402.07153},
  eprint        = {2402.07153},
  archiveprefix = {arXiv},
  primaryclass  = {math.NA},
  year          = {2024},
  doi           = {10.48550/arXiv.2402.07153},
  url           = {https://arxiv.org/abs/2402.07153},
}

@article{BurmanLarsonLarssonLundholm2025,
  author  = {Burman, Erik and Larson, Mats G. and Larsson, Karl and Lundholm, Carl},
  title   = {Stabilizing and solving unique continuation problems by parameterizing data and learning finite element solution operators},
  journal = {Computer Methods in Applied Mechanics and Engineering},
  volume  = {444},
  pages   = {118111},
  year    = {2025},
  doi     = {10.1016/j.cma.2025.118111}
}

@article{BurmanOksanen2024,
  author  = {Burman, Erik and Oksanen, Lauri},
  title   = {Finite element approximation of unique continuation of functions with finite dimensional trace},
  journal = {Mathematical Models and Methods in Applied Sciences},
  volume  = {34},
  number  = {10},
  pages   = {1809--1824},
  year    = {2024},
  doi     = {10.1142/S0218202524500362}
}

@article{BurmanNechitaOksanen2025,
  author  = {Burman, Erik and Nechita, Mihai and Oksanen, Lauri},
  title   = {Optimal Approximation of Unique Continuation},
  journal = {Foundations of Computational Mathematics},
  volume  = {25},
  pages   = {1025--1045},
  year    = {2025},
  doi     = {10.1007/s10208-024-09655-w}
}

@article{BoulakiaJamesLombardi2025,
  author  = {Boulakia, Muriel and James, Corrie and Lombardi, Damiano},
  title   = {Numerical approximation of the unique continuation problem enriched by a database for the {Stokes} equations},
  journal = {ESAIM: Mathematical Modelling and Numerical Analysis},
  volume  = {59},
  number  = {3},
  pages   = {1399--1435},
  year    = {2025},
  doi     = {10.1051/m2an/2025024}
}

@misc{LarsonLundholmPersson2024,
  author        = {Larson, Mats G. and Lundholm, Carl and Persson, Anna},
  title         = {Nonlinear Operator Learning Using Energy Minimization and {MLP}s},
  year          = {2024},
  eprint        = {2412.04596},
  archivePrefix = {arXiv},
  primaryClass  = {math.NA},
  doi           = {10.48550/arXiv.2412.04596}
}

@article{Nechita2023HelmholtzPINN,
  author  = {Nechita, Mihai},
  title   = {Solving ill-posed {Helmholtz} problems with physics-informed neural networks},
  journal = {Journal of Numerical Analysis and Approximation Theory},
  volume  = {52},
  number  = {1},
  pages   = {90--101},
  year    = {2023},
  doi     = {10.33993/jnaat521-1305}
}

@article{DahmenMonsuurStevenson2023,
  author  = {Dahmen, Wolfgang and Monsuur, Harald and Stevenson, Rob},
  title   = {Least squares solvers for ill-posed {PDE}s that are conditionally stable},
  journal = {ESAIM: Mathematical Modelling and Numerical Analysis},
  volume  = {57},
  number  = {4},
  pages   = {2227--2255},
  year    = {2023},
  doi     = {10.1051/m2an/2023050}
}

@article{Burman2013,
  author  = {Burman, Erik},
  title   = {Stabilized finite element methods for nonsymmetric, noncoercive, and ill-posed problems. Part I: Elliptic equations},
  journal = {SIAM Journal on Scientific Computing},
  volume  = {35},
  number  = {6},
  pages   = {A2752--A2780},
  year    = {2013},
  doi     = {10.1137/130916862}
}

@article{Bourgeois2005,
  author  = {Bourgeois, Laurent},
  title   = {A mixed formulation of quasi-reversibility to solve the {Cauchy} problem for {Laplace}'s equation},
  journal = {Inverse Problems},
  volume  = {21},
  number  = {3},
  pages   = {1087--1104},
  year    = {2005},
  doi     = {10.1088/0266-5611/21/3/018}
}

@article {MR3998787,
    AUTHOR = {Burman, Erik and Nechita, Mihai and Oksanen, Lauri},
     TITLE = {Unique continuation for the {H}elmholtz equation using
              stabilized finite element methods},
   JOURNAL = {J. Math. Pures Appl. (9)},
  FJOURNAL = {Journal de Math\'ematiques Pures et Appliqu\'ees. Neuvi\`eme
              S\'erie},
    VOLUME = {129},
      YEAR = {2019},
     PAGES = {1--22},
      ISSN = {0021-7824,1776-3371},
   MRCLASS = {35J15 (35J05 65N12 65N20)},
  MRNUMBER = {3998787},
MRREVIEWER = {Hua\ Wang},
       DOI = {10.1016/j.matpur.2018.10.003},
       URL = {https://doi.org/10.1016/j.matpur.2018.10.003},
}

@article{Mishra1,
author = {Mishra, Siddhartha and Molinaro, Roberto},
year = {2021},
pages = {},
title = {Estimates on the generalization error of physics-informed neural networks for approximating a class of inverse problems for PDEs},
volume = {42},
journal = {IMA Journal of Numerical Analysis},
doi = {10.1093/imanum/drab032}
}

@article{BATLLE2023112549,
	author = {Pau Batlle and Matthieu Darcy and Bamdad Hosseini and Houman Owhadi},
	journal = {Journal of Computational Physics},
	pages = {112549},
	title = {Kernel Methods are Competitive for Operator Learning},
	doi = {https://doi.org/10.1016/j.jcp.2023.112549},
	year = {2023}}

@misc{lanthaler2023operator,
    title = {Operator learning with PCA-Net: upper and lower complexity bounds},
    year = {2023},
    eprint = {2303.16317},
    archivePrefix = {arXiv},
    primaryClass = {cs.LG},
    author = {Samuel  Lanthaler}
}

@article{Raonic2023ConvolutionalNO,
  title={Convolutional Neural Operators},
  author={Bogdan Raoni'c and Roberto Molinaro and Tobias Rohner and Siddhartha Mishra and Emmanuel de B{\'e}zenac},
  journal={ArXiv},
  year={2023},
  volume={abs/2302.01178}
}

@article{Kovachki2021OnUA,
  title={On universal approximation and error bounds for Fourier Neural Operators},
  author={Nikola B. Kovachki and Samuel Lanthaler and Siddhartha Mishra},
  journal={Journal of Machine Learning Research},
  year={2021},
  volume={22},
  pages={290:1-290:76}
}

@article{lanthaler2022error,
    title = {Error estimates for {D}eep{ON}ets: {A} deep learning framework in infinite dimensions},
    journal = {Transactions of Mathematics and Its Applications},
    volume = {6},
    number = {1},
    pages = {tnac001},
    url = {https://academic.oup.com/imatrm/article-pdf/6/1/tnac001/42785544/tnac001.pdf},
    year = {2022},
    publisher = {Oxford University Press},
    eprint = {2102.09618},
    author = {Lanthaler, Samuel  and Mishra, Siddhartha  and Karniadakis, George E}
}

@book{GilTru77EPDE,
    AUTHOR = {Gilbarg, David and Trudinger, Neil S.},
     TITLE = {Elliptic partial differential equations of second order},
    SERIES = {Grundlehren der Mathematischen Wissenschaften},
    VOLUME = {Vol. 224},
 PUBLISHER = {Springer-Verlag, Berlin-New York},
      YEAR = {1977},
     PAGES = {x+401},
      ISBN = {3-540-08007-4},
   MRCLASS = {35-02 (35J25 35J65)},
  MRNUMBER = {473443},
MRREVIEWER = {O.\ John},
}

@article{Lu2019LearningNO,
  title={Learning nonlinear operators via DeepONet based on the universal approximation theorem of operators},
  author={Lu Lu and Pengzhan Jin and Guofei Pang and Zhongqiang Zhang and George Em Karniadakis},
  journal={Nat. Mach. Intell.},
  year={2019},
  volume={3},
  pages={218-229}
}

@article{ALE1,
author={G. Alessandrini and L. Rondi and E. Rosset and S. Vessella},
journal={Inverse problems},
title={The stability of the Cauchy problem for elliptic equations},
volume={25},
number={12},
pages={47},
year={2009},
}

@incollection{BO1,
  title={Weakly consistent regularization methods for ill-posed problems},
  author={E. Burman and L. Oksanen},
  booktitle={Numerical methods for PDEs, D. A. Di Pietro (eds) },
  pages={171-202},
  year={2018},
  publisher={World Scientific},
}

@article{BO3,
author={E. Burman and A. Feizmohammadi and L. Oksanen},
journal={Math. Comp.},
title={A finite element data assimilation method for the wave equation},
volume={89},
number={324},
pages={1681-1709},
year={2020},
}

@article{BH1,
author={E. Burman and P. Hansbo},
journal={Math. Comp.},
title={Stabilized nonconfirming finite element methods for data assimilation in incompressible flows},
volume={87},
number={311},
pages={1029-1050},
year={2018},
}

@article{Im1,
author={O. Yu. Imanuvilov},
journal={Math. Sb.},
title={Controllability of parabolic equations},
volume={186},
number={6},
pages={109-132},
year={1995},
}

@article{BLR,
author={C. Bardos and G. Lebeau and J. Rauch},
journal={Rend. Sem. Math. Univ. Politec. Torino},
title={Un example dutilization des notions de propagation pour le controle et al stabilisation de prol\'emes hyperboliques},
pages={11-31},
year={1989},
}

@article{TRE,
author={J. Le Rousseau and G. Lebeau and P. Terpolilli and E. Tr\'elat},
journal={Analysis PDE.},
title={Geometric control condition for the wave equation with a time-dependent observation domain},
volume={10},
number={4},
pages={983-1015},
year={2017},
}

@article{Uhl,
author={C-L. Lin and G. Uhlmann and J-N. Wang},
title={Optimal three-ball inequalities and quantitative uniqueness for the Stokes system},
journal ={Discrete Contin. Dyn. Syst.},
volume={28},
number={3},
pages={1273-1290},
year={2010},
}

\end{document}